\documentclass[english,11pt]{smfart}

\usepackage{etex}

\usepackage{amsbsy}
\usepackage{amsmath,amsfonts,amssymb,amsthm,mathrsfs,mathtools}
\usepackage{bbm}

\usepackage{bm}

\usepackage[a4paper,vmargin={3cm,3cm},hmargin={3.5cm,3.5cm}]{geometry}
\usepackage[font=sf, labelfont={sf,bf}, margin=1cm]{caption}
\usepackage{graphicx}
\usepackage{epsfig}
\usepackage{latexsym}
\usepackage{xcolor}
\usepackage{ae,aecompl}
\usepackage{soul,framed}
\usepackage{comment}
\usepackage{nicematrix}

\usepackage{xcolor}
\usepackage[pdfpagemode=UseNone,bookmarksopen=false,colorlinks=true,urlcolor=blue,citecolor=blue,citebordercolor=blue,linkcolor=blue]{hyperref}
\usepackage{smfhyperref}
\usepackage[capitalize]{cleveref}

\usepackage{pstricks}
\usepackage{enumerate}
\usepackage{tikz,animate,media9}						
\usepackage{todonotes}
\usepackage{pifont}
\usepackage{bm,marvosym}
\usepackage{algorithm}
\usepackage{algorithmic}
\usepackage{microtype}
\usepackage{tikz}
\usepackage{float}
\usetikzlibrary{calc,positioning,arrows.meta,shapes.geometric}

\usepackage{amssymb,amsmath}
\usepackage{tikz}
\usetikzlibrary{arrows.meta,calc,positioning,shapes.geometric}
\tikzset{
	tv/.style  ={circle,fill=black,inner sep=1.7pt},
	rt/.style  ={draw,rectangle,inner sep=2.8pt,fill=white},
	lf/.style  ={draw,circle,inner sep=1.9pt,fill=white},
	ro/.style  ={draw,circle,inner sep=2.1pt,fill=white},
	mk/.style  ={draw,circle,inner sep=3.6pt},
	gad/.style ={draw=black!50,rounded corners=2.5pt,fill=black!6,
		minimum width=11mm,minimum height=7mm,
		font=\footnotesize,inner sep=1pt},
	e/.style   ={-{To[length=1.9mm]},semithick,shorten >=2pt,shorten <=2pt},
	d/.style   ={-{To[length=1.9mm]},thin,dashed,shorten >=2pt,shorten <=2pt},
	lbl/.style ={font=\footnotesize,inner sep=1.5pt},
	slbl/.style={font=\scriptsize,inner sep=1pt},
	note/.style={font=\scriptsize\itshape,inner sep=1pt},
	cell/.pic={
		\node[tv] (-v) at (0,0)     {};
		\node[rt] (-r) at (0,-1.8)  {};
		\node[lf] (-l) at (0,-3.4)  {};
		\node[tv] (-w) at (2.2,-1.8){};
		\draw[e] (-v) -- (-r);
		\draw[e] (-w) -- (-r);
		\draw[e] (-r) -- (-l);
		\draw[d] (-w) -- ($(-w)+(0.8, 0.7)$);
		\draw[d] (-w) -- ($(-w)+(0.8,-0.7)$);
	},
}

\tikzset{
	mkring/.style={draw,circle,inner sep=4.5pt,thick},
	cellM/.pic={
		\node[tv] (-v) at (0,0)     {};
		\node[mkring] at (-v) {};
		\node[rt] (-r) at (0,-1.8)  {};
		\node[lf] (-l) at (0,-3.4)  {};
		\node[tv] (-w) at (2.2,-1.8){};
		\draw[e] (-v) -- (-r);
		\draw[e] (-w) -- (-r);
		\draw[e] (-r) -- (-l);
		\draw[d] (-w) -- ($(-w)+(0.8, 0.7)$);
		\draw[d] (-w) -- ($(-w)+(0.8,-0.7)$);
	},
}

\usetikzlibrary{calc,positioning,arrows.meta,shapes.geometric}

\definecolor{nodecol}{HTML}{2B2B2B}
\definecolor{unarycol}{HTML}{D88C3B}
\definecolor{retcol}{HTML}{6F5A8E}
\definecolor{retedge}{HTML}{A89CC2}
\definecolor{edgecol}{HTML}{555555}
\definecolor{lblcol}{HTML}{4A4A4A}
\definecolor{efaint}{HTML}{9A9A9A}

\tikzset{
	tvD/.style      ={circle,fill=nodecol,inner sep=0pt,minimum size=4.2pt,outer sep=2.5pt},
	rtD/.style      ={draw=retcol,line width=0.5pt,rectangle,inner sep=0pt,minimum size=5pt,fill=white,outer sep=2.5pt},
	lfD/.style      ={draw=nodecol,line width=0.5pt,circle,inner sep=0pt,minimum size=9pt,
		font=\tiny,text=lblcol,fill=white,outer sep=2.5pt},
	uvD/.style      ={circle,fill=unarycol,inner sep=0pt,minimum size=4.2pt,outer sep=2.5pt},
	eD/.style       ={draw=edgecol,line width=0.5pt,-{Stealth[length=1.6mm,inset=0.3mm]},shorten >=2pt,shorten <=2pt},
	retD/.style     ={draw=retedge,line width=0.5pt,-{Stealth[length=1.6mm,inset=0.3mm]},shorten >=2pt,shorten <=2pt},
	flow/.style     ={draw=lblcol,line width=0.45pt,-{Latex[length=2mm]}},
	panellbl/.style ={font=\small\itshape,inner sep=1pt,text=lblcol},
	vlbl/.style     ={font=\scriptsize,text=lblcol,inner sep=1pt},
	edgelbl/.style  ={font=\scriptsize,text=efaint,inner sep=1pt},
	flowlbl/.style  ={font=\scriptsize\itshape,text=lblcol,inner sep=2pt},
}

\definecolor{mincol}{HTML}{2E86C1}
\definecolor{maxcol}{HTML}{D88C3B}
\tikzset{
	hlmin/.style={draw=mincol,line width=2.6pt,opacity=0.55,line cap=round,line join=round,transform canvas={xshift=-1.05pt}},
	hlmax/.style={draw=maxcol,line width=2.6pt,opacity=0.55,line cap=round,line join=round,transform canvas={xshift=1.05pt}},
}

\definecolor{mincol}{HTML}{2E86C1}
\definecolor{maxcol}{HTML}{D88C3B}
\tikzset{
	hlmin/.style ={draw=mincol,line width=2.6pt,opacity=0.55,line cap=round,line join=round},
	hlmax/.style ={draw=maxcol,line width=2.6pt,opacity=0.55,line cap=round,line join=round},
	hlnone/.style={draw=none},
}

\usepackage{placeins}

\usepackage{bbm}

\usepackage{tcolorbox}

\definecolor{aleacolor}{rgb}{0.16,0.59,0.78}

\hypersetup{
	breaklinks,
	colorlinks=true,
	linkcolor=aleacolor,
	urlcolor=aleacolor,
	citecolor=aleacolor}

\newcommand{\Ai}{\operatorname{Ai}}

\newcommand{\dd}{\,\mathrm{d}}

\newcount\colveccount
\newcommand*{\colvec}[1]{
	\global\colveccount#1
	\begin{pmatrix}
		\colvecnext
}
\def\colvecnext#1{
	#1
	\global\advance\colveccount-1
	\ifnum\colveccount>0
		\\
		\expandafter\colvecnext
	\else
		\end{pmatrix}
	\fi
}

\newcommand{\ndN}{\mathbb{N}}
\newcommand{\ndZ}{\mathbb{Z}}

\newcommand{\ndR}{\mathbb{R}}

\renewcommand{\Pr}[1]{\mathbb{P}(#1)}

\newcommand{\Prb}[1]{\mathbb{P}\left(#1\right)}

\newcommand{\Ex}[1]{\mathbb{E}[#1]}

\newcommand{\Exb}[1]{\mathbb{E}\left[#1\right]}

\newcommand{\convdis}{\,{\buildrel \mathrm{d} \over \longrightarrow}\,}

\newcommand{\eqdist}{\,{\buildrel \mathrm{d} \over =}\,}

\newcommand{\cA}{\mathcal{A}}
\newcommand{\cB}{\mathcal{B}}
\newcommand{\cC}{\mathcal{C}}
\newcommand{\cD}{\mathcal{D}}
\newcommand{\cE}{\mathcal{E}}
\newcommand{\cF}{\mathcal{F}}

\newcommand{\cH}{\mathcal{H}}
\newcommand{\cI}{\mathcal{I}}

\newcommand{\cK}{\mathcal{K}}

\newcommand{\cP}{\mathcal{P}}
\newcommand{\cQ}{\mathcal{Q}}
\newcommand{\cR}{\mathcal{R}}
\newcommand{\cS}{\mathcal{S}}
\newcommand{\cT}{\mathcal{T}}

\newcommand{\cV}{\mathcal{V}}

\newcommand{\mC}{\mathsf{C}}

\newcommand{\mK}{\mathsf{K}}

\newcommand{\mP}{\mathsf{P}}
\newcommand{\mQ}{\mathsf{Q}}

\newcommand{\mS}{\mathsf{S}}
\newcommand{\mT}{\mathsf{T}}

\newtheorem{theorem}{Theorem}[section]

\newtheorem{corollary}[theorem]{Corollary}
\newtheorem{proposition}[theorem]{Proposition}
\newtheorem{lemma}[theorem]{Lemma}

\newtheorem{remark}[theorem]{Remark}

\numberwithin{equation}{section}

\title[Asymptotic enumeration of tree-child networks]{\textbf{Full asymptotic enumeration of tree-child networks via an Airy semigroup}}
\date{}

\author{V\'{i}ctor J. Maci\'{a}}
\address[V\'{i}ctor J. Maci\'{a}]{Universidad de La Laguna}
\email{victor.macia@ull.edu.es}
\author{Benedikt Stufler}
\address[Benedikt Stufler]{Vienna University of Technology}
\email{benedikt.stufler@tuwien.ac.at}

\begin{document}

\vspace {-0.5cm}

\begin{abstract}
	We develop a framework for the precise asymptotic enumeration of combinatorial structures satisfying specific recurrence relations. Our main result establishes an asymptotic expansion to arbitrary order
	\[
		TC_n = \frac{\sqrt{e}\,\pi\Ai'(\alpha_1)}{3^{2/3}} n^{-2/3} e^{\alpha_1(3n)^{1/3}} \left(\frac{12}{e^2}\right)^n n^{2n} \Bigl(1 + \sum_{k = 1}^K e_k n^{-k/3} + O_K(n^{-(K + 1)/3})\Bigr)
	\]
	for the number $TC_n$ of tree-child networks with $n$ labelled leaves, for every fixed integer $K \ge 1$. Here $\alpha_1$ is the largest zero of the Airy function $\Ai$. This resolves a problem posed by Fuchs, Yu and Zhang (2021) in an exceptionally strong form and addresses a question by McDiarmid, Semple and Welsh~(2015).
\end{abstract}

\maketitle

\section{Introduction and main results}

The mathematical study of phylogenetic networks is developing rapidly, with tree-child networks attracting particular attention. Recent advances encompass enumerative properties~\cite{arXiv260510926,yu2026asymptoticcountingbinaryphylogenetic,arXiv260928892}, limit laws and phase transitions of subclasses~\cite{fuchs_et_al:LIPIcs.AofA.2026.5,arXiv260715370,arXiv260820860}, structural characterisations and bounds on displayed trees~\cite{arXiv260614464,arXiv260913336,arXiv260925177}, and algorithms for network comparison, orientation and parsimony~\cite{arXiv260708259,arXiv260631597,arXiv260626919}. A notable recent advance is the celebrated Pons--Batle formula, conjectured by Pons and Batle in~\cite{PonsBatle2021} and proved by Lin, Liu, Liu, Liu and Xin~\cite{arXiv260109551}, with an alternative combinatorial proof subsequently given by Yu and Zhang~\cite{arXiv260904979}.

A (rooted binary) phylogenetic network on the leaf set $[n] = \{1, \ldots, n\}$ is a finite directed acyclic graph without parallel arcs, whose underlying undirected graph is connected, and whose vertices are of the following four types:
\begin{enumerate}
	\item a root of indegree $0$ and outdegree $1$,
	\item $n$ leaves of indegree $1$ and outdegree $0$, bijectively labelled by $[n]$,
	\item tree vertices of indegree $1$ and outdegree $2$,
	\item reticulation vertices of indegree $2$ and outdegree $1$.
\end{enumerate}
A phylogenetic network is called \emph{tree-child} if every non-leaf vertex has at least one child that is a tree vertex or a leaf. It was shown by McDiarmid, Semple and Welsh~\cite{zbMATH06433196} that the number $TC_n$ of tree-child networks with $n$ labelled leaves satisfies
\begin{align*}
	TC_n = n^{2n} e^{O(n)}.
\end{align*}
The authors of~\cite{zbMATH06433196} raised the question whether this estimate may be sharpened. Fuchs, Yu and Zhang~\cite{zbMATH07307289} substantially improved it by determining
\begin{align*}
	TC_n = \Theta\left(n^{-2/3} e^{\alpha_1(3n)^{1/3}} \left(\frac{12}{e^2}\right)^n n^{2n} \right),
\end{align*}
with $\alpha_1 = -2.338107410\ldots$ denoting the largest zero of the Airy function $\Ai$ of the first kind: it solves $y''(x) = xy(x)$ and satisfies
\[
	\Ai(x) \sim \frac{1}{2\sqrt{\pi}}\,x^{-1/4} e^{-2x^{3/2}/3}, \qquad x \to \infty.
\]
The approach of~\cite{zbMATH07307289} derives a combinatorial recurrence and adapts the comparison method developed by Elvey Price, Fang and Wallner~\cite{zbMATH07257424} for compacted binary trees. This determines the stretched exponential and the polynomial factor, but leaves an undetermined multiplicative factor bounded between two positive constants. Thus Fuchs, Yu and Zhang posed the question whether their estimate can be strengthened~\cite[Sec.~7]{zbMATH07307289}.

In this work we introduce a semigroup approach to asymptotic enumeration that allows us to push past these limitations and obtain a full asymptotic expansion to arbitrary order.
\begin{theorem}
	\label{thm:main}
	There are real constants $(e_k)_{k \ge 1}$ specified by~\eqref{eq:coeffs} such that, for every fixed integer $K \ge 1$, the number $TC_n$ of tree-child networks with $n$ labelled leaves satisfies
	\[
		TC_n = \frac{\sqrt{e}\,\pi\Ai'(\alpha_1)}{3^{2/3}} n^{-2/3} e^{\alpha_1(3n)^{1/3}} \left(\frac{12}{e^2}\right)^n n^{2n} \Bigl(1 + \sum_{k = 1}^K e_k n^{-k/3} + O_K(n^{-(K + 1)/3})\Bigr)
	\]
	as $n \to \infty$. The constants $(e_k)_{k \ge 1}$ are explicit, with the first three given by
	\[
		e_1 = \frac{\alpha_1^2}{2\,3^{4/3}}, \qquad e_2 = \frac{\alpha_1^4}{8\,3^{8/3}} - \frac{23\alpha_1}{24\,3^{2/3}}, \qquad e_3 = \frac{\alpha_1^6}{3888} - \frac{23\alpha_1^3}{432} + \frac{209}{288}.
	\]
\end{theorem}

The present work also forms part of a broader program aimed at understanding the shape of large random phylogenetic networks. Progress on their asymptotic shape has so far been limited to subclasses. For simplex tree-child networks, estimates for the expected Sackin index~\cite{zbMATH07570970} have recently been complemented by exact limits in distribution and moments of this index, scaling limits for the height and profile, and local convergence~\cite{arXiv260715370}. Bounds for the expected Sackin index have also been established for semi-simplex tree-child networks~\cite{fuchs_et_al:LIPIcs.AofA.2026.5}. However, both subclasses constitute a vanishing proportion of all tree-child networks as the number of leaves tends to infinity~\cite{zbMATH07307289,fuchs_et_al:LIPIcs.AofA.2026.5}. These results therefore leave open the central problem of describing the asymptotic shape of a uniformly random tree-child network from the full class. Our enumeration and profile analysis provide a foundation for addressing this problem, which we will pursue in follow-up work. Furthermore, it appears that our proof method may be adapted to other types of structures satisfying a similar recursion, which we hope to investigate.

Related enumeration results concern fixed reticulation counts~\cite{zbMATH07057497,zbMATH07471104,zbMATH07574710}, growing reticulation counts~\cite{yu2026asymptoticcountingbinaryphylogenetic}, and one-component tree-child networks~\cite{zbMATH07244280,zbMATH07307289}. Further results treat extensions to fixed reticulation indegree greater than two~\cite{zbMATH07849077,zbMATH07844845} and semi-simplex tree-child networks~\cite{zbMATH08104582,fuchs_et_al:LIPIcs.AofA.2026.5}.

While finishing this project, we became aware that Pons Viver~\cite{viver2026countingtreechildreticulationvisible} obtained simultaneously and independently a proof of the case $K=3$ of Theorem~\ref{thm:main}. The approach of Pons Viver analyses an exact integral near a cubic saddle point to determine the number of maximally reticulated networks. Our approach, on the other hand, shows that after rescaling, products of the normalised matrices in the Fuchs--Yu--Zhang recurrence converge in $L^1$ operator norm to an Airy semigroup.

Contraction of products of nonnegative matrices has been studied in prior work using Hilbert's projective metric~\cite{zbMATH03129763} and through estimates for inhomogeneous products~\cite{zbMATH03520564,zbMATH03646036}. Related works include growth estimates for products of slowly varying primitive matrices~\cite{zbMATH04189931} and adiabatic limits for continuous-time contracting evolutions~\cite{zbMATH06066633}. For random walks with a linear area tilt, Ioffe, Shlosman and Velenik~\cite{zbMATH06424622} obtain an Airy semigroup as the strong $L^2$ limit of rescaled powers of a transfer operator. In our setting, the matrices vary from step to step.

\subsection*{Plan of the paper}

Section~\ref{sec:recursion} recalls combinatorial background. Section~\ref{sec:opf} develops an operator formulation of the Fuchs--Yu--Zhang recurrence. Section~\ref{sec:profiles} defines an Airy semigroup and constructs a formal profile as an approximate solution to the recurrence. Section~\ref{sec:comparison} compares chains of operators with the Airy semigroup and obtains a contraction estimate. Section~\ref{sec:tracking}  proves the profile approximation and derives a uniform expansion of the exact recurrence solution near the boundary. Section~\ref{sec:enumeration} finalises the proof of Theorem~\ref{thm:main}.

\subsection*{Notation}

We  let $\ndN = \{1, 2, \ldots\}$ and $\ndN_0 = \{0, 1, 2, \ldots\}$ denote the sets of positive and nonnegative integers. For each $n \in \ndN_0$ we set $[n] = \{1, \ldots, n\}$, so that~$[0] = \emptyset$.

All random variables considered are defined on a common probability space whose measure is denoted by $\mathbb{P}$. We use $\convdis$ to denote convergence in distribution and probability. Depending on the context, unspecified limits are taken as $n$ or $N$ tends to infinity. We use the notation $O_K(a_n)$ to denote a sequence whose absolute value is bounded by $C a_n$ for a constant that depends on $K$ but not on $n$.

\section{Background}

\label{sec:recursion}

We recall relevant background concerning the exact (non-asymptotic) enumeration of tree-child networks. In particular, we discuss the relation to constrained words, the Fuchs--Yu--Zhang recursion, and the Pons--Batle formula.

\subsection{The Fuchs--Yu--Zhang recurrence}

We recall the Fuchs--Yu--Zhang recurrence following the presentation and arguments of~\cite{zbMATH07307289}. It provides a recursive formula for the number of tree-child networks with a maximal number of reticulation nodes.

For $n \ge 1$ and $0 \le k \le n - 1$ we let $TC_{n, k}$ denote the number of tree-child networks with $n$ labelled leaves and $k$ reticulation nodes.
\begin{proposition}[{\cite[Prop. 1]{CardonaRosselloValiente2009}}]
	\label{prop:reticulation-sum}
	Any tree-child network with $n$ leaves has at most $n - 1$ reticulation nodes. Hence
	\[
		TC_n = \sum_{k = 0}^{n - 1} TC_{n, k}.
	\]
\end{proposition}

We call a tree-child network attaining this upper bound \emph{maximally reticulated}. For an integer $r \ge 0$, let
\[
	\Xi_r = \{\xi_1, \ldots, \xi_r\}
\]
be an alphabet of $r$ distinct letters. A word on $\Xi_r$ is a finite sequence $w = w_1 \cdots w_\ell$ of letters from this alphabet. For $0 \le q \le \ell$, the word $w_1 \cdots w_q$ is a prefix of $w$, with $q = 0$ corresponding to the empty prefix. Similarly, for $1 \le q \le \ell + 1$, the word $w_q \cdots w_\ell$ is a suffix of $w$, where $q = \ell + 1$ gives the empty suffix. For any word $u$ and $1 \le i \le r$, let $|u|_i$ denote the number of occurrences of $\xi_i$ in $u$. When $r = 0$, the empty word is the unique word on $\Xi_0$.

Define $\cA_r$ as the set of words on $\Xi_r$ in which each letter occurs exactly three times and every prefix $u$ satisfies
\begin{align}
	\label{eq:prefix-condition}
	|u|_i = 0 \quad \text{or} \quad |u|_i \ge |u|_j \qquad \text{for all }1 \le i < j \le r.
\end{align}
Thus, once the letter $\xi_i$ has appeared, its number of occurrences in any subsequent prefix may never be smaller than that of a letter with larger index. The alternative $|u|_i = 0$ allows letters with larger indices to occur before the first occurrence of $\xi_i$.

Set $a_r = |\cA_r|$. In particular, $\cA_0$ consists only of the empty word and $a_0 = 1$. Fuchs, Yu and Zhang~\cite[Prop.~2]{zbMATH07307289} established a bijective encoding of tree-child networks and constrained words yielding the following enumerative relation:
\begin{align}
	\label{eq:reduc}
	TC_{n, n - 1} = a_{n - 1} n!.
\end{align}
We refer the reader to~\cite{zbMATH07307289} for details.

For $r \ge 1$ and $0 \le i \le r - 1$, let $\cA_{r, i} \subseteq \cA_r$ be the set of words whose suffix beginning with the second occurrence of $\xi_r$ is
\[
	\xi_r\, \xi_{r - i} \xi_{r - i + 1} \cdots\xi_{r - 1}\, \xi_r,
\]
where the middle block is empty when $i = 0$, and set $a_{r, i} = |\cA_{r, i}|$.

The set $\cA_r$ is the disjoint union of $\cA_{r, 0}, \ldots, \cA_{r, r - 1}$. To see this, first note that, for $i < j$, the first occurrence of $\xi_i$ must precede the second occurrence of $\xi_j$: otherwise the prefix ending at that first occurrence would violate~\eqref{eq:prefix-condition}. Consequently, at the second occurrence of $\xi_r$, every smaller-indexed letter has already appeared, and the prefix condition forces it to have occurred at least twice. Moreover, third occurrences appear in increasing index order, since at the third occurrence of $\xi_j$, every smaller-indexed letter has already appeared and must therefore also have occurred three times. Hence the letters still awaiting their third occurrence form a sequence $\xi_{r - i}, \ldots, \xi_{r - 1}$, and the suffix has the displayed form for a unique $i$.

Moreover, we have
\begin{align}
	\label{eq:frec1}
	a_{r, 0} &= (3r - 2)a_{r - 1}, \\
	\label{eq:frec2}
	a_{r, i} &= (3r - 2 - i)\sum_{k = i - 1}^{r - 2} a_{r - 1, k}, \qquad 1 \le i \le r - 1.
\end{align}
Indeed, for $1 \le i \le r - 1$, deleting the three occurrences of $\xi_r$ from a word in $\cA_{r, i}$ produces a word in the disjoint union
\[
	\cA_{r - 1, i - 1}\,\mathbin{\dot{ \cup}}\,\cA_{r - 1, i}\,\mathbin{\dot{ \cup}}\cdots \mathbin{\dot{ \cup}}\,\cA_{r - 1, r - 2}.
\]
Conversely, every word in this union ends with $\xi_{r - i} \xi_{r - i + 1} \cdots\xi_{r - 1}$. Placing one copy of $\xi_r$ immediately before this block, another at the end, and the remaining copy in one of the $3r - 2 - i$ admissible preceding positions recovers a word of $\cA_{r, i}$. This verifies~\eqref{eq:frec2}. For $i = 0$, one appends $\xi_r \xi_r$ to an arbitrary word in $\cA_{r - 1}$ and inserts the remaining copy in one of the $3r - 2$ preceding positions. This proves~\eqref{eq:frec1}. See~\cite[Prop.~3]{zbMATH07307289}.

We reverse the second index by setting
\[
	b_{r, s} = a_{r, r - s}, \qquad 1 \le s \le r,
\]
and $b_{r, s} = 0$ for $s \notin [r]$. It follows from~\eqref{eq:frec1} and~\eqref{eq:frec2} that, for $r \ge 2$ and $1 \le s \le r$,
\begin{align}
	\label{eq:b-sum}
	b_{r, s} = (2r + s - 2)\sum_{j = 1}^{s} b_{r - 1, j}, \qquad b_{1, 1} = 1.
\end{align}
With the empty-sum convention, \eqref{eq:b-sum} also holds for $s = 0$, since $b_{r, 0} = 0$. Dividing~\eqref{eq:b-sum} by $2r + s - 2$ and subtracting the corresponding identity with $s - 1$ in place of $s$ gives
\[
	\frac{b_{r, s}}{2r + s - 2} - \frac{b_{r, s - 1}}{2r + s - 3} = b_{r - 1, s}.
\]
Hence, for $r \ge 2$ and $1 \le s \le r$
\begin{align}
	\label{eq:b-local}
	b_{r, s} = \frac{2r + s - 2}{2r + s - 3}\,b_{r, s - 1} + (2r + s - 2)b_{r - 1, s}.
\end{align}
Since the sets $\cA_{r, i}$, $0 \le i \le r - 1$, form a disjoint partition of $\cA_r$,
\[
	a_r = \sum_{s = 1}^{r} b_{r, s}.
\]
Moreover, setting $s = r$ in~\eqref{eq:b-sum} gives
\begin{align}
	\label{eq:a-b}
	b_{n, n} = (3n - 2)a_{n - 1}.
\end{align}
See~\cite[Prop.~3, Cor.~2]{zbMATH07307289}.

For $N \ge 2$, define
\[
	\Lambda_N = \left\{ m \in \mathbb{Z} : 0 \le m \le N - 2, \quad m \equiv N\pmod{2} \right\}.
\]
For $m \in \Lambda_N$, put
\begin{align}
	\label{eq:d-transform}
	d_{N}(m) = \frac{b_{(N + m)/2, (N - m)/2}}{3^{(N + m)/2} \bigl((N + m)/2\bigr)!},
\end{align}
and set $d_{N}(m) = 0$ otherwise. Set $d_N = (d_N(m))_{m \in \Lambda_N}$. 

The following was shown in~\cite[Eq. (10)]{zbMATH07307289}.
\begin{lemma}[Fuchs--Yu--Zhang recurrence]
	\label{lem:d-recurrence}
	We have $d_{2}(0) = 1/3$. Moreover, for every $N \ge 3$ and $m \in \Lambda_N$,
	\begin{align}
		\label{eq:d-recurrence-main}
		d_{N}(m) = c^{\downarrow}_{N, m} d_{N - 1}(m + 1) + c^{\uparrow}_{N, m} d_{N - 1}(m - 1),
	\end{align}
	where
	\[
		c^{\downarrow}_{N, m} = \frac{3N + m - 4}{3N + m - 6}, \qquad c^{\uparrow}_{N, m} = \frac{3N + m - 4}{3N + 3m}.
	\]
	Furthermore,
	\begin{align}
		\label{eq:TC-d-exact-main}
		TC_{n, n - 1} = \frac{3^n(n!)^2}{3n - 2}\,d_{2n}(0).
	\end{align}
\end{lemma}
\begin{proof}
	Set
	\[
		r = \frac{N + m}{2}, \qquad s = \frac{N - m}{2}.
	\]
	By~\eqref{eq:d-transform},
	\[
		d_{N}(m) = \frac{b_{r, s}}{3^r r!}, \qquad d_{N - 1}(m + 1) = \frac{b_{r, s - 1}}{3^r r!}, \qquad d_{N - 1}(m - 1) = \frac{b_{r - 1, s}}{3^{r - 1}(r - 1)!}.
	\]
	Using~\eqref{eq:b-local}, we obtain
	\begin{align*}
		d_{N}(m) &= \frac{2r + s - 2}{2r + s - 3}\,d_{N - 1}(m + 1) + \frac{2r + s - 2}{3r}\,d_{N - 1}(m - 1)\\
		&= c^{\downarrow}_{N, m} d_{N - 1}(m + 1) + c^{\uparrow}_{N, m} d_{N - 1}(m - 1).
	\end{align*}
	This proves~\eqref{eq:d-recurrence-main}.

	By~\eqref{eq:d-transform},
	\[
		b_{n, n} = 3^n n!\,d_{2n}(0).
	\]
	Taking $n = 1$ and using $b_{1, 1} = 1$ gives $d_{2}(0) = 1/3$. Finally, by Equation~\eqref{eq:reduc} and~\eqref{eq:a-b},
	\[
		TC_{n, n - 1} = a_{n - 1} n! = \frac{b_{n, n} n!}{3n - 2} = \frac{3^n(n!)^2}{3n - 2}\,d_{2n}(0).
	\]
	This proves~\eqref{eq:TC-d-exact-main}.
\end{proof}
For $N \ge 3$ and $m \in \mathbb{Z} \setminus \Lambda_N$ it will be convenient to set
\[
	c^{\downarrow}_{N, m} = c^{\uparrow}_{N, m} = 0.
\]
We will use this convention throughout the paper.

\subsection{The Pons--Batle formula}

We recall several bounds and identities of the numbers $TC_{n, k}$ of tree-child networks with $n$ labelled leaves and $k$ reticulation nodes. In particular, we discuss the celebrated Pons--Batle formula and state some consequences.

For integers $r \ge 0$ and $0 \le k \le r$, let $\cA_r^{(k)}$ be the set of words on $\Xi_r$ satisfying the prefix condition~\eqref{eq:prefix-condition}  such that
\[
	|w|_j = \begin{cases}
		3, & 1 \le j \le k, \\
		2, & k < j \le r.
	\end{cases}
\]
Set $a_r^{(k)} = |\cA_r^{(k)}|$, with $\cA_0^{(0)}$ consisting only of the empty word. In particular,
\[
	\cA_r^{(r)} = \cA_r, \qquad a_r^{(r)} = a_r, \qquad a_0^{(0)} = 1.
\]
The word counts satisfy the recurrence of Pons and Batle~\cite[Prop.~4, Eq.~(3)]{PonsBatle2021}:
\begin{align}
	\label{eq:pb-word-recurrence}
	a_r^{(k)} = a_r^{(k - 1)} + (2r + k - 1)a_{r - 1}^{(k)}, \qquad r \ge 1, \quad 0 \le k \le r,
\end{align}
with $a_0^{(0)} = 1$ and $a_r^{(k)} = 0$ for $r \ge 0$ and $k \notin \{0, \ldots, r\}$. Furthermore, Pons and Batle~\cite[Conj.~1, Eq.~(2)]{PonsBatle2021} conjectured that
\begin{align}
	\label{eq:pons-batle}
	TC_{n, k} = \frac{n!}{(n - k)!}\,a_{n - 1}^{(k)}, \qquad n \ge 1, \quad 0 \le k \le n - 1.
\end{align}
Equation~\eqref{eq:pons-batle} was proved by Lin, Liu, Liu, Liu, and Xin~\cite{arXiv260109551}.  A subsequent combinatorial proof was given by Yu and Zhang~\cite{arXiv260904979}. We express this equation in terms of the coefficients in the Fuchs--Yu--Zhang recurrence.

\begin{lemma}
	\label{lem:all-reticulation-classes-main}
	For $n \ge 1$ and $0 \le j \le n - 1$,
	\begin{align}
		\label{eq:all-reticulation-classes-main}
		TC_{n, n - 1 - j} = \frac{3^n(n!)^2}{(j + 1)!(3n - j - 2)}\,d_{2n - j}(j).
	\end{align}
\end{lemma}
\begin{proof}
	We are going to verify that
	\begin{align}
		\label{eq:pb-array-identification}
		a_r^{(k)} = \frac{b_{r + 1, k + 1}}{2r + k + 1}, \qquad r \ge 0, \quad 0 \le k \le r.
	\end{align}
	We proceed by induction on $r$ and, within each row, on $k$. For $r = 0$, the identity follows from $a_0^{(0)} = b_{1, 1} = 1$. For $r \ge 1$, applying~\eqref{eq:b-local} with indices $r + 1$ and $k + 1$ gives
	\begin{align*}
		\frac{b_{r + 1, k + 1}}{2r + k + 1} = \frac{b_{r + 1, k}}{2r + k} + b_{r, k + 1}
		= a_r^{(k - 1)} + (2r + k - 1)a_{r - 1}^{(k)}
		= a_r^{(k)}.
	\end{align*}
	The second equality uses the induction hypotheses and the zero conventions: at $k = 0$, the first summand vanishes, and at $k = r$, the second summand vanishes. The last equality is~\eqref{eq:pb-word-recurrence}. This proves~\eqref{eq:pb-array-identification}.

	Applying~\eqref{eq:pons-batle} and then~\eqref{eq:pb-array-identification}, we obtain
	\[
		TC_{n, k} = \frac{n!}{(n - k)!}\,\frac{b_{n, k + 1}}{2n + k - 1}, \qquad n \ge 1, \quad 0 \le k \le n - 1.
	\]
	Set $k = n - 1 - j$. The indices $N = 2n - j$ and $m = j$ satisfy $m \in \Lambda_N$, and~\eqref{eq:d-transform} gives
	\[
		b_{n, n - j} = 3^n n!\,d_{2n - j}(j).
	\]
	Consequently,
	\[
		TC_{n, n - 1 - j} = \frac{n!}{(j + 1)!}\,\frac{b_{n, n - j}}{3n - j - 2} = \frac{3^n(n!)^2}{(j + 1)!(3n - j - 2)}\,d_{2n - j}(j),
	\]
	as required.
\end{proof}

Fuchs, Yu and Zhang \cite[Eq.~(4)]{zbMATH07307289} observed the following bound:
\begin{proposition}
	\label{lem:reticulation-factorial-bound-main}
	For $n \ge 1$ and $0 \le j \le n - 1$,
	\begin{align}
		\label{eq:reticulation-factorial-bound-main}
		\frac{TC_{n, n - 1 - j}}{TC_{n, n - 1}} \le \frac{1}{2^j j!}.
	\end{align}
\end{proposition}

We use this bound, later on, in Section~\ref{sec:enumeration} to show that classes with $j>\log n$ contribute $O(n^{-q})$ to $TC_n/TC_{n,n-1}$ for every fixed $q>0$.

\section{An operator formulation of the Fuchs--Yu--Zhang recurrence}
\label{sec:opf}

We express the Fuchs--Yu--Zhang recurrence as a sequence of linear maps and combine consecutive steps to obtain operators on vectors indexed by even integers. We derive the matrix representations of these operators and estimate their column sums and coefficients.

\subsection{Two-step operator and its boundary terms}

For each $N \geq 3$, define the linear transformation
\begin{align*}
	\mT_N : \ndR^{\Lambda_{N - 1}} \longrightarrow \ndR^{\Lambda_N}, \qquad f \longmapsto \left(c^{\downarrow}_{N, m} f(m + 1) + c^{\uparrow}_{N, m} f(m - 1)\right)_{m \in \Lambda_N},
\end{align*}
where $f(i) := 0$ whenever $i \notin \Lambda_{N - 1}$. By Lemma~\ref{lem:d-recurrence}, it follows that
\begin{align}
	\label{eq:onesteprec}
	d_N = \mT_N d_{N - 1}.
\end{align}

From now on, suppose that $N \ge 4$ is an even integer. Set
\begin{align*}
	\mK_N : \ndR^{\Lambda_{N - 2}} \longrightarrow \ndR^{\Lambda_N}, \qquad f \longmapsto \mT_N \mT_{N - 1} f.
\end{align*}
Hence, by Lemma~\ref{lem:d-recurrence},
\begin{align}
	\label{eq:knd}
	\mK_N d_{N - 2} = \mT_N \mT_{N - 1} d_{N - 2} = d_N.
\end{align}
Recall that
\[
	\Lambda_N = \{0, 2, \ldots, N - 2\}, \qquad \Lambda_{N - 1} = \{1, 3, \ldots, N - 3\}, \qquad \Lambda_{N - 2} = \{0, 2, \ldots, N - 4\}.
\]
For every $f \in \mathbb{R}^{\Lambda_{N - 2}}$ and $m \in \Lambda_N$, composition gives
\begin{align}
	\label{eq:K-composition}
	(\mK_N f)(m) &= c^{\downarrow}_{N, m} \left(c^{\downarrow}_{N - 1, m + 1} f(m + 2) + c^{\uparrow}_{N - 1, m + 1} f(m)\right) \\
	& \quad + c^{\uparrow}_{N, m} \left(c^{\downarrow}_{N - 1, m - 1} f(m) + c^{\uparrow}_{N - 1, m - 1} f(m - 2)\right). \notag
\end{align}
Here $c^{\downarrow}$ and $c^{\uparrow}$ are the coefficients in~\eqref{eq:d-recurrence-main}. We retain the conventions $c^{\downarrow}_{N - 1, j} = c^{\uparrow}_{N - 1, j} = 0$ for $j \notin \Lambda_{N - 1}$ and $f(j) = 0$ for $j \notin \Lambda_{N - 2}$.

For those indices $m \in \Lambda_N$ with $2 \le m \le N - 6$, all three indices $m - 2, m, m + 2$ belong to $\Lambda_{N - 2}$. Substituting the coefficient formulas into~\eqref{eq:K-composition} yields
\begin{align}
	\label{eq:K-tridiagonal-main}
	(\mK_N f)(m) = k_N^-(m)f(m - 2) + k_N^0(m)f(m) + k_N^+(m)f(m + 2),
\end{align}
where
\begin{align}
	\label{eq:k-plus-main}
	k_N^+(m) &= c^{\downarrow}_{N, m} c^{\downarrow}_{N - 1, m + 1} = \frac{3N + m - 4}{3N + m - 8}, \\
	\label{eq:k-zero-main}
	k_N^0(m) &= c^{\downarrow}_{N, m} c^{\uparrow}_{N - 1, m + 1} + c^{\uparrow}_{N, m} c^{\downarrow}_{N - 1, m - 1} = \frac{2(3N + m - 9)(3N + m - 4)}{3(N + m)(3N + m - 10)}, \\
	\label{eq:k-minus-main}
	k_N^-(m) &= c^{\uparrow}_{N, m} c^{\uparrow}_{N - 1, m - 1} = \frac{(3N + m - 8)(3N + m - 4)}{9(N + m)(N + m - 2)}.
\end{align}

At the boundary, we use~\eqref{eq:K-composition} with the zero conventions above. For $N \ge 6$, the only coefficient of a coordinate indexed by $\Lambda_{N - 2}$ that differs from these rational expressions is the coefficient of $f(0)$ in $(\mK_N f)(0)$: since $c^{\downarrow}_{N - 1, -1} = 0$, it equals $c^{\downarrow}_{N, 0} c^{\uparrow}_{N - 1, 1} = (3N - 4)/(3N)$. At the upper boundary, the omitted terms involve only coordinates of $f$ outside $\Lambda_{N - 2}$.

For $N \geq 6$, direct computation from $\mK_N = \mT_N \mT_{N - 1}$ at the boundary coordinates $m \in \{0, N - 4, N - 2\}$ gives
\begin{align}
	\label{eq:K-wall-main}
	(\mK_N f)(0) &= \frac{3N - 4}{3N - 8}\,f(2) + \frac{3N - 4}{3N}\,f(0), \\
	(\mK_N f)(N - 4) &= \frac{4}{9}\,f(N - 6) + \frac{2(4N - 13)}{3(2N - 7)}\,f(N - 4), \\
	(\mK_N f)(N - 2) &= \frac{(2N - 3)(2N - 5)}{9(N - 1)(N - 2)}\,f(N - 4).
\end{align}
The first and third identities also hold for $N = 4$, with $f(2) = 0$ since $\Lambda_2 = \{0\}$. The second requires $N \ge 6$, as its output index $N - 4$ coincides with $0$ when $N = 4$.

For $N = 4$, we have $\Lambda_2 = \{0\}$ and $\Lambda_4 = \{0, 2\}$, so only the coordinate $f(0)$ contributes. Computing directly from $\mK_4 = \mT_4 \mT_3$, see Equation \eqref{eq:K-composition}, we obtain
\begin{align*}
	(\mK_4 f)(0) &= c^{\downarrow}_{4, 0} c^{\uparrow}_{3, 1} f(0) = \frac{8}{6} \cdot \frac{1}{2} f(0) = \frac{2}{3} f(0), \\
	(\mK_4 f)(2) &= c^{\uparrow}_{4, 2} c^{\uparrow}_{3, 1} f(0) = \frac{10}{18} \cdot \frac{1}{2} f(0) = \frac{5}{18} f(0).
\end{align*}

We extend the rational expressions for $k_N^-$, $k_N^0$, and $k_N^+$ wherever they are well-defined. For every even integer $N \geq 4$, with rows and columns indexed in increasing order, the matrix
\[
	[\mK_N] \in \ndR^{\Lambda_N \times \Lambda_{N - 2}}
\]
has $N/2$ rows, $N/2 - 1$ columns, and is given by
\smallskip
\begin{align}
	\label{eq:kdistinct}
	[\mK_N]_{\ell, m} =
	\begin{cases}
		\dfrac{3N - 4}{3N}, & \ell = m = 0, \\[2mm]
		k_N^+(\ell), & m = \ell + 2, \\
		k_N^0(\ell), & m = \ell, \ \ell > 0, \\
		k_N^-(\ell), & m = \ell - 2, \\
		0, & \text{otherwise}.
	\end{cases}
\end{align}
Here
\[
	\Lambda_N = \{0, 2, \ldots, N - 2\}, \qquad \Lambda_{N - 2} = \{0, 2, \ldots, N - 4\},
\]
index the rows and columns, respectively. In particular, the argument of each coefficient $k_N^\pm(\ell)$ or $k_N^0(\ell)$ is the row index $\ell$. The entry at $\ell = m = 0$ is exceptional:
\begin{align}
	\label{eq:except}
	[\mK_N]_{0, 0} = \frac{3N - 4}{3N} \ne k_N^0(0).
\end{align}
Formula~\eqref{eq:kdistinct} holds, in particular, for the two smallest even values of $N \geq 4$:
\begin{align}
	\label{eq:k4k6}
	[\mK_4] =
	\begin{pmatrix}
		\dfrac{2}{3}\\[2mm]
		\dfrac{5}{18}
	\end{pmatrix},
	\qquad
	[\mK_6] =
	\begin{pmatrix}
		\dfrac{7}{9} & \dfrac{7}{5}\\[2mm]
		\dfrac{4}{9} & \dfrac{22}{15}\\[2mm]
		0 & \dfrac{7}{20}
	\end{pmatrix}.
\end{align}
For sufficiently large even $N$, the matrix has the form shown below.

{\small
	\begin{align}
		\label{eq:operator}
		[\mK_N]
		=
		\begin{pNiceMatrix}[first-row,last-col]
			0 & 2 & 4 & \cdots & N - 8 & N - 6 & N - 4 & \\[2mm]
			\dfrac{3N - 4}{3N} & k_N^+(0) & 0 & \cdots & 0 & 0 & 0 & 0 \\[2mm]
			k_N^-(2) & k_N^0(2) & k_N^+(2) & \cdots & 0 & 0 & 0 & 2 \\
			0 & k_N^-(4) & k_N^0(4) & \ddots & \vdots & \vdots & \vdots & 4 \\
			\vdots & \ddots & \ddots & \ddots & \ddots & \vdots & \vdots & \vdots \\
			0 & \cdots & 0 & \cdots & k_N^-(N - 6) & k_N^0(N - 6) & k_N^+(N - 6) & N - 6 \\
			0 & \cdots & 0 & \cdots & 0 & k_N^-(N - 4) & k_N^0(N - 4) & N - 4 \\
			0 & \cdots & 0 & \cdots & 0 & 0 & k_N^-(N - 2) & N - 2
		\end{pNiceMatrix}.
	\end{align}
}
\medskip

\noindent For $m \in \Lambda_{N - 2}$, let
\begin{align}
	\label{eq:columnsum}
	\cQ_N(m) = \sum_{\ell \in \Lambda_N} [\mK_N]_{\ell, m}.
\end{align}
Thus $\cQ_N(m)$ is the sum of column $m$.

\subsection{Bounds on coefficients and column sums}

We record bounds on the coefficients and column sums of the matrix representation of $\mK_N$.

\begin{lemma}
	\label{lem:kcoef}
	For even $N \ge 8$ and even $0 \le m \le N - 2$,
	\begin{align*}
		0 < k_N^+(m) - 1 \le \frac{2}{N}, \qquad 0 < k_N^0(m) < 2, \qquad 0 < k_N^-(m) < 1.
	\end{align*}
\end{lemma}
\begin{proof}
	All factors in the coefficient formulas~\eqref{eq:k-plus-main}--\eqref{eq:k-minus-main} are positive in the stated range. In particular, $k_N^0(m), k_N^{-}(m) > 0$. By an elementary calculation, we have for all even $N \ge 8$ and $0 \le m \le N - 2$
	\begin{align*}
		k_N^+(m) &= 1 + \frac{4}{3N + m - 8}, \\
		k_N^0(m) &= 2 - \frac{2m(6N + 2m - 17) + 18(N - 4)}{3(N + m)(3N + m - 10)} < 2, \\
		k_N^-(m) &= 1 - \frac{2m(6N + 4m - 3) + 18N - 32}{9(N + m - 2)(N + m)} < 1.
	\end{align*}
	The numerators and denominators of the fractions are positive. Hence
	\[
		0 < k_N^+(m) - 1 \le \frac{4}{3N + m - 8} \le \frac{2}{N}.
	\]
\end{proof}

\begin{lemma}
	\label{lem:columns}
	For all even $N \ge 8$ and even $2 \le m \le N - 4$
	\begin{align*}
		0 < \cQ_N(0) < 2, \qquad 
		0 < \cQ_N(m) \le 4 + \frac{2}{N} - \frac{m}{3N}.
	\end{align*}
\end{lemma}
\begin{proof}
	For $m = 0$, the only non-zero entries of the column have indices zero and two. By~\eqref{eq:kdistinct} (or \eqref{eq:operator})
	\[
		\cQ_N(0) = \frac{3N - 4}{3N} + k_N^-(2) < 2,
	\]
	since $k_N^-(2) < 1$ by Lemma~\ref{lem:kcoef}.

	For $2 \le m \le N - 4$, we have by~\eqref{eq:kdistinct} (or \eqref{eq:operator})
	\[
		\cQ_N(m) = k_N^+(m - 2) + k_N^0(m) + k_N^-(m + 2) > 0.
	\]
	Lemma~\ref{lem:kcoef} entails that
	\[
		k_N^+(m - 2) + k_N^0(m) \le 3 + 2/N.
	\]
	Furthermore,
	\begin{align*}
		k_N^-(m + 2) = \left(1 - \frac{2m + 6}{3(N + m)}\right) \left(1 - \frac{2m + 8}{3(N + m + 2)}\right) \le 1 - \frac{2m + 6}{3(N + m)} \le 1 - \frac{m}{3N}.
	\end{align*}
	For the first inequality we used that both factors belong to $]0, 1]$. For the second we used that $N + m \le 2N$ and $2m + 6 \ge 2m$. Thus
	\[
		\cQ_N(m) \le 4 + \frac{2}{N} - \frac{m}{3N}.
	\]
	Adding the bounds for $k_N^+(m-2)+k_N^0(m)$ and $k_N^-(m+2)$ gives the claimed bound for $\cQ_N(m)$.
\end{proof}

\section{Airy profiles}
\label{sec:profiles}

In this section we establish two properties of the Dirichlet Airy operator needed for the comparison in Section~\ref{sec:comparison}. Proposition~\ref{prop:kernel} gives upper bounds on its heat kernel, and Proposition~\ref{prop:orthogonal} identifies its spectral gap $\lambda_2-\lambda_1$. In Proposition~\ref{prop:formal-profile-main}, we construct the successive terms of a formal solution of the normalised recurrence, starting from the eigenfunction $\phi$ associated with $\lambda_1$. Lemma~\ref{lem:resid} then bounds the residual at each truncation order $M\ge 2$.

\subsection{Estimates on the Airy function}

We denote by $\Ai(x)$ the Airy function (see, e.g., \cite[Ch.~9, Sec.~9.2 and~9.7]{zbMATH05765058}), that is, the unique solution of
\[
	y''(x) = xy(x)
\]
normalised by the asymptotic relation
\begin{align}
	\label{eq:asymptotic_airy}
	\Ai(x) \sim \frac{1}{2\sqrt{\pi}} x^{-1/4} \exp\left(-\frac{2}{3} x^{3/2}\right), \qquad \text{ as } x \to +\infty.
\end{align}
The solution extends analytically to the entire complex plane. The classical asymptotic formulas of $\Ai$ and $\Ai'$ (see, e.g., \cite[Ch.~9, Sec.~9.7]{zbMATH05765058}) give
\begin{align}
	\label{eq:airybound}
	\Ai(x) = O\!\left(x^{-1/4} e^{-2x^{3/2}/3}\right), \qquad \Ai'(x) = O\!\left(x^{1/4} e^{-2x^{3/2}/3}\right).
\end{align}
Let $\alpha_1 < 0$ denote the largest zero of $\Ai$.  All the zeros of $\Ai$ are real, simple, and negative.  See, for instance, \cite[Ch.~9, Sec.~9.9]{zbMATH05765058}.  Set $\sigma = \left(2/3\right)^{1/3}$ and
\begin{align}
	\label{eq:phi-main}
	\phi(x) = \Ai(\alpha_1 + \sigma x).
\end{align}
Since $\Ai''(x) = x\Ai(x)$, differentiation gives
\[
	\phi''(x) = \sigma^2 \Ai''(\alpha_1 + \sigma x) = \sigma^2(\alpha_1 + \sigma x)\Ai(\alpha_1 + \sigma x).
\]
Thus, since $\sigma^3 = 2/3$, we have
\begin{align}
	\label{eq:airy-ode-main}
	\phi''(x) = \left(a + \frac{2}{3} x\right)\phi(x), \qquad \text{ with } a = \sigma^2 \alpha_1 < 0.
\end{align}
More generally, every derivative of $\phi$ can be expressed as a linear combination of $\phi$ and $\phi'$. To make this reduction explicit, define, recursively, polynomials $U_j$ and $V_j$ by
\[
	U_0 = 1, \qquad V_0 = 0, \qquad U_1 = 0, \qquad V_1 = 1,
\]
and, for $j \ge 1$, by
\[
	U_{j + 1} = U_j' + \left(a + \frac{2}{3} x\right)V_j, \qquad \text{ and } \qquad V_{j + 1} = U_j + V_j'.
\]
Using this recurrence we obtain the following lemma.

\begin{lemma}\label{lem:airy-profile-derivatives}
	For every integer $j \ge 0$,
	\begin{align}
		\label{eq:Airy_derivatives}
		\phi^{(j)}(x) = U_j(x)\phi(x) + V_j(x)\phi'(x).
	\end{align}
	Moreover, for each $j \ge 0$ there are constants $C_j, c_j > 0$ with
	\begin{align}
		\label{eq:Airy_derivatives_estimates}
		|\phi^{(j)}(x)| \le C_j e^{-c_j x^{3/2}}, \qquad x \ge 0,
	\end{align}
	The function $\phi$ is positive on $]0, \infty[$ with $\phi(0) = 0$ and $\phi'(0) = \sigma\Ai'(\alpha_1) > 0$.
\end{lemma}
\begin{proof}
	The identity~\eqref{eq:Airy_derivatives} follows by induction. It holds for $j = 0, 1, 2$ by the definitions of $U_j$ and $V_j$ and \eqref{eq:airy-ode-main}.  If it holds for some $j \ge 2$, differentiation and \eqref{eq:airy-ode-main} give
	\begin{align*}
		\phi^{(j + 1)}(x) &= \left(U_j'(x) + \left(a + \frac{2}{3} x\right)V_j(x)\right)\phi(x) + \left(U_j(x) + V_j'(x)\right)\phi'(x)\\
		&= U_{j + 1}(x)\phi(x) + V_{j + 1}(x)\phi'(x).
	\end{align*}
	For instance, differentiating the Airy equation once and twice gives
	\begin{align*}
		\phi'''(x)
		= \frac{2}{3} \phi(x) + \left(a + \frac{2}{3} x\right)\phi'(x), \quad \text{ and } \quad
		\phi^{(4)}(x) = \left(a + \frac{2}{3} x\right)^2 \phi(x) + \frac{4}{3} \phi'(x).
	\end{align*}
	Recall that $a = \sigma^2 \alpha_1$. Since $U_j$ and $V_j$ are polynomials, the decay estimates in~\eqref{eq:airybound}, applied at $\alpha_1 + \sigma x$, imply~\eqref{eq:Airy_derivatives_estimates}. Indeed, each derivative is a polynomial combination of $\phi$ and $\phi'$, and every fixed polynomial factor may be absorbed by decreasing the exponential constant.

	Using $\phi(x) = \Ai(\alpha_1 + \sigma x)$ and $\Ai(\alpha_1) = 0$ it follows that $\phi(0) = 0$ and $\phi'(0) = \sigma\Ai'(\alpha_1)$. The zero $\alpha_1$ is simple, so $\Ai'(\alpha_1) \neq 0$. Since $\alpha_1$ is the largest zero of $\Ai$, the function $\Ai$ has no zeros in $]\alpha_1, \infty[$. Hence $\Ai(x)$ is positive on $]\alpha_1, \infty[$, which implies $\Ai'(\alpha_1) > 0$ and thus $\phi'(0) > 0$. Furthermore, $\phi(x) > 0$ for $x > 0$.
\end{proof}

\subsection{Limiting Airy semigroup}

Let $(B_t)_{t \ge 0}$ be standard Brownian motion. For a starting point $x > 0$, set
\[
	Y_{t, x} = x + \sqrt{2} B_t, \qquad \tau_0 = \inf \{t \ge 0 : Y_{t, x} = 0\}.
\]
For $f \in L^2(]0, \infty[)$ and $t \ge 0$ set
\begin{align}
	\label{eq:airytrans}
	(\mP_t f)(x) = e^{-at} \Exb{f(Y_{t, x})\exp\left(-\frac{2}{3} \int_0^t Y_{s, x}\,\dd s\right)\mathbf{1}_{\{t < \tau_0\}}}, \qquad x > 0.
\end{align}
Here $a = \sigma^2 \alpha_1 < 0$ is defined in~\eqref{eq:airy-ode-main}. The family of operators $(\mP_t)_{t \ge 0}$ is a special case of a Dirichlet-Schr\"{o}dinger semigroup, see~\cite[Ch.~1, Eq.~(3.2)]{zbMATH01220665}. The indicator discards paths that reach zero by time $t$, while the exponential gives less weight to paths with a larger area under $Y$.

We collect the main properties of $(\mP_t)_{t \ge 0}$ and refer the reader to~\cite{zbMATH01220665} for further details. Recall that a family $(T_t)_{t \ge 0}$ of bounded linear operators on a Banach space $X$ is a semigroup if
\[
	T_0 = I, \qquad \text{ and } \qquad T_{s + t} = T_s T_t, \qquad s, t \ge 0,
\]
where $I$ denotes the identity operator. Thus applying $T_t$ and then $T_s$ has the same effect as applying $T_{s + t}$. A semigroup $(T_t)_{t \geq 0}$ is strongly continuous if for any $f \in X$ we have
\[
	T_t f \rightarrow f, \qquad \text{ as } t\downarrow0,
\]
in the space $X$. When $(T_t)_{t \ge 0}$ is strongly continuous its generator\footnote{This is the sign convention used in~\cite{zbMATH01220665}.} is the linear operator defined by
\[
	Af = \lim_{t\downarrow0} \frac{f - T_t f}{t}.
\]
Its domain $D(A)$ consists of those $f \in X$ for which this limit exists in $X$. A contraction semigroup is a semigroup $(T_t)_{t \geq 0}$ such that the norm of $T_t f$ is at most the norm of $f$, for every $f$ in $X$ and every $t \ge 0$.

\begin{proposition}
	\label{prop:selfad}
	The family $(\mP_t)_{t \ge 0}$ is a strongly continuous semigroup on $L^2(]0, \infty[)$. Each operator $\mP_t$ is self-adjoint. Thus, for any $f, g \in L^2(]0, \infty[)$ and $t \ge 0$, we have
	\[
		\langle\mP_t f, g\rangle_2 = \langle f, \mP_t g\rangle_2.
	\]
\end{proposition}

\begin{proof}
	Set $\mQ_t = e^{at/2} \mP_{t/2}$. Since $(Y_{s/2, x})_{s \ge 0} \eqdist (x + B_s)_{s \ge 0}$ and
	\[
		\frac{2}{3} \int_0^{t/2} Y_{r, x}\,\dd r = \frac{1}{3} \int_0^t Y_{s/2, x}\,\dd s,
	\]
	$\mQ_t$ has the form of the Feynman--Kac operator in~\cite[Ch.~1, Eq.~(3.2)]{zbMATH01220665}, with $U = ]0, \infty[$ and potential $V(y) = y/3$, $y > 0$, in the notation used there.\footnote{Equation and theorem numbering in this reference restarts in each chapter.}  By~\cite[Ch.~1, Eq.~(3.2)]{zbMATH01220665} it follows that $(\mQ_t)_{t \ge 0}$ is a strongly continuous semigroup whose operators are self-adjoint.  By~\cite[Ch.~1, Prop. 3.3]{zbMATH01220665} we have that $(\mQ_t)_{t \ge 0}$  is a contraction semigroup.

	Since $\mP_t = e^{-at} \mQ_{2t}$ it readily follows that $(\mP_t)_{t \ge 0}$ is a semigroup with self-adjoint operators. For any $f \in L^2(]0, \infty[)$
	\[
		\|\mP_t f - f\|_2 \le e^{-at}\|\mQ_{2t} f - f\|_2 + |e^{-at} - 1|\,\|f\|_2 \longrightarrow 0, \qquad \text{ as } t \downarrow0.
	\]
	Hence $(\mP_t)_{t \ge 0}$ is also strongly continuous. This concludes the proof.
\end{proof}

Let $(B_{x, y}^{2t}(s))_{0 \le s \le 2t}$ denote a Brownian bridge from $x$ to $y$ in time $2t$. We may realise $B_{x, y}^{2t}$ by
\[
	B_{x, y}^{2t}(s) = x + \frac{s}{2t}(y - x) + B_s - \frac{s}{2t} B_{2t}, \qquad 0 \le s \le 2t.
\]
Set
\begin{align*}
	J_t := \int_0^{2t} B_{x, y}^{2t}(s)\,\dd s = t(x + y) + Z_t, \qquad \text{ and } \qquad Z_t := \int_0^{2t} B_s\,\dd s - t B_{2t}.
\end{align*}
For $t > 0$, let
\begin{align}
	\label{eq:bmdensity}
	p_{2t}(x, y) := \frac{1}{\sqrt{4\pi t}} \exp\left(-\frac{(x - y)^2}{4t}\right).
\end{align}
denote the transition probability density of Brownian motion on $\ndR$ at time $2t$. Set
\begin{align}
	\label{eq:ktkernel}
	K_t(x, y) := e^{-at} p_{2t}(x, y) \Exb{e^{-J_t/3} \mathbf{1}_{\{\min_{0 \le s \le 2t} B_{x, y}^{2t}(s) > 0\}}}, \qquad x,y>0.
\end{align}

\begin{proposition}
	\label{prop:kernel}
	The mapping $(t, x, y) \mapsto K_t(x, y)$ is continuous for $t, x, y > 0$. The function $K_t(\cdot, \cdot)$ is the integral kernel of $\mP_t$, that is, for each $f \in L^2(]0, \infty[)$,
	\begin{align}
		\label{eq:airykernel}
		(\mP_t f)(x) = \int_0^\infty K_t(x, y) f(y) \dd y, \qquad K_t(x, y) = K_t(y, x).
	\end{align}
	For $t > 0$, this formula extends $\mP_t$ to $L^1(]0, \infty[)$ with $\|\mP_t f\|_1 \le e^{-at} \|f\|_1$. Set $\mP_0 = \mathrm{Id}$ on this space. For all $t, x, y > 0$,
	\begin{align}
		\label{eq:killed}
		0 \le K_t(x, y) &\le e^{-at} \bigl(p_{2t}(x, y) - p_{2t}(x, -y)\bigr), \\
		\label{eq:bridgebd}
		K_t(x, y) &\le \frac{1}{\sqrt{4\pi t}} \exp\left(-\frac{(x - y)^2}{4t} - at - \frac{t(x + y)}{3} + \frac{t^3}{27}\right).
	\end{align}
	Consequently, for every $0 < t_0 < t_1 < \infty$, there are constants $c, C > 0$ such that
	\begin{align}
		\label{eq:bridgeunif}
		K_t(x, y) \le C \exp\left(-c(x + y) - \frac{(x - y)^2}{4t_1}\right), \qquad t_0 \le t \le t_1.
	\end{align}
\end{proposition}
\begin{proof}
	Continuity follows from~\cite[Sec.~1.3, Prop.~3.5]{zbMATH01220665}, and~\cite[Sec.~1.3, Eq.~(3.4) and Prop.~3.1]{zbMATH01220665} gives~\eqref{eq:airykernel} on $L^2(]0, \infty[)$.

	Let $t, x > 0$. By the reflection principle we have on $]0, \infty[$
	\[
		\Pr{Y_{t, x} \in \dd y, \, t < \tau_0} = \bigl(p_{2t}(x, y) - p_{2t}(x, -y)\bigr) \dd y.
	\]
	On the event $t < \tau_0$ we have $Y_{s, x} > 0$ and hence $\exp\Bigl(-\frac{2}{3} \int_0^t Y_{s, x}\,\dd s\Bigr) \le 1$ for all $0 \le s \le t$. For any bounded interval $I \subset ]0, \infty[$ we can take $f = \mathbf{1}_I$ in~\eqref{eq:airytrans}, yielding by~\eqref{eq:airykernel}
	\begin{align}
		\label{eq:nocontra}
		\int_I K_t(x, y) \dd y \le e^{-at} \Pr{Y_{t, x} \in I, \, t < \tau_0} = e^{-at} \int_I \bigl(p_{2t}(x, y) - p_{2t}(x, -y)\bigr) \dd y.
	\end{align}
	Both integrands are continuous in $y$. If the upper bound in~\eqref{eq:killed} fails at one point, integrating over a sufficiently small interval around that point would contradict~\eqref{eq:nocontra}.

	For $y > 0$, we have by symmetry
	\[
		\int_0^\infty p_{2t}(x, y) \dd x = \int_0^\infty p_{2t}(y, x) \dd x \le 1.
	\]
	By~\eqref{eq:killed} it follows that
	\[
		\int_0^\infty K_t(x, y) \dd x \le e^{-at}
	\]
	For $f \in L^1(]0, \infty[)$ it follows by Tonelli's theorem that
	\begin{align*}
		\int_0^\infty \int_0^\infty K_t(x, y) |f(y)| \dd y \dd x = \int_0^\infty |f(y)| \left(\int_0^\infty K_t(x, y) \dd x\right) \dd y \le e^{-at} \|f\|_1.
	\end{align*}
	The integral in~\eqref{eq:airykernel} therefore converges absolutely for almost every $x > 0$, and $\|\mP_t f\|_1 \le e^{-at} \|f\|_1$.

	It\^{o} integration by parts yields
	\[
		\int_0^{2t} B_s\,\dd s = 2tB_{2t} - \int_0^{2t} s\,\dd B_s.
	\]
	Hence
	\[
		Z_t = \int_0^{2t} (t - s)\,\dd B_s.
	\]
	Since the integrand is deterministic, $Z_t$ is a centred Gaussian, and the It\^{o} isometry gives
	\begin{align*}
		\operatorname{Var}(Z_t) = \int_0^{2t} (t - s)^2\,\dd s = \int_{-t}^{t} u^2\,\dd u = \frac{2t^3}{3}.
	\end{align*}
	Using the moment generating function for the normal distribution it follows that
	\begin{align*}
		\Exb{\exp(-J_t/3)} = \exp\left(-\frac{t(x + y)}{3}\right) \Exb{\exp(-Z_t/3)} = \exp\left(-\frac{t(x + y)}{3} + \frac{t^3}{27}\right).
	\end{align*}
	Since
	\begin{align*}
		0 \le K_t(x, y) &\le e^{-at} p_{2t}(x, y)\Exb{\exp(-J_t/3)}
	\end{align*}
	we have thus verified~\eqref{eq:bridgebd}. If $t_0 \le t \le t_1$, then for a suitable constant $C > 0$ and $c = t_0/3$ we have
	\[
		\frac{1}{\sqrt{4\pi t}} e^{-at + t^3/27} \le C, \qquad \frac{t(x + y)}{3} \ge \frac{t_0(x + y)}{3}, \qquad \frac{(x - y)^2}{4t} \ge \frac{(x - y)^2}{4t_1}.
	\]
	Hence~\eqref{eq:bridgeunif} follows.
\end{proof}

We write $C_c^\infty(]0, \infty[)$ for the space of infinitely differentiable functions with compact support contained in $]0, \infty[$. We say that $f \in L^2(]0, \infty[)$ belongs to the Sobolev space $H_0^1(]0, \infty[)$  when its weak derivative is in $L^2(]0, \infty[)$ and its continuous representative satisfies $\lim_{t \downarrow 0} f(t) = 0$.

Define the symmetric bilinear form
\begin{align}
	\label{eq:form}
	\mathcal{E}(u, h) = \int_0^\infty u'h'\,\dd x + \frac{2}{3} \int_0^\infty xuh\,\dd x, \qquad u, h \in D(\mathcal{E})
\end{align}
with domain
\begin{align}
	\label{eq:formdom}
	D(\mathcal{E}) = \{u \in H_0^1(]0, \infty[) : \sqrt{x}\,u \in L^2(]0, \infty[)\}.
\end{align}

\begin{proposition}
	\label{prop:generator}
	Let $\cH$ be the  generator of $(\mP_t)_{t \ge 0}$. The domain $D(\cH)$ is given by all $u \in D(\cE)$ such that there exists $v \in L^2(]0, \infty[)$ with
	\begin{align}
		\label{eq:formop}
		\mathcal{E}(u, h) = \langle v, h\rangle_2, \qquad \text{for any } h \in D(\mathcal{E}).
	\end{align}
	We have
	\[
		\mathcal{E}(f, h) = \langle \cH f - af, h\rangle_2, \qquad f \in D(\cH), \quad h \in D(\mathcal{E}).
	\]
	For every $f \in D(\cH)$ the weak second derivative $f''$ exists and belongs to $L^2_{loc}(]0, \infty[)$. The  generator acts on $f$ by
	\[
		\cH f = -f'' + \left(\frac{2x}{3} + a\right)f
	\]
	as an identity in $L^2(]0, \infty[)$.
\end{proposition}
\begin{proof}
	As in the proof of Proposition~\ref{prop:selfad}, \cite[Ch.~1, Prop.~3.3, p.~16]{zbMATH01220665} identifies $\mQ_{2t} = e^{at} \mP_t$, $t \ge 0$, as a strongly continuous contraction semigroup of self-adjoint operators.

	Hence the results~\cite[Ch.~1, Thm.~4.9 and Thm. 4.11]{zbMATH01220665} associate a bilinear form to $(\mQ_t)_{t \ge 0}$ which, up to a time change $t \mapsto 2t$, is precisely given by~\eqref{eq:form} with domain~\eqref{eq:formdom}. For the explicit description of this domain, see~\cite[Ex.~1.2.2, Eqs.~(1.2.6)--(1.2.9), pp.~9--11]{FukushimaOshimaTakeda2011}, taking $I = ]0, \infty[$, $m(\dd x) = \dd x$ and $k(\dd x) = x\,\dd x/3$ in the notation of that source. The bilinear form in that reference is $\mathcal{E}/2$, which has the same domain.

	The  generator of $(e^{at} \mP_t)_{t \ge 0}$ is $\cH - aI$, with domain $D(\cH)$. The characterisation of the  generator associated with $\mathcal{E}$, see~\cite[Ch.~1, Prop.~4.6]{zbMATH01220665}, together with the first representation theorem~\cite[Ch.~VI, Thm.~2.1, parts i) and iii)]{Kato}, gives  Criterion~\eqref{eq:formop} and asserts $\cH u = v + au$ if it is satisfied.

	Let $\psi \in C_c^\infty(]0, \infty[)$, so that $\psi \in D(\mathcal{E})$. For any $h \in D(\mathcal{E})$, integration by parts gives
	\[
		\mathcal{E}(\psi, h) = \left\langle - \psi'' + \frac{2x}{3} \psi, h\right\rangle_2 .
	\]
	There are no boundary terms because $\psi$ has compact support inside $]0, \infty[$. Since $-\psi'' + 2x\psi/3 \in L^2(]0, \infty[)$, Criterion~\eqref{eq:formop} gives
	\[
		C_c^\infty(]0, \infty[) \subset D(\cH), \quad \text{ and } \quad \cH\psi = -\psi'' + \left(\frac{2x}{3} + a\right)\psi, \quad \text{for any } \psi \in C_c^\infty(]0, \infty[).
	\]
	This proves the asserted formula for $\cH f$ for smooth functions $f$ with compact support.

	Finally, let $f \in D(\cH)$. Then $f \in D(\mathcal{E}) \subset H_0^1(]0, \infty[)$. For any $\psi \in C_c^\infty(]0, \infty[)$,
	\[
		\int_0^\infty f\psi''\,\dd x = -\int_0^\infty f'\psi'\,\dd x = \int_0^\infty \left(\left(\frac{2x}{3} + a\right)f - \cH f\right)\psi\,\dd x,
	\]
	where the first equality is integration by parts, and the second follows from~\eqref{eq:formop} with $u = f$ and $h = \psi$, together with the symmetry of $\mathcal{E}$. This identifies $(2x/3 + a)f - \cH f$ as the weak second derivative of $f$, proving the asserted identity for $\cH f$ when $f \in D(\cH)$.
\end{proof}

\begin{proposition}
	\label{prop:gendom}
	The domain of the  generator $\cH$ satisfies
	\begin{align*}
		\bigl\{f \in C^2([0, \infty[) : \ f(0) = 0, \quad f, f', f'', xf \in L^2(]0, \infty[)\bigr\} \subseteq D(\cH).
	\end{align*}
\end{proposition}
\begin{proof}
	Let $f \in C^2([0, \infty[)$ satisfy $f(0) = 0$ and $f, f', f'', xf \in L^2(]0, \infty[)$. Then $f \in H_0^1(]0, \infty[)$, and
	\[
		\int_0^\infty x|f(x)|^2\,\dd x \le \|f\|_2\|xf\|_2 < \infty.
	\]
	This shows that $\sqrt{x}\,f \in L^2(]0, \infty[)$. Since $f \in H_0^1(]0, \infty[)$, the description of the form domain in~\eqref{eq:formdom} gives $f \in D(\mathcal{E})$. To conclude that $f \in D(\cH)$, we use the characterisation of this domain in~\eqref{eq:formop}. Set $v = -f'' + 2xf/3$, which belongs to $L^2(]0, \infty[)$. Integration by parts, see Equation~\eqref{eq:form}, gives
	\[
		\mathcal{E}(f, \psi) = \langle v, \psi\rangle_2, \qquad \psi \in C_c^\infty(]0, \infty[).
	\]
	By~\cite[Ch.~1, Thm.~4.11]{zbMATH01220665}, for every $h \in D(\mathcal{E})$ there are $h_n \in C_c^\infty(]0, \infty[)$ such that $h_n \to h$, $h_n' \to h'$ and $\sqrt{x}\,h_n \to \sqrt{x}\,h$, all in $L^2(]0, \infty[)$. Since $f', \sqrt{x}\,f, v \in L^2$, passing to the limit gives $\mathcal{E}(f, h) = \langle v, h\rangle_2$ for every $h \in D(\mathcal{E})$. By the  characterisation~\eqref{eq:formop} it follows that $f$ (restricted to the interval $]0, \infty[$) belongs to $D(\cH)$.
\end{proof}

Let $\alpha_1 > \alpha_2 > \cdots$ be the zeros of the Airy function $\Ai$, and set for each $j \ge 1$
\begin{align*}
	\phi_j(x) = \Ai(\alpha_j + \sigma x), \qquad \text{ and } \qquad \lambda_j = \sigma^2(\alpha_1 - \alpha_j).
\end{align*}
For $f \in L^1(]0, \infty[)$ or $f \in L^2(]0, \infty[)$, define
\begin{align}
	\label{eq:pi}
	\Pi f = \frac{\int_0^\infty f(x) \phi(x) \dd x}{\|\phi\|_2^2} \phi.
\end{align}
On $L^2(]0, \infty[)$ this is the orthogonal projection onto $\operatorname{span}\{\phi\}$. By~\eqref{eq:Airy_derivatives_estimates} with $j = 0$, the function $\phi$ is bounded and integrable. Hence
\[
	\|\Pi f\|_1 \le \frac{\|\phi\|_\infty \|\phi\|_1}{\|\phi\|_2^2} \|f\|_1, \qquad f \in L^1(]0, \infty[).
\]

\begin{proposition}
	\label{prop:orthogonal}
	The family $(\phi_j)_{j \ge 1}$ is a complete orthogonal system in $L^2(]0, \infty[)$. We have $0 = \lambda_1 < \lambda_2 < \lambda_3 < \cdots$, and for every $j \ge 1$ and $t \ge 0$
	\begin{align}
		\label{eq:modes}
		\cH \phi_j = \lambda_j \phi_j \qquad \text{and} \qquad \mP_t \phi_j = e^{-\lambda_j t} \phi_j.
	\end{align}
	In particular, $\phi_1 = \phi$. Moreover, for every $f \in L^2(]0, \infty[)$ and $t \ge 0$, we have
	\begin{align}
		\label{eq:contraction}
		\|\mP_t f - \Pi f\|_2 \le e^{-\lambda_2 t}\|f - \Pi f\|_2,
	\end{align}
\end{proposition}
\begin{proof}
	Let $f \in D(\cH)$. By~\cite[Sec.~2, Lem.~1.9]{zbMATH05051510} it holds for any $z \in \ndR$ that
	\begin{align}
		\label{eq:gen}
		e^{z t} \mP_t f - f = \int_0^t e^{z s} \mP_s \left(zf - \cH f\right)\,\dd s.
	\end{align}
	For every $j \ge 1$, the Airy equation and $\sigma^3 = 2/3$ give
	\[
		\phi_j''(x) = \sigma^2(\alpha_j + \sigma x)\phi_j(x) = \left(\sigma^2 \alpha_j + \frac{2x}{3}\right)\phi_j(x).
	\]
	Moreover, $\phi_j(0) = \Ai(\alpha_j) = 0$. By~\eqref{eq:airybound}, $\phi_j$, $\phi_j'$, $x\phi_j$ and $\phi_j''$ belong to $L^2(]0, \infty[)$. Proposition~\ref{prop:gendom} therefore gives $\phi_j \in D(\cH)$ and
	\[
		\cH\phi_j = -\phi_j'' + \left(\frac{2x}{3} + a\right)\phi_j = (a - \sigma^2 \alpha_j)\phi_j = \lambda_j \phi_j.
	\]
	Equation~\eqref{eq:modes} now follows from~\eqref{eq:gen} by taking $z = \lambda_j$ and $f = \phi_j$ in~\eqref{eq:gen}. The result in~\cite[Thm.~2.7(ii)]{zbMATH03161336}, applied to the example in~\cite[Sec.~4.12(i)]{zbMATH03161336}, shows that the functions
	\[
		\tilde{\phi}_j(x) := \frac{\Ai(\alpha_j + x)}{\Ai'(\alpha_j)}, \qquad j \ge 1,
	\]
	form a complete orthogonal family in $L^2(]0, \infty[)$. Define
	\[
		(\mathsf{U} f)(x) = \sqrt{\sigma} f(\sigma x), \qquad f \in L^2(]0, \infty[).
	\]
	This way,
	\[
		\langle\mathsf{U} f, \mathsf{U} g\rangle_2 = \langle f, g\rangle_2,
	\]
	and $\mathsf{U}$ maps $L^2(]0, \infty[)$ onto itself. Hence $(\mathsf{U} \tilde{\phi}_j)_{j \ge 1}$ is again a complete orthogonal system. Since
	\[
		(\mathsf{U} \tilde{\phi}_j)(x) = \frac{\sqrt{\sigma}}{\Ai'(\alpha_j)} \phi_j(x),
	\]
	it follows that $(\phi_j)_{j \ge 1}$ is a complete orthogonal family in $L^2(]0, \infty[)$.

	Let $f \in L^2(]0, \infty[)$ and set
	\[
		c_j = \frac{\langle f, \phi_j\rangle_2}{\|\phi_j\|_2^2}, \qquad j \ge 1.
	\]
	Completeness and orthogonality give, with convergence in $L^2(]0, \infty[)$, that
	\begin{align*}
		f &= \sum_{j = 1}^\infty c_j \phi_j.
	\end{align*}
	Since $\mP_t$ is bounded it follows from~\eqref{eq:modes} that
	\[
		\mP_t f = \sum_{j = 1}^\infty e^{-\lambda_j t} c_j \phi_j.
	\]
	Since $\Pi f = c_1 \phi_1$ and $\lambda_j \ge \lambda_2$ for $j \ge 2$, Parseval's identity gives
	\begin{align*}
		\|\mP_t f - \Pi f\|_2^2 = \sum_{j = 2}^\infty e^{-2\lambda_j t}|c_j|^2\|\phi_j\|_2^2 \le e^{-2\lambda_2 t} \sum_{j = 2}^\infty |c_j|^2\|\phi_j\|_2^2 = e^{-2\lambda_2 t}\|f - \Pi f\|_2^2.
	\end{align*}
	Taking square roots proves~\eqref{eq:contraction} and completes the proof.
\end{proof}

\begin{proposition}
	\label{pro:symm}
	The operator $\cH$ is symmetric and
	\[
		\ker\cH = \operatorname{span}\{\phi\}.
	\]
	In particular, zero is a simple eigenvalue of $\cH$.
\end{proposition}

\begin{proof}
	For $f, g \in D(\cH)$, we have $f, g \in D(\mathcal{E})$. By~\eqref{eq:formop}, there exists $v_f \in L^2$ such that
	\[
		\mathcal{E}(f, h) = \langle v_f, h\rangle_2 \qquad \text{for every }h \in D(\mathcal{E}),
	\]
	and $\cH f = v_f + af$. Thus $v_f = \cH f - af$, and taking $h = g$ gives
	\[
		\langle\cH f, g\rangle_2 = \mathcal{E}(f, g) + a\langle f, g\rangle_2.
	\]
	Applying the same identity with $f$ and $g$ interchanged, and using the symmetry of $\mathcal{E}$ and of the inner product, we obtain
	\[
		\langle\cH f, g\rangle_2 = \mathcal{E}(g, f) + a\langle g, f\rangle_2 = \langle f, \cH g\rangle_2.
	\]
	Thus $\cH$ is symmetric. For the second part of the statement: for $f \in D(\cH)$, write $c_j = {\langle f, \phi_j\rangle_2}/{\|\phi_j\|_2^2}$. Since $\cH\phi_j = \lambda_j \phi_j$, symmetry gives
	\[
		\langle\cH f, \phi_j/\|\phi_j\|_2^2\rangle_2 = \langle f, \cH\phi_j/\|\phi_j\|_2^2\rangle_2 = \lambda_j c_j.
	\]
	By Proposition~\ref{prop:orthogonal},
	\[
		\cH f = \sum_{j = 1}^{\infty} \lambda_j c_j \phi_j
	\]
	in $L^2(]0, \infty[)$. Since $\lambda_1 = 0$ and $\lambda_j > 0$ for $j \ge 2$, this vanishes if and only if $c_j = 0$ for every $j \ge 2$. As $\phi_1 = \phi$, the conclusion follows.
\end{proof}

Since $L^1(]0,\infty[)\cap L^2(]0,\infty[)$ is dense in $L^1(]0,\infty[)$, the identities
\begin{align}
	\label{eq:ptpi}
	\mP_{s+t}=\mP_s\mP_t, \qquad \Pi^2=\Pi, \qquad \mP_t\Pi=\Pi\mP_t=\Pi
\end{align}
also hold on $L^1(]0,\infty[)$ for all $s,t\ge0$. Hence, for $t\ge2$,
\[
\mP_t-\Pi=\mP_1(\mP_{t-2}-\Pi)\mP_1.
\]
By~\eqref{eq:bridgeunif} at $t=1$, the kernel satisfies $K_1(x,y)\le C e^{-cx}e^{-cy}$. H\"older's inequality then gives both $\|\mP_1 f\|_2\le C\|f\|_1$ and $\|\mP_1 f\|_1\le C\|f\|_2$. Applying these bounds to the outer factors and~\eqref{eq:contraction} to the middle factor yields
\begin{align}
	\label{eq:lonegap}
	\|\mP_t-\Pi\|_{L^1(]0,\infty[)\to L^1(]0,\infty[)}
	\le C e^{-\lambda_2(t-2)}, \qquad t\ge2.
\end{align}
Thus, if $\langle f,\phi\rangle=0$, then $\|\mP_t f\|_1$ decays exponentially as $t\to\infty$.

\subsection{Formal profile}

Write
\[
	\cV = \{ P \phi + Q \phi' \mid P, Q \in \ndR[x] \},
\]
with $\ndR[x]$ denoting the set of all polynomials with real coefficients. We regard $\cV$ as a subset of $\cC^\infty([0, \infty[)$. By~\eqref{eq:Airy_derivatives_estimates} it follows that for any $f \in \cV$ there exist constants $C_f, c_f > 0$ with
\begin{align}
	\label{eq:fexpdecay}
	|f(x)| \le C_f \exp(-c_f x^{3/2}), \qquad x \ge 0.
\end{align}
In particular, any $f \in \cV$ with $f(0) = 0$ is an element of $D(\cH)$ after restricting its domain to $]0, \infty[$, see Proposition \ref{prop:gendom}.

By abuse of notation, we extend $\cH$ and write
\[
	\cH f = -f'' + (a + 2x/3)f
\]
for any $f \in \cC^\infty([0, \infty[)$.

Since zero is a simple isolated eigenvalue of $\cH$ with eigenfunction $\phi$, see Propositions~\ref{prop:orthogonal} and~\ref{pro:symm}, a standard application of the spectral theorem~\cite[Theorem~3.6]{zbMATH06377290} gives a unique solution of $\cH f = v$ in $D(\cH) \cap \{\phi\}^{\perp}$ whenever $\langle v, \phi\rangle_2 = 0$. The following lemma verifies this elementarily for $v \in \cV$ and additionally shows that this solution belongs to $\cV$ in this case. Moreover, its proof is constructive and allows us to compute the preimage $f$.

\begin{lemma}
	\label{lem:polynomial-Airy-main}
	If $v \in \cV$ and $\langle v, \phi\rangle_2 = 0$, there is a unique $f \in \cV$ satisfying
	\[
		\cH f = v, \qquad f(0) = 0, \qquad \langle f, \phi\rangle_2 = 0.
	\]
\end{lemma}
\begin{proof}
	Put $V(x) = a + 2x/3$ and write $v = R\phi + S\phi'$, $R, S \in \ndR[x]$. For polynomials $P, Q$, set $f = P\phi + Q\phi'$. First, we are going to solve the equation
	\[
		-f'' + Vf = v.
	\]
	Differentiation and the Airy differential equation give
	\begin{align}
		\label{eq:fequ}
		- f'' + Vf = -\bigl(P'' + 2VQ' + V'Q\bigr)\phi - \bigl(2P' + Q''\bigr)\phi'.
	\end{align}
	Hence we need to solve the polynomial system
	\begin{align}
		\label{eq:aqu}
		P'' + 2VQ' + V'Q &= -R, \\
		\label{eq:bqu}
		2P' + Q'' &= -S.
	\end{align}
	The second equation gives $2P'' = -S' - Q'''$. Substituting this into the first equation yields
	\begin{align}
		\label{eq:qequ}
		- Q''' + 4VQ' + 2V'Q &= -2R + S'.
	\end{align}
	Consider the linear map
	\[
		L : \ndR[x] \rightarrow \ndR[x], \,\, Q \longmapsto -Q''' + 4VQ' + 2V'Q.
	\]
	Since $V(x) = a + 2x/3$ and $V'(x) = 2/3$, its action on a monomial $x^j$, $j \ge 0$, is
	\begin{align*}
		-(x^j)''' + 4V(x)(x^j)' + 2V'(x)x^j
		&= \frac{4(2j + 1)}{3} x^j + 4ajx^{j - 1} - j(j - 1)(j - 2)x^{j - 3}.
	\end{align*}
	In particular, the image of $x^j$ has degree $j$, and all terms other than the first have smaller degree. Hence, for every integer $d \ge 0$, the linear map $L$ preserves the space of polynomials of degree at most $d$, and its matrix in the ordered basis $1, x, \ldots, x^d$ is upper triangular, with diagonal entries
	\[
		\frac{4(2j + 1)}{3}, \qquad 0 \le j \le d.
	\]
	All these entries are nonzero, so the restriction of $L$ to the space of polynomials of degree at most $d$ is invertible. As this holds for all $d$, it follows that $L$ is invertible.  Hence there exists a unique polynomial $Q$ satisfying~\eqref{eq:qequ}.

	With $Q$ fixed, define the polynomial
	\[
		\widetilde{P}(x) = -\frac{1}{2} \int_0^x \bigl(S(t) + Q''(t)\bigr)\,\dd t.
	\]
	This way,  any solution $P$ of~\eqref{eq:bqu}  is of the form  $P = \widetilde{P} + c$, with $c \in \ndR$. Furthermore, $P$ satisfies~\eqref{eq:aqu}. Hence the solutions $f \in \cV$ of $\cH f = v$ are precisely $f = P\phi + Q\phi'$ for $c \in \ndR$.

	Using $\phi'' = V\phi$ and integrating by parts, we obtain by~\eqref{eq:fexpdecay} and $\phi(0) = 0$
	\begin{align*}
		0 = \langle v, \phi\rangle_2
		= \int_0^\infty (-f'' + Vf)\phi\,\dd x &= \int_0^\infty \bigl(f\phi'' - f''\phi\bigr)\,\dd x\\
		&= \bigl[f\phi' - f'\phi\bigr]_0^\infty = -f(0)\phi'(0).
	\end{align*}
	Since
	\[
		f(0) = P(0)\phi(0) + Q(0)\phi'(0) = Q(0)\phi'(0),
	\]
	it follows that
	\[
		0 = \phi'(0)^2 Q(0).
	\]
	The zero of $\phi$ at the origin is simple, so $\phi'(0) \ne 0$. Consequently, $Q(0) = 0$ and $f(0) = 0$.

	The constant $c$ is fixed by the normalisation $\langle f, \phi\rangle_2 = 0$. Indeed,
	\[
		\langle f, \phi\rangle_2 = \langle \widetilde{P}\phi + Q\phi', \phi\rangle_2 + c\|\phi\|_2^2,
	\]
	and $\|\phi\|_2^2 > 0$, so the unique admissible choice is
	\[
		c = -\frac{\langle\widetilde{P}\phi + Q\phi', \phi\rangle_2}{\|\phi\|_2^2}.
	\]
	This completes the proof.
\end{proof}

For a formal variable $h$, define
\begin{align}
	\label{eq:rho_eta}
	\rho(h) &= (1 - h^3)^{-1/3}, \qquad \eta(h) = \frac{3a}{2h} \bigl((1 - h^3)^{1/3} - 1\bigr),\\
	\label{eq:C_1C_{-1}}
	C_1(h, x) &= \frac{3 + xh^2 - 5h^3}{3 + xh^2 - 7h^3}, \qquad C_{-1}(h, x) = \frac{3 + xh^2 - 5h^3}{3 + 3xh^2 - 3h^3}. 
\end{align}
The apparent singularity of $\eta$ at $h = 0$ is removable. Let $F(h, x) = \sum_{j \ge 0} h^j f_j(x)$ be a formal power series with  coefficients $f_0, f_1, \ldots \in C^\infty([0, \infty[)$ and $h$ denoting a formal variable. We define the formal algebraic expression
\begin{align}
	\label{eq:formal-one-step-main}
	(\cT F)(h, x) = \frac{\rho(h)e^{\eta(h)}}{2} \sum_{s \in \{ - 1, 1\}} C_s(h, x)F\bigl(h\rho(h), (x + sh)\rho(h)\bigr).
\end{align}
We emphasise that this is a formal expression. Using an expression of the formal variable $h$ as input to a smooth function carries no well-defined meaning. The purpose of this expression is to define differential operators in Proposition~\ref{pro:ddef} in an intuitive way.

\begin{proposition}
	\label{pro:ddef}
	For each $j \ge 0$, formal Taylor expansion
	\begin{align*}
		\cT(h^j f) - h^j f = -\frac{1}{2} h^{j + 2} \cH f + \sum_{\ell \ge 3} h^{j + \ell} \cD_{j, \ell} f, \qquad f \in C^\infty([0, \infty[)
	\end{align*}
	defines differential operators
	\[
		(\cD_{j, \ell} f)(x) = \sum_{k = 0}^{\ell} p_{j, \ell, k}(x)f^{(k)}(x), \qquad p_{j, \ell, k} \in \ndR[x]
	\]
	with polynomial coefficients. In particular,
	\begin{align*}
		\cD_{j, 3} f = \frac{2}{3} xf' + \frac{j + 1}{3} f, \qquad \langle\cD_{j, 3} \phi, \phi\rangle_2 = \frac{j}{3}\|\phi\|_2^2.
	\end{align*}
\end{proposition}
\begin{proof}
	The definition of $\cT$ in~\eqref{eq:formal-one-step-main} gives
	\[
		\left(\cT(h^j f)\right)(h, x) = \frac{h^j \rho(h)^{j + 1} e^{\eta(h)}}{2} \sum_{s \in \{ - 1, 1\}} C_s(h, x)f\bigl((x + sh)\rho(h)\bigr).
	\]
	Put $\delta_s(h, x) = (x + sh)\rho(h) - x$ and consider the formal Taylor expansion
	\[
		f\bigl((x + sh)\rho(h)\bigr) = \sum_{k \ge 0} \frac{\delta_s(h, x)^k}{k!} f^{(k)}(x).
	\]
	Since $\delta_s(h,x)=O(h)$, the factor $h^j\delta_s(h,x)^k$ starts at degree $j+k$ in $h$. Thus only derivatives $f^{(k)}$ with $k\le\ell$ can contribute to the coefficient of $h^{j+\ell}$. Both denominators equal $3$ at $h=0$, so expanding their reciprocals gives each $C_s(h,x)$ as a series in $h$ with coefficients in $\ndR[x]$.
	
	The coefficients of powers of $h$ in $\delta_s(h, x)$ are also polynomials in $x$, while $\rho(h)^{j + 1} e^{\eta(h)}$ is independent of $x$. Consequently, for $\ell \ge 3$, coefficient extraction defines a differential operator
	\[
		(\cD_{j, \ell} f)(x) := [h^{j + \ell}]\bigl(\cT(h^j f) - h^j f\bigr)(h, x) = \sum_{k = 0}^{\ell} p_{j, \ell, k}(x)f^{(k)}(x), \qquad p_{j, \ell, k} \in \ndR[x].
	\]
	To identify the leading terms, we use
	\begin{align*}
		\rho(h)^{j + 1} e^{\eta(h)} = 1 - \frac{a}{2} h^2 + \frac{j + 1}{3} h^3 + O(h^4), \qquad C_{1}(h, x) = 1 + \frac{2}{3} h^3 + O(h^4), \\
		C_{-1}(h, x) = 1 - \frac{2x}{3} h^2 - \frac{2}{3} h^3 + O(h^4), \qquad \delta_s(h, x) = sh + \frac{x}{3} h^3 + O(h^4).
	\end{align*}
	All expansions here are formal: $O(h^q)$ means that every coefficient of degree less than $q$ vanishes, and no convergence assumption is made. It follows that
	\[
		f\bigl((x + sh)\rho(h)\bigr) = f + shf' + \frac{h^2}{2} f'' + h^3 \left(\frac{x}{3} f' + \frac{s}{6} f'''\right) + O(h^4).
	\]
	and
	\begin{align*}
		\cT(h^j f) - h^j f
		&= h^{j + 2} \left(\frac{1}{2} f'' - \frac{a}{2} f - \frac{x}{3} f\right) + h^{j + 3} \left(\frac{2}{3} xf' + \frac{j + 1}{3} f\right) + O(h^{j + 4}).
	\end{align*}
	Thus
	\begin{align}
		\label{eq:formal-operators-main}
		\cT(h^j f) - h^j f = \frac{1}{2} h^{j + 2} \left(f'' - \left(\frac{2x}{3} + a\right)f\right) + \sum_{\ell \ge 3} h^{j + \ell} \cD_{j, \ell} f, \qquad j \ge 0.
	\end{align}
	Moreover, we obtain
	\begin{align*}
		\cD_{j, 3} f = \frac{2}{3} xf' + \frac{j + 1}{3} f, \qquad \langle\cD_{j, 3} \phi, \phi\rangle_2 = \frac{j}{3}\|\phi\|_2^2.
	\end{align*}
	Integration by parts yields
	\[
		\int_0^\infty x\phi'\phi\,\dd x = \frac{1}{2} \bigl[x\phi(x)^2\bigr]_0^\infty - \frac{1}{2} \int_0^\infty \phi(x)^2\,\dd x = -\frac{1}{2}\|\phi\|_2^2.
	\]
	Hence
	\[
		\langle\cD_{j, 3} \phi, \phi\rangle_2 = \frac{2}{3} \langle x \phi', \phi\rangle_2 + \frac{j + 1}{3} \langle\phi, \phi\rangle_2 = \frac{2}{3} \left(-\frac{1}{2} \|\phi\|_2^2\right) + \frac{j + 1}{3}\|\phi\|_2^2 = \frac{j}{3}\|\phi\|_2^2.
	\]
\end{proof}

Note that multiplication by polynomials preserves $\cV$, and differentiation preserves~$\cV$ by~\eqref{eq:Airy_derivatives}. Hence every differential operator $\cD_{j, \ell}$ maps $\cV$ into itself.

We set $h_N = N^{-1/3}$, $x_{N, m} = (m + 1)h_N$ and
\begin{align}
	\label{eq:gneqdef}
	g_N &= \frac{3a}{2} N^{1/3} = \alpha_1(3N/2)^{1/3}.
\end{align}

\begin{remark}
	\label{re:formal2real}
	We defined the formal operator $\cT$ precisely so that it corresponds in a formal way to the one-step recurrence~\eqref{eq:d-recurrence-main} after dividing by $2^N e^{g_N} h_N$. Indeed, for $N \ge 3$ and $m \in \Lambda_N$, it is elementary to verify that
	\begin{align*}
		h_{N - 1} &= h_N \rho(h_N), & g_{N - 1} - g_N &= \eta(h_N), \\
		C_1(h_N, x_{N, m}) &= c^\downarrow_{N, m}, & C_{-1}(h_N, x_{N, m}) &= c^\uparrow_{N, m}.
	\end{align*}
Fix $M\ge0$ and let $F(h,x)=\sum_{j=0}^M h^j f_j(x)$. Define
	\[
		\widetilde{d}_N(m) = 2^N e^{g_N} h_N F(h_N, x_{N, m}), \qquad m \in \Lambda_N.
	\]
	Fix $N \ge 3$ and $m \in \Lambda_N$ such that $m - 1, m + 1 \in \Lambda_{N - 1}$. For $s \in \{ - 1, 1\}$, we have
	\[
		x_{N - 1, m + s} = (m + s + 1)h_{N - 1} = (x_{N, m} + sh_N)\rho(h_N).
	\]
	It follows that
	\begin{align*}
		& \frac{c^\downarrow_{N, m} \widetilde{d}_{N - 1}(m + 1) + c^\uparrow_{N, m} \widetilde{d}_{N - 1}(m - 1)}{2^N e^{g_N} h_N}\\
		& \quad = \frac{\rho(h_N)e^{\eta(h_N)}}{2} \sum_{s \in \{ - 1, 1\}} C_s(h_N, x_{N, m})F\bigl(h_N \rho(h_N), (x_{N, m} + sh_N)\rho(h_N)\bigr)\\
		& \quad = (\cT F)(h_N, x_{N, m}).
	\end{align*}
\end{remark}

Proposition~\ref{pro:ddef} enables us to assign a rigorous definition to the action of  $\cT$ on a formal power series $\cF(h, x) = \sum_{j \ge 0} h^j f_j(x)$ by setting
\begin{align}
	\label{eq:rigorous}
	\cT \cF = \sum_{j \ge 0} \Bigl(h^j f_j  -\frac{1}{2} h^{j + 2} \cH f_j + \sum_{\ell \ge 3} h^{j + \ell} \cD_{j, \ell} f_j\Bigr).
\end{align}

\begin{proposition}
	\label{prop:formal-profile-main}
	There is a unique sequence $(f_j)_{j \ge 0}$ in $\cV$ such that $f_0 = \phi$, $f_j(0) = 0$ for every $j \geq 0$, and $\cF(h, x) = \sum_{j \ge 0} h^j f_j(x)$ satisfies
	\begin{align*}
		\cT\cF = \cF
	\end{align*}
	as an identity of formal power series.
\end{proposition}
\begin{proof}
	By Proposition~\ref{pro:ddef}, we obtain formally for $\cF(h, x) = \sum_{j \ge 0} h^j f_j(x)$
	\begin{align*}
		\cT \cF - \cF = -\sum_{j \ge 0} \frac{1}{2} h^{j + 2} \cH f_j + \sum_{j \ge 0} \sum_{\ell \ge 3} h^{j + \ell} \cD_{j, \ell} f_j.
	\end{align*}
	For $f_0 := \phi$ the coefficient of $h^2$ vanishes. We need to select $f_1, f_2, \ldots \in \cV$ so that
	\begin{align}
		\label{eq:solm}
		\cH f_j = 2 \sum_{i = 0}^{j - 1} \cD_{i, j + 2 - i} f_i
	\end{align}
	and $f_j(0) = 0$ for all $j \ge 1$.

	For $j = 1$, this simplifies to
	\begin{align}
		\label{eq:solm1}
		\cH f_1 = 2\cD_{0, 3} \phi.
	\end{align}
	Note that $\cD_{0, 3} \phi$ is orthogonal to $\phi$ by~Proposition~\ref{pro:ddef}. Hence Lemma~\ref{lem:polynomial-Airy-main} gives a unique $v_1 \in \cV$ satisfying
	\begin{align*}
		\cH v_1 = 2\cD_{0, 3} \phi, \qquad v_1(0) = 0, \qquad \langle v_1, \phi \rangle_2 = 0.
	\end{align*}
	Every element in $\cV$ has a unique decomposition into the sum of a multiple of $\phi$ and a component that is orthogonal to $\phi$. Since $\cH \phi = 0$ it follows by uniqueness in Lemma~\ref{lem:polynomial-Airy-main}  that $v_1$ is necessarily the component of $f_1$ that is orthogonal to $\phi$.  The solutions of~\eqref{eq:solm1} are precisely of the form
	\[
		f_1 = v_1 + c_1 \phi, \qquad c_1 \in \ndR.
	\]
	For $j = 2$,~\eqref{eq:solm} simplifies to
	\begin{align}
		\label{eq:solm2}
		\cH f_2 = 2(\cD_{1, 3} f_1 + \cD_{0, 4} \phi) &= 2(\cD_{1, 3} v_1 + c_1 \cD_{1, 3} \phi + \cD_{0, 4} \phi) \\
		&= 2(b_2 + c_1 \cD_{1, 3} \phi) \nonumber
	\end{align}
	for
	\[
		b_2 := \cD_{1, 3} v_1 + \cD_{0, 4} \phi \in \cV.
	\]
	Any $f_2 \in \cV$ with $f_2(0) = 0$ belongs to $D(\cH)$ after restriction to $]0, \infty[$. Since $\cH$ is symmetric by Proposition~\ref{pro:symm} and since $\cH\phi = 0$ it follows that $\langle\cH f_2, \phi\rangle_2 = 0$. Using Proposition~\ref{pro:ddef} it follows that  a necessary condition for solvability of~\eqref{eq:solm2} is
	\begin{align*}
		0 = \langle b_2, \phi\rangle_2 + c_1 \langle\cD_{1, 3} \phi, \phi\rangle_2 = \langle b_2, \phi\rangle_2 + \frac{c_1}{3}\|\phi\|_2^2,
	\end{align*}
	Since $\phi \ne 0$, this determines
	\begin{align}
		\label{eq:cone}
		c_1 = -\frac{3\langle b_2, \phi\rangle_2}{\|\phi\|_2^2}.
	\end{align}
	For this choice of $c_1$ we have that $b_2 + c_1 \cD_{1, 3} \phi$ is orthogonal to $\phi$.  Hence Lemma~\ref{lem:polynomial-Airy-main} gives a unique $v_2 \in \cV$ satisfying
	\begin{align*}
		\cH v_2 = 2(b_2 + c_1 \cD_{1, 3} \phi), \qquad v_2(0) = 0, \qquad \langle v_2, \phi \rangle_2 = 0.
	\end{align*}
	Analogously to the case $j = 1$, the solutions to~\eqref{eq:solm2} are precisely of the form
	\[
		f_2 = v_2 + c_2 \phi, \qquad c_2 \in \ndR.
	\]

	We are now going to proceed inductively in the same manner. Let $j \ge 3$ and suppose that $f_1, \ldots, f_{j - 2}$ have been determined so that~\eqref{eq:solm} holds for these indices. Suppose also that there is a unique  $v_{j - 1} \in \cV$ satisfying
	\[
		\cH v_{j - 1} = 2\sum_{i = 0}^{j - 2} \cD_{i, j + 1 - i} f_i, \qquad v_{j - 1}(0) = 0, \qquad \langle v_{j - 1}, \phi\rangle_2 = 0.
	\]
	The solutions $f_{j - 1} \in \cV$ of
	\[
		\cH f_{j - 1} = 2\sum_{i = 0}^{j - 2} \cD_{i, j + 1 - i} f_i
	\]
	with $f_{j - 1}(0) = 0$ are precisely of the form
	\[
		f_{j - 1} = v_{j - 1} + c_{j - 1} \phi, \qquad c_{j - 1} \in \ndR.
	\]
	Put
	\begin{align*}
		b_j = \cD_{j - 1, 3} v_{j - 1} + \sum_{i = 0}^{j - 2} \cD_{i, j + 2 - i} f_i \in \cV.
	\end{align*}
	Substituting $f_{j - 1}$ into~\eqref{eq:solm} yields
	\[
		\cH f_j = 2\bigl(b_j + c_{j - 1} \cD_{j - 1, 3} \phi\bigr).
	\]
	If $f_j \in \cV$ and $f_j(0) = 0$, then $f_j \in D(\cH)$ on $]0, \infty[$. Since $\cH$ is symmetric and $\cH\phi = 0$ it follows that
	\[
		\langle\cH f_j, \phi\rangle_2 = \langle f_j, \cH\phi\rangle_2 = 0.
	\]
	Consequently, a necessary condition for solvability of~\eqref{eq:solm} is
	\begin{align*}
		0 &= \langle b_j, \phi\rangle_2 + c_{j - 1} \langle\cD_{j - 1, 3} \phi, \phi\rangle_2 = \langle b_j, \phi\rangle_2 + \frac{j - 1}{3} c_{j - 1}\|\phi\|_2^2,
	\end{align*}
	where the second equality follows from Proposition~\ref{pro:ddef}. Since $j \ge 2$ and $\|\phi\|_2^2 > 0$, this determines
	\begin{align*}
		c_{j - 1} = -\frac{3\langle b_j, \phi\rangle_2}{(j - 1)\|\phi\|_2^2}.
	\end{align*}
	For this choice, we have that $b_j + c_{j - 1} \cD_{j - 1, 3} \phi$ is orthogonal to $\phi$. Lemma~\ref{lem:polynomial-Airy-main} therefore gives a unique $v_j \in \cV$ satisfying
	\begin{align*}
		\cH v_j = 2\bigl(b_j + c_{j - 1} \cD_{j - 1, 3} \phi\bigr), \qquad v_j(0) = 0, \qquad \langle v_j, \phi\rangle_2 = 0.
	\end{align*}
	The solutions of~\eqref{eq:solm} are precisely of the form
	\[
		f_j = v_j + c_j \phi, \qquad c_j \in \ndR.
	\]
	This completes the induction.
\end{proof}

The functions $(f_j)_{j \ge 0}$ will determine the coefficients $(e_k)_{k \ge 1}$ of the asymptotic expansion in Theorem~\ref{thm:main}. In order to compute the explicit expressions for $e_1$, $e_2$ and $e_3$ given there we need to compute $f_1$, $f_2$ and $f_3$ first. Proposition~\ref{prop:formal-profile-main} defines these in a constructive way, yet the recursion is somewhat involved. Hence we provide some details.

\begin{corollary}
	\label{cor:profiles}
	The coefficients $f_1$, $f_2$ and $f_3$ from Proposition~\ref{prop:formal-profile-main} are given, for $x \in [0, \infty[$, by
	\begin{align*}
		f_1(x) &= \left(\frac{a^2}{4} - \frac{x^2}{3}\right)\phi(x), \\
		f_2(x) &= \left(\frac{a^4}{32} - \frac{7a}{6} - \frac{7}{9} x - \frac{a^2}{12} x^2 + \frac{x^4}{18}\right)\phi(x) + \frac{x^2}{18} \phi'(x), \\
		f_3(x) &= \biggl(\frac{a^6}{384} - \frac{7a^3}{24} + \frac{1}{9} - \frac{7a^2}{36} x + \left(\frac{a}{3} - \frac{a^4}{96}\right)x^2 + \frac{8x^3}{27} + \frac{a^2 x^4}{72} - \frac{x^6}{162}\biggr)\phi(x)\\
		&+\left(\frac{2x}{3} + \frac{a^2 x^2}{72} - \frac{x^4}{54}\right)\phi'(x).
	\end{align*}
\end{corollary}
\begin{proof}
	Let $(f_j)_{j \ge 0}$ be the sequence from Proposition~\ref{prop:formal-profile-main}. Write $f_j = P_j \phi + Q_j \phi'$ with $P_j, Q_j \in \ndR[x]$, and put $V(x) = a + 2x/3$ and $\beta_j = P_j(0)$. For $1 \le j \le 4$, define $R_j, S_j \in \ndR[x]$ by
	\begin{align}
		\label{eq:coeffequ}
		R_j \phi + S_j \phi' = 2\sum_{i = 0}^{j - 1} \cD_{i, j + 2 - i} f_i.
	\end{align}
	Equation~\eqref{eq:solm} and the calculation in the proof of Lemma~\ref{lem:polynomial-Airy-main} give
	\begin{align}
		\label{eq:profpq}
		- Q_j''' + 4VQ_j' + 2V'Q_j &= -2R_j + S_j', \\
		\label{eq:profpq2}
		2P_j' + Q_j'' &= -S_j.
	\end{align}
	As shown in that lemma, the first equation determines $Q_j$ uniquely as a polynomial. The second then determines $P_j$ up to its constant term $\beta_j$. Moreover, since $\phi(0) = 0$ and $\phi'(0) \ne 0$, we have
	\[
		0 = f_j(0) = Q_j(0)\phi'(0), \qquad \text{ and } \qquad Q_j(0) = 0.
	\]
	We will determine the constants $\beta_j$ from these identities.

	For $j = 1$, Proposition~\ref{pro:ddef} gives $R_1 = 2/3$ and $S_1 = 4x/3$. Consequently,
	\[
		-2R_1 + S_1' = -\frac{4}{3} + \frac{4}{3} = 0,
	\]
	so the first equation in~\eqref{eq:profpq} becomes
	\[
		-Q_1''' + 4\left(a + \frac{2x}{3}\right)Q_1' + \frac{4}{3} Q_1 = 0.
	\]
	This forces $Q_1 = 0$. To see this, suppose that $Q_1$ is a nonzero polynomial of degree $d$ with leading coefficient $q_d$. The coefficient of $x^d$ on the left is
	\[
		\left(\frac{8d}{3} + \frac{4}{3}\right)q_d = \frac{4(2d + 1)}{3} q_d,
	\]
	which is nonzero. The remaining terms have smaller degree, so they cannot cancel it. This contradicts the equation, and hence $Q_1 = 0$. Equation~\eqref{eq:profpq2} now gives
	\[
		2P_1' = -S_1 = -\frac{4x}{3}.
	\]
	Integrating and using $P_1(0) = \beta_1$, we obtain
	\[
		P_1(x) = \beta_1 - \frac{x^2}{3}, \qquad \text{ and } \quad Q_1(x) = 0.
	\]

	The same leading coefficient argument shows that the degree of a nonzero polynomial $Q$ is preserved by the map $Q \mapsto -Q''' + 4VQ' + 2V'Q$. Thus, whenever $Q_j$ is nonzero, its degree equals that of $-2R_j+S_j'$.

	For $j = 2$, substituting the expression for $f_1$ into~\eqref{eq:coeffequ} yields
	\begin{align*}
		R_2(x) = -\frac{a^2}{6} - \frac{2ax}{9} + \frac{4\beta_1}{3} - \frac{23x^2}{27}, \quad \text{ and } \quad S_2(x) = \frac{4\beta_1 x}{3} - \frac{4x^3}{9} + \frac{13}{9}.
	\end{align*}
	Therefore the equation for $Q_2$ is
	\[
		-Q_2''' + 4VQ_2' + 2V'Q_2 = \frac{10x^2}{27} + \frac{4ax}{9} + \frac{a^2 - 4\beta_1}{3}.
	\]
	Write $Q_2(x) = q_0 + q_1 x + q_2 x^2$. Comparing the coefficients of $x^2$, $x$ and $1$, respectively, gives
	\begin{align*}
		\frac{20}{3} q_2 = \frac{10}{27}, \qquad 4q_1 + 8aq_2 = \frac{4a}{9}, \qquad \frac{4}{3} q_0 + 4aq_1 = \frac{a^2 - 4\beta_1}{3}.
	\end{align*}
	The first equation gives $q_2 = 1/18$, the second then gives $q_1 = 0$, and the third gives $q_0 = a^2/4 - \beta_1$. Hence
	\[
		Q_2(x) = \frac{a^2}{4} - \beta_1 + \frac{x^2}{18}.
	\]
	The boundary condition $Q_2(0)=0$ implies $\beta_1=a^2/4$, which completes the formula for $f_1$.
	
	Substituting $\beta_1=a^2/4$ and $Q_2(x)=x^2/18$ into~\eqref{eq:profpq2} and integrating gives
	\[
	P_2(x)=\beta_2-\frac{7x}{9}-\frac{a^2x^2}{12}
	+\frac{x^4}{18}.
	\]
	To determine $\beta_2$, we take $j=3$ in~\eqref{eq:coeffequ} and compare coefficients in~\eqref{eq:profpq}. This gives
	\[
	Q_3(0)=\frac{a^4}{16}-\frac{7a}{3}-2\beta_2.
	\]
	The boundary condition $Q_3(0)=0$ now gives $\beta_2=a^4/32-7a/6$, completing the formula for $f_2$.
	
	The stated formula for $f_3$ follows by the same calculation, with the constant term $\beta_3$ of $P_3$ determined by
	$Q_4(0)=0$.

\end{proof}

\subsection{Lattice profiles and residuals}
\label{subsec:lattice-profiles}

Recall that
\[
	h_N = N^{-1/3}, \qquad x_{N, m} = (m + 1)h_N.
\]
For integers $N \ge 2$ and $M \ge 0$, define
\begin{align}
	\label{eq:vwdef}
	V_N^{[M]}(m) := h_N \sum_{i = 0}^M h_N^i f_i(x_{N, m}), \qquad W_N(m) := \frac{d_N(m)}{2^N e^{g_N}}, \qquad m \in \Lambda_N.
\end{align}
For $u, v \in \ndR^{\Lambda_N}$, write
\[
	\|u\|_1 := \sum_{m \in \Lambda_N} |u(m)|, \qquad \ell_N(u) := \sum_{m \in \Lambda_N} \phi(x_{N, m})u(m).
\]
The functional $\ell_N$ satisfies
\[
	|\ell_N(u)| \le \sum_{m \in \Lambda_N} \phi(x_{N, m})|u(m)| \le \|\phi\|_\infty\|u\|_1.
\]
Define the normalised operators by
\begin{align}\label{eq:normalized_operator}
	\widehat{\mT}_N := \frac{\mT_N}{2e^{g_N - g_{N - 1}}}, \qquad \mC_N := \frac{\mK_N}{4e^{g_N - g_{N - 2}}} = \widehat{\mT}_N \widehat{\mT}_{N - 1},
\end{align}
where $\mC_N$ is defined for even $N \ge 4$. Dividing~\eqref{eq:onesteprec} by $2^N e^{g_N}$ gives
\begin{align}
	\label{eq:wtw}
	W_N = \widehat{\mT}_N W_{N - 1}.
\end{align}
Applying this identity twice gives $W_N = \mC_N W_{N - 2}$ for even $N$. The normalising factors change slowly. Indeed,
\begin{align*}
	g_N - g_{N - 2} = \frac{3a}{2h_N} \left(1 - (1 - 2h_N^3)^{1/3}\right) = \frac{3a}{2h_N} \left(\frac{2}{3} h_N^3 + O(h_N^6)\right).
\end{align*}
Consequently,
\begin{align}
	\label{eq:opnorm}
	g_N - g_{N - 2} = ah_N^2 + O(h_N^5), \qquad e^{-(g_N - g_{N - 2})} = 1 - ah_N^2 + O(h_N^4).
\end{align}
We will use the following Riemann sum estimate several times.

\begin{lemma}
	\label{lem:rsum}
	Let $F: [0,\infty[ \to \ndR$ be absolutely continuous on every compact subinterval of $[0,\infty[$. Suppose that for some $C,c>0$ we have for almost every $x>0$
	\[
		|F(x)| + |F'(x)| \le Ce^{-cx^{3/2}}.
	\]
	Then
	\[
		h_N \sum_{m \in \Lambda_N} F(x_{N, m}) = \frac{1}{2} \int_0^\infty F(x)\,\dd x + O_F(h_N).
	\]
	For $0 < h \le 1$, the same estimate holds for each of
	\[
		h\sum_{k \ge 0} F((2k + 1)h), \qquad h\sum_{k \ge 0} F((2k + 2)h),
	\]
	with error $O_F(h)$.
\end{lemma}
\begin{proof}
	Let $k \ge 0$ and  $x, y \in [2kh, (2k + 2)h]$. Then
	\[
		|F(y) - F(x)| \le \int_{2kh}^{2kh + 2h} |F'(u)|\,\dd u.
	\]
	Integrating in $x$ yields
	\[
		\left|2hF(y) - \int_{2kh}^{2kh + 2h} F(x)\,\dd x\right| \le 2h\int_{2kh}^{2kh + 2h} |F'(u)|\,\dd u.
	\]
	Taking $y = 2kh + h$, dividing by $2$ and summing over $k$ yields
	\[
		\Bigl| h\sum_{k \ge 0} F((2k + 1)h) - \frac{1}{2} \int_0^\infty F(x)\,\dd x \Bigr| \le h\int_0^\infty |F'(u)|\,\dd u.
	\]
	The other infinite-sum estimate follows analogously.

	For $N$ restricted to positive even integers we have
	\begin{align*}
		h_N \sum_{m \in \Lambda_N} F(x_{N, m}) &= h_N \sum_{k = 0}^{(N - 2)/2} F((2k + 1)h_N) \\
		&= h_N \Bigl( \sum_{k \ge 0} F((2k + 1)h_N) + O_F(\exp(-c_F N)) \Bigr)
	\end{align*}
	for some constant $c_F > 0$ that only depends on $F$. Using the first infinite-sum estimate it follows that
	\[
		h_N \sum_{m \in \Lambda_N} F(x_{N, m}) = \frac{1}{2} \int_0^\infty F(x)\,\dd x + O_F(h_N).
	\]
	The case for odd $N$ is analogous. Hence the proof is complete.
\end{proof}

Define $G_N \in \ndR^{\Lambda_N}$ by
\begin{align*}
	G_N(m) := h_N \phi(x_{N, m}), \qquad m \in \Lambda_N
\end{align*}
and set
\begin{align*}
	I_\phi := \int_0^\infty \phi(x)\,\dd x = \sigma^{-1} \int_{\alpha_1}^\infty \Ai(x)\,\dd x.
\end{align*}
Every entry of $G_N$ is positive. The integral $I_\phi$ is finite and positive.

\begin{proposition}
	\label{prop:lattice}
	For every fixed $M \ge 2$, as $N \to \infty$ through all integers,
	\begin{align}
		\label{eq:lbound}
		\|V_N^{[M]}\|_1 = O_M(1), \qquad \|V_N^{[M]} - G_N\|_1 = O_M(h_N).
	\end{align}
	Moreover,
	\[
		|V_N^{[M]}(m)| \le C_M \min \{h_N, (m + 1)h_N^2\}, \qquad m \in \Lambda_N,
	\]
	and
	\begin{align}
		\label{eq:lproj}
		\ell_N(V_N^{[M]}) = \frac{\|\phi\|_2^2}{2} + O_M(h_N).
	\end{align}
\end{proposition}
\begin{proof}
	Since the $f_i$ and their derivatives belong to $\cV$ we may apply Lemma~\ref{lem:rsum} to $|f_i|$, yielding constants $C_{f_i}$ such that uniformly in $N$
	\[
		h_N \sum_{m \in \Lambda_N} |f_i(x_{N, m})| \le C_{f_i}, \qquad 0 \le i \le M.
	\]
	Letting $C$ denote the maximum of the $C_{f_0}, \ldots, C_{f_M}$ we obtain
	\begin{align*}
		\|V_N^{[M]}\|_1 \le \sum_{i = 0}^M h_N^i \left(h_N \sum_{m \in \Lambda_N} |f_i(x_{N, m})|\right) \le C\sum_{i = 0}^M h_N^i = O_M(1).
	\end{align*}
	Since $f_0 = \phi$, removing the term $i = 0$ gives
	\[
		\|V_N^{[M]} - G_N\|_1 \le C_M \sum_{i = 1}^M h_N^i = O_M(h_N).
	\]
	This proves~\eqref{eq:lbound}.

	Since $f_i(0) = 0$,
	\[
		|f_i(x)| = \left|\int_0^x f_i'(y)\,\dd y\right| \le x\|f_i'\|_\infty.
	\]
	Moreover, $f_i$ is bounded, and hence for some $C_M > 0$ we have for all $0 \le i \le M$
	\[
		|f_i(x)| \le C_M \min \{1, x\}, \qquad x \ge 0.
	\]
	Therefore
	\begin{align*}
		|V_N^{[M]}(m)| &\le C_M h_N \min \{1, x_{N, m}\}\sum_{i = 0}^M h_N^i \le C_M \min \{h_N, (m + 1)h_N^2\}.
	\end{align*}

	Applying Lemma~\ref{lem:rsum} to $\phi^2$ yields
	\[
		\ell_N(G_N) = h_N \sum_{m \in \Lambda_N} \phi(x_{N, m})^2 = \frac{\|\phi\|_2^2}{2} + O(h_N).
	\]
	Using~\eqref{eq:lbound} we obtain
	\[
		|\ell_N(V_N^{[M]} - G_N)| \le \|\phi\|_\infty\|V_N^{[M]} - G_N\|_1 = O_M(h_N).
	\]
	This proves~\eqref{eq:lproj}.
\end{proof}

\begin{lemma}
	\label{lem:resid}
	For fixed $M \ge 2$,
	\begin{align}
		\label{eq:resid}
		\| \widehat{\mT}_N V_{N - 1}^{[M]} - V_N^{[M]}\|_1 = O_M(h_N^{M + 3}), \qquad \|\mC_N V_{N - 2}^{[M]} - V_N^{[M]}\|_1 = O_M(h_N^{M + 3}),
	\end{align}
	with the second equation restricted to even $N$.
\end{lemma}
\begin{proof}
	It will be convenient to write
	\[
		R_N^{[M]} := \widehat{\mT}_N V_{N - 1}^{[M]} - V_N^{[M]}.
	\]
	Let $F(u, x) = \sum_{i = 0}^M u^i f_i(x)$ so that $V_N^{[M]}(m) = h_N F(h_N, x_{N, m})$. Let $N \ge 8$ so that $h_N \le 1/2$. For $x \ge h_N$, put
	\[
		E_x(u) := (\cT F)(u, x) - F(u, x), \qquad 0 \le u \le h_N,
	\]
	with $\cT F$ as in~\eqref{eq:formal-one-step-main}. If $m \in \Lambda_N$ satisfies $m - 1, m + 1 \in \Lambda_{N - 1}$, then Remark~\ref{re:formal2real} applied to $F$ yields
	\par{\small
		\begin{align*}
			\cT F(h_N, x_{N, m}) &= \frac{2^{N - 1} e^{g_{N - 1}} h_{N - 1}}{2^N e^{g_N} h_N}( c^\downarrow_{N, m} F(h_{N - 1}, x_{N - 1, m + 1}) + c^\uparrow_{N, m} F(h_{N - 1}, x_{N - 1, m - 1})) \\
			&= \frac{2^{N - 1} e^{g_{N - 1}}}{2^N e^{g_N} h_N}( c^\downarrow_{N, m} V_{N - 1}^{[M]}(m + 1) + c^\uparrow_{N, m} V_{N - 1}^{[M]}(m - 1)) = h_N^{-1} \Bigl(\widehat{\mT}_N V_{N - 1}^{[M]}\Bigr)(m)
		\end{align*}
		\par}
	\noindent and hence
	\begin{align}
		\label{eq:respt}
		h_N E_{x_{N, m}}(h_N) = R_N^{[M]}(m).
	\end{align}
	The singularity of $\eta$ at zero is removable, see~\eqref{eq:rho_eta}. Hence for $x$ fixed, the function $E_x( \cdot )$ admits an analytic continuation in a neighbourhood of zero. Since $\cT$ is linear, Proposition~\ref{pro:ddef} yields the actual (as opposed to formal) Taylor series expansion
	\[
		E_x(u) = -\frac{1}{2} \sum_{i = 0}^M u^{i + 2} (\cH f_i)(x) + \sum_{i = 0}^M \sum_{\ell \ge 3} u^{i + \ell} (\cD_{i, \ell} f_i)(x).
	\]
	We constructed $(f_j)_{j \ge 0}$ in Proposition~\ref{prop:formal-profile-main} so that $\cT \cF = \cF$. It readily follows that $E_x^{(k)}(0) = 0$ for $0 \le k \le M + 2$.

	We next establish a bound for $E_x^{(M + 3)}( \cdot )$ so we  may apply Taylor's theorem. The $(M + 3)$rd derivative of $F(u, x)$ with respect to $u$ vanishes. Hence we need to bound the derivatives of
	\[
		(\cT F)(u, x) = \frac{\rho(u)e^{\eta(u)}}{2} \sum_{s \in \{ - 1, 1\}} C_s(u, x)\sum_{i = 0}^M (u\rho(u))^i f_i((x + su)\rho(u)).
	\]
	Since $f_i \in \cV$ and $\cV$ is closed under taking derivatives by~\eqref{eq:Airy_derivatives}, it follows from~\eqref{eq:fexpdecay} that there are $C_M, c_M > 0$ with
	\begin{align}
		\label{eq:devfibound}
		|f_i^{(k)}(y)| \le C_M e^{-c_M y^{3/2}}, \qquad y \ge 0,
	\end{align}
	for all $0 \le i \le M$ and $0 \le k \le M + 3$. The derivatives of $\rho$ and $\eta$ are bounded on the interval $[0, 1/2]$. The numerators and denominators in~\eqref{eq:C_1C_{-1}} are polynomials in $u$ and $x$. Both denominators are bounded from below by $2$ for $0 \le u \le 1/2$ and $x \ge 0$. Hence the derivatives of $C_s(u, x)$ with respect to $u$ up to order $M + 3$ are bounded by a single polynomial in $x$ that is independent of $u$. The same holds for the derivatives of $(x + su)\rho(u)$.

	By the product rule and the chain rule, every term of the $(M + 3)$rd derivative of $(\cT F)(u, x)$ contains a factor $f_i^{(k)}((x + su)\rho(u))$ with $k \le M + 3$. If $x \ge 1$, then $(x + su)\rho(u) \ge x - u \ge x/2$. Hence the term is bounded in absolute value by a polynomial in $x$ times $e^{-c_M (x/2)^{3/2}}$. If $h_N \le x \le 1$, then $(x + su)\rho(u) \in [0, 2]$, so the term is bounded. It follows that for some constants $C, c > 0$
	\[
		\sup_{0 \le u \le h_N} |E_x^{(M + 3)}(u)| \le C e^{-c x^{3/2}}, \qquad x \ge h_N.
	\]
	Since $E_x^{(k)}(0) = 0$ for $0 \le k \le M + 2$, it follows by Taylor's theorem with integral remainder that
	\begin{align*}
		E_x(h_N) = \frac{1}{(M + 2)!} \int_0^{h_N} (h_N - u)^{M + 2} E_x^{(M + 3)}(u)\,\dd u
	\end{align*}
	satisfies
	\begin{align*}
		|E_x(h_N)| &\le \frac{C_M h_N^{M + 3}}{(M + 3)!} e^{-c_M x^{3/2}}.
	\end{align*}
	By~\eqref{eq:respt} it follows that for all $m \in \Lambda_N$ that satisfy $m - 1, m + 1 \in \Lambda_{N - 1}$ we have
	\begin{align}
		\label{eq:fnc}
		|R_N^{[M]}(m)| \le C h_N^{M + 4} e^{-c x_{N, m}^{3/2}}.
	\end{align}
	If $N$ is even and $m = 0$, then $m - 1 \notin \Lambda_{N - 1}$ but~\eqref{eq:respt} still holds. To see this, note that
	\[
		R_N^{[M]}(0) = \bigl(\widehat{\mT}_N V_{N - 1}^{[M]}\bigr)(0) - V_N^{[M]}(0) = \frac{e^{g_{N - 1} - g_N}}{2} c^\downarrow_{N, 0} V_{N - 1}^{[M]}(1) - V_N^{[M]}(0).
	\]
	Moreover $x_{N, 0} = h_N$, $h_N \rho(h_N) = h_{N - 1}$ and $F(h_{N - 1}, 0) = 0$. Hence
	\begin{align*}
		&h_N E_{x_{N, 0}}(h_N)  = h_N (\cT F)(h_N, h_N) - V_N^{[M]}(0) \\
		& \quad = \frac{h_{N - 1} e^{g_{N - 1} - g_N}}{2} \Bigl(c^\downarrow_{N, 0} F(h_{N - 1}, 2h_{N - 1}) + C_{-1}(h_N, h_N) F(h_{N - 1}, 0)\Bigr) - V_N^{[M]}(0) \\
		& \quad = \frac{e^{g_{N - 1} - g_N}}{2} c^\downarrow_{N, 0} V_{N - 1}^{[M]}(1) - V_N^{[M]}(0).
	\end{align*}
	If $N$ is odd, the smallest element of $\Lambda_N$ is $m=1$. Since $m-1=0\in\Lambda_{N-1}$, formula~\eqref{eq:respt} also holds in this case.

	Regardless of the parity of $N$, the largest index in $\Lambda_{N - 1}$ is $N - 3$. Thus at $m = N - 2$ we have $m + 1 = N - 1 \notin \Lambda_{N - 1}$. Hence
	\[
		\bigl(\widehat{\mT}_N V_{N - 1}^{[M]}\bigr)(N - 2) = \frac{e^{\eta(h_N)}}{2} c^\uparrow_{N, N - 2} V_{N - 1}^{[M]}(N - 3).
	\]
	In $(\cT F)( h_N, x_{N, N - 2})$ the second arguments of $F$  for the two sum indices $+1$ and $-1$ are given by
	\begin{align*}
		(x_{N, N - 2} + h_N)\rho(h_N) &= Nh_{N - 1}, \\
		(x_{N, N - 2} - h_N)\rho(h_N) &= (N - 2)h_{N - 1} = x_{N - 1, N - 3}.
	\end{align*}
	Hence we obtain
	\begin{align*}
		h_N E_{x_{N, N - 2}}(h_N) = R_N^{[M]}(N - 2) + \frac{e^{\eta(h_N)}}{2} c^\downarrow_{N, N - 2} h_{N - 1} F(h_{N - 1}, Nh_{N - 1}).
	\end{align*}
	Both $e^{\eta(h_N)}$ and $c^\downarrow_{N, N - 2}$ are bounded, and
	\begin{align*}
		|F(h_{N - 1}, Nh_{N - 1})| \le \sum_{i = 0}^M h_{N - 1}^i |f_i(Nh_{N - 1})| \le C_M e^{-c_M (Nh_{N - 1})^{3/2}} \le C_M e^{-c_M N}.
	\end{align*}
	Hence
	\[
		\bigl|R_N^{[M]}(N - 2) - h_N E_{x_{N, N - 2}}(h_N)\bigr| \le C_M h_N e^{-c_M N}.
	\]

	Note that by Lemma~\ref{lem:rsum}, $h_N \sum_{m \in \Lambda_N} e^{-c_M x_{N, m}^{3/2}} = O_M(1)$. 	With~\eqref{eq:respt} and~\eqref{eq:fnc} it follows that
	\begin{align}
		\label{eq:fa}
		\|R_N^{[M]}\|_1 \le C_M h_N^{M + 4} \sum_{m \in \Lambda_N} e^{-c_M x_{N, m}^{3/2}} + C_M h_N e^{-c_M N} = O_M(h_N^{M + 3}).
	\end{align}
	This proves the first of the two asserted estimates.

	In column $j$ of the matrix of $\widehat{\mT}_N$, only the entries with row indices $j - 1$ and $j + 1$ can be nonzero. Since these entries are uniformly bounded, so are the column sums. Hence for some $C > 0$
	\begin{align}
		\label{eq:onebd}
		\|\widehat{\mT}_N u\|_1 \le \sum_{j \in \Lambda_{N - 1}} |u(j)| \sum_{m \in \Lambda_N} |(\widehat{\mT}_N)_{m, j}| \le C \|u\|_1, \qquad u \in \ndR^{\Lambda_{N - 1}}.
	\end{align}
	For even $N$ it follows by~\eqref{eq:onebd} and~\eqref{eq:fa} that
	\begin{align*}
		\|\mC_N V_{N - 2}^{[M]} - V_N^{[M]}\|_1 = \| R_N^{[M]} + \widehat{\mT}_N R_{N - 1}^{[M]} \|_1 = O_M(h_N^{M + 3}).
	\end{align*}
	This concludes the proof. 
\end{proof}

\section{Comparison with the Airy semigroup}
\label{sec:comparison}

We compare products of the operators $\mC_N$ with the Airy semigroup. We first identify lattice vectors with piecewise constant functions. We then prove convergence in operator norm on $L^1(]0, \infty[)$ to the operator $\mP_t$ in~\eqref{eq:airykernel}. Finally, we use the spectral estimate for the Airy semigroup to obtain a contraction for the discrete products.

\subsection{Embeddings and finite products}

For any even integer $N$ and integers $j \ge 0$ with $L := N - 2j \ge 2$, define
\begin{equation}
	\label{eq:two-step-product}
	\mC_{N : j} := \mC_N \mC_{N - 2} \cdots\mC_{L + 2}, \qquad \mC_{N : 0} := \mathrm{Id}_{\ndR^{\Lambda_N}}.
\end{equation}
Thus $\mC_{N : j}$ maps vectors indexed by $\Lambda_L$ to vectors indexed by $\Lambda_N$. For even $N$ and $m \in \Lambda_N$, define the cell
\[
	C_{N, m} := ]mh_N, (m + 2)h_N].
\]
This way, $C_{N, m}$ has length $2h_N$ and midpoint $x_{N, m}$. The union of these intervals  is $]0, Nh_N]$.  For each $u \in \ndR^{\Lambda_N}$, define the piecewise constant function $\cE_N u \in L^1(]0, \infty[)$ by
\begin{align*}
	(\cE_N u)(x) &:= \frac{u(m)}{2h_N}, && m \in \Lambda_N, \quad x \in C_{N, m}, \\
	(\cE_N u)(x) &:= 0, && x > N h_N.
\end{align*}
For an integrable function $f : ]0, \infty[ \to \ndR$, define the vector $\cI_N f \in \ndR^{\Lambda_N}$ by
\[
	(\cI_N f)(m) := \int_{C_{N, m}} f(x)\,\dd x, \qquad m \in \Lambda_N.
\]
Note that
\begin{align*}
	(\cI_N \cE_N u)(m) &= \int_{C_{N, m}} \frac{u(m)}{2h_N}\,\dd x = u(m), \\
	\|\cE_N u\|_1 &= \sum_{m \in \Lambda_N} \int_{C_{N, m}} \frac{|u(m)|}{2h_N}\,\dd x = \|u\|_1, \\
	\|\cI_N f\|_1 &= \sum_{m \in \Lambda_N} \Bigl| \int_{C_{N, m}} f(x)\,\dd x\Bigr| \le \int_0^{Nh_N} |f(x)| \,\dd x \le \|f\|_1.
\end{align*}
To summarise:
\begin{align}
	\label{eq:emb}
	\cI_N \cE_N = \mathrm{Id}, \qquad \|\cE_N u\|_1 = \|u\|_1, \qquad \|\cI_N f\|_1 \le \|f\|_1.
\end{align}

Let $(\mS_{q,m})_{q \ge 0}$ denote the random walk on $\ndZ$ started at $m \in 2\ndN_0$, with displacements $1$ and $-1$ having both probability $1/2$. This way, after two steps, the displacements $-2$ , $0$, and $2$ have probabilities $1/4$, $1/2$ and $1/4$. Let $\tau$ be its first visit to $-1$. 
For all $\ell, m \in 2 \ndN_0$ and $j \in \ndN_0$ set
\begin{align}
	\label{eq:Hdef}
	H^j(\ell, m) := \Prb{\mS_{2j,m} = \ell, \ \tau > 2j}, \qquad \ell, m \in 2\ndN_0.
\end{align}
This way, $H^j$ is the $j$th power of the matrix $H = H^1$ given by
\begin{align}
	\label{eq:hdef}
	H(\ell,m)=\begin{cases}
		1/4,&|\ell-m|=2,\\
		1/2,&\ell=m>0,\\
		1/4,&\ell=m=0,\\
		0,&\text{otherwise}.
	\end{cases}, \qquad\qquad 
	H=\begin{pNiceMatrix}[first-row,last-col]
	0 & 2 & 4 & 6 & \cdots & \\[2mm]
	\dfrac{1}{4} & \dfrac{1}{4} & 0 & 0 & \cdots & 0 \\[2mm]
	\dfrac{1}{4} & \dfrac{1}{2} & \dfrac{1}{4} & 0 & \cdots & 2 \\[2mm]
	0 & \dfrac{1}{4} & \dfrac{1}{2} & \dfrac{1}{4} & \cdots & 4 \\[2mm]
	0 & 0 & \dfrac{1}{4} & \dfrac{1}{2} & \ddots & 6 \\[2mm]
	\vdots & \vdots & \vdots & \ddots & \ddots & \vdots
	\end{pNiceMatrix}.
\end{align}
\noindent For $q \in \ndN_0$ and $v \in \ndZ$, we have by~\cite[Ch.~III, Sec.~2, Eq.~(2.2)]{zbMATH03249395}
\begin{align}
	\label{eq:bqformula}
	b_q(v) := \Prb{\mS_{q,0} = v} = 2^{-q} \binom{q}{(q + v)/2},
\end{align}
with $b_q(v)=0$ unless $|v| \le q$ and $v \equiv q \pmod{2}$. By the discrete reflection principle~\cite[Ch.~III, Sec.~1]{zbMATH03249395} it holds for all $\ell, m \in 2 \ndN_0$ and $j \in \ndN_0$ that
\begin{align}
	\label{eq:reflect}
	H^j(\ell, m) = b_{2j}(\ell - m) - b_{2j}(\ell + m + 2).
\end{align}
To see this, simply note that reflection about $-1$ sends the starting point $m$ to $-m-2$.  We record essential bounds on the transition matrix $H$  by~\cite{zbMATH00428653}.
\begin{lemma}
	There are constants $C, c > 0$ such that for all $j \in \ndN_0$, $v \in \ndZ$, and $\ell, m \in 2 \ndN_0$
	\begin{align}
		\label{eq:bgauss}
		b_{2j}(v) &\le \frac{C}{\sqrt{j + 1}} \exp\left(-\frac{cv^2}{j + 1}\right), \\
		\label{eq:hgauss}
		H^j(\ell, m) &\le \frac{C}{\sqrt{j + 1}} \exp\left(-\frac{c(\ell - m)^2}{j + 1}\right).
	\end{align}
	Moreover,
	\begin{align}
		\label{eq:hrow}
		\sum_{\ell \in 2\ndN_0} H^j(\ell, m) \le C\min \left\{1, \frac{m + 1}{\sqrt{j + 1}}\right\}.
	\end{align}
\end{lemma}
\begin{proof}
	Inequality~\eqref{eq:bgauss} follows from~\cite[Thm.~5.1, Eq.~(13)]{zbMATH00428653}, applied to the two-step walk. Inequality~\eqref{eq:hgauss} readily follows from~\eqref{eq:bgauss} and~\eqref{eq:reflect}. For the column sum, write $m = 2r$ and $\ell = 2k$. By~\eqref{eq:reflect} 
	\begin{align*}
		\sum_{\ell \in 2\ndN_0} H^j(\ell, m) &= \sum_{k \ge 0} \left(b_{2j}(2k - 2r) - b_{2j}(2k + 2r + 2)\right)\\
		&= \sum_{q \ge -r} b_{2j}(2q) - \sum_{q \ge r + 1} b_{2j}(2q)\\
		&= \sum_{q = -r}^{r} b_{2j}(2q).
	\end{align*}
	There are $2r + 1 = m + 1$ terms. By~\eqref{eq:bgauss} each is bounded from above by $C/\sqrt{j + 1}$. Moreover, $\sum_{q = -r}^{r} b_{2j}(2q) = \mathbb{P}(\mS_{2j,0} \in [-2r,2r]) \le 1$. This proves~\eqref{eq:hrow}.
\end{proof}

We extend any finite matrix by zero outside the range of its indices, so that we may compare its coefficients to those of $H$.

\begin{lemma}
	\label{lem:cstable}
	Fix $t_1 > 0$. There is a constant $C_{t_1}>0$ such that for all sufficiently large even $N$ and all integers $0 \le j \le t_1 h_N^{-2}$ satisfying $L := N - 2j \ge 2$,
	\begin{align}
		\label{eq:cdom}
		\mC_{N : j}(\ell, m) \le C_{t_1} H^j(\ell, m), \qquad \ell, m \in 2 \ndN_0.
	\end{align}
	Consequently,
	\[
		\|\mC_{N : j} u\|_1 \le C_{t_1}\|u\|_1, \qquad u \in \ndR^{\Lambda_L}.
	\]
\end{lemma}
\begin{proof}
	For even integers $s \ge 8$ and even row indices $\ell$, we have by~\eqref{eq:kdistinct} and Lemma~\ref{lem:kcoef} 
	\begin{align*}
		\frac{[\mK_s]_{\ell,\ell + 2}}{4} &= \frac{k_s^+(\ell)}{4} \le \frac{1 + 2/s}{4}, && 0 \le \ell \le s - 6, \\
		\frac{[\mK_s]_{\ell,\ell}}{4} &= \frac{k_s^0(\ell)}{4} < \frac{1}{2}, && 2 \le \ell \le s - 4, \\
		\frac{[\mK_s]_{\ell,\ell - 2}}{4} &= \frac{k_s^-(\ell)}{4} < \frac{1}{4}, && 2 \le \ell \le s - 2.
	\end{align*}
	By~\eqref{eq:except} we also have $[\mK_s]_{0,0}/4 = (3s - 4)/(12s) < 1/4 = H(0,0)$. All other entries of $\mK_s$ are zero. Hence
	\[
		[\mK_s]_{\ell,m}/4 \le (1 + 2/s) H(\ell,m)
	\]
	for all $\ell, m \in 2\ndN_0$. We have $\mC_s = e^{-(g_s - g_{s - 2})}\mK_s/4$ and $e^{-(g_s - g_{s - 2})} = 1 + O(h_s^2)$ by~\eqref{eq:opnorm}. Using $s^{-1} = h_s^3 \le h_s^2$ it follows that there is a constant $C > 0$ such that, for all sufficiently large even $s$,
	\begin{align}
		\label{eq:cstep}
		\mC_s(\ell,m) \le (1 + C h_s^2) H(\ell,m), \qquad \ell,m \in 2\ndN_0.
	\end{align}
	
	Note that $\mC_{N:0}$ is the identity on $\ndR^{\Lambda_N}$ and $H^0$ is the identity on $\ndR^{2 \ndN_0}$. Hence the asserted bounds hold trivially for $j=0$.  Suppose that $1 \le j \le t_1 h_N^{-2}$. Then  
	\begin{align*}
		\prod_{i = 1}^{j} (1 + Ch_{L + 2i}^2) \le \exp\left(C\sum_{i = 1}^{j} h_{L + 2i}^2\right) \le \exp(O_{t_1}(jh_N^2)) = O_{t_1}(1).
	\end{align*}
	Fix $m_0, \ldots, m_j \in 2\ndN_0$ with $m_0 = m$ and $m_j = \ell$. Multiplying~\eqref{eq:cstep} for $s = L + 2i$, $1 \le i \le j$ yields
	\begin{align*}
		\prod_{i = 1}^j \mC_{L + 2i}(m_i,m_{i - 1}) &\le C_{t_1} \prod_{i = 1}^j H(m_i,m_{i - 1}).
	\end{align*}
	Summing over all $m_1,\ldots,m_{j - 1} \in 2\ndN_0$ gives~\eqref{eq:cdom} by matrix multiplication. Note that $\sum_{\ell \in 2\ndN_0} H^j(\ell,m) \le 1$. Hence for every $u \in \ndR^{\Lambda_L}$ it follows by~ \eqref{eq:cdom} that
	\[
		\|\mC_{N:j} u\|_1  \le C_{t_1} \sum_{m \in \Lambda_L} |u(m)| \sum_{\ell \in 2\ndN_0} H^j(\ell,m) \le C_{t_1} \|u\|_1.
	\]
\end{proof}

\begin{lemma}
	There are constants $C, c > 0$ such that for all large even~$N$
	\begin{align}
		\label{eq:qloss}
		\sum_{\ell \in \Lambda_N} \mC_N(\ell, m) \le 1 + Ch_N^2 - ch_N^2 x_{N - 2, m}, \qquad m \in \Lambda_{N - 2}.
	\end{align}
\end{lemma}
\begin{proof}
	For $m > 0$ it follows by Lemma~\ref{lem:columns} and~\eqref{eq:opnorm}  that
	\begin{align*}
		\sum_{\ell \in \Lambda_N} \mC_N(\ell, m) &= \frac{e^{-(g_N - g_{N - 2})}}{4} \cQ_N(m)\\
		&\le (1 + O(h_N^2)) \left(1 + \frac{1}{2N} - \frac{m}{12N}\right)\\
		&\le 1 + O(h_N^2) - \frac{m}{12N}.
	\end{align*}
	Since $\cQ_N(0) < 2$ by Lemma~\ref{lem:columns}, the same upper bound also holds for $m=0$. Moreover,
	\[
		h_N^2 x_{N - 2, m} = N^{-2/3}(m+1)(N-2)^{-1/3}
	\]
	For $m \le N^{1/4}$ this is $o(h_N^2)$, and for $N^{1/4} \le m \le N-4$ this is asymptotically equivalent to $m/N$. Hence~\eqref{eq:qloss} holds.
\end{proof}

\subsection{Operator norm convergence}
Let $0 < t_0 < t_1 < \infty$. Throughout this subsection, $N$ is even and $j \ge 1$ is an integer satisfying
\begin{align}
	\label{eq:jrestr}
	t_0 N^{2/3} \le j \le t_1 N^{2/3}, \qquad L := N - 2j \ge 2.
\end{align}
In particular, $t_N := j h_N^2 \in [t_0, t_1]$. All limits are taken as $N$ tends to infinity through the even integers. Constants in uniform estimates may depend on $t_0$ and $t_1$. 

Recall that $(\mS_{q, m})_{q \ge 0}$ denotes the simple symmetric random walk from~\eqref{eq:Hdef} started at $\mS_{0, m} = m$, and that $\tau$ denotes its first visit to $-1$.

\begin{lemma}
	\label{lem:oplimit-walk}
	For $m \in \Lambda_L$,  write $\Delta_q := \mS_{q, m} - \mS_{q - 1, m}$. On the event $\{\tau > 2j\}$, for each $1 \le q \le 2j$ set $r = \mS_{q, m}$, $s = L + q$, and
	\begin{align*}
		w_q &:= c^{\downarrow}_{s, r} = 1 + \frac{2}{3s + r - 6} && \text{if } \Delta_q = -1, \\
		w_q &:= c^{\uparrow}_{s, r} = 1 - \frac{2r + 4}{3(s + r)} && \text{if } \Delta_q = 1.
	\end{align*}
	Set $\omega_{N, j} := e^{g_L - g_N} \prod_{q = 1}^{2j} w_q$ on $\{\tau > 2j\}$ and $\omega_{N, j} := 0$ on $\{\tau \le 2j\}$. Then for every $\ell \in \Lambda_N$,
	\begin{align}
		\label{eq:dbridge}
		\mC_{N : j}(\ell, m) &= \Exb{\omega_{N, j} \mathbf{1}_{\{\mS_{2j, m} = \ell\}}}.
	\end{align}
	Moreover, there is a constant $C$ such that, uniformly for $m \in \Lambda_L$, $N$ non-negative integers, and $j$ satisfying~\eqref{eq:jrestr}
	\begin{align}
		\label{eq:womnjbound}
		0 \le \omega_{N, j} \le C.
	\end{align}
\end{lemma}
\begin{proof}
	At time $1 \le q \le 2j$, the walk has the same parity as $L + q$ and satisfies $\mS_{q, m} \le m + q \le L + q - 2$. Hence $\mS_{q,m} \in \Lambda_{L + q}$ for all $1 \le q \le 2j$ exactly if $\tau > 2j$. Since $\mC_{N : j} = \widehat{\mT}_N \cdots \widehat{\mT}_{L + 1}$, each path from $m$ to $\ell$ contributes $2^{-2j}\omega_{N, j}$. Since any single path has probability $2^{-2j}$, summing over these paths gives~\eqref{eq:dbridge}.
	
	Note that since $L = N - O(N^{2/3})$ we have 
	\begin{align}
		\label{eq:oplimit-mesh}
		h_i/h_N = (N/i)^{1/3} = 1 + O(h_N), \qquad L \le i \le N.
	\end{align}
	By~\eqref{eq:opnorm} it follows that
	\[
		g_i - g_{i - 2} = ah_i^2 + O(h_i^5) = a h_N^2 + O(h_N^3).
	\]
	Hence
	\begin{align}
		\label{eq:gilette}
		g_N - g_L &= j\bigl(a h_N^2 + O(h_N^3)\bigr) = a t_N + O(h_N).
	\end{align}
	On a path avoiding $-1$, we have  $0<c^{\uparrow}_{s, r} \le 1$ and $0<c^{\downarrow}_{s, r} \le 1 + C/N$ for a fixed constant $C>0$. Using~\eqref{eq:gilette} and~\eqref{eq:jrestr} it follows that
	\[
		\omega_{N, j} \le e^{g_L - g_N}(1 + C/N)^{2j} = \exp(-a t_N + O(h_N) + O(j/N) ) = O(1).
	\]
\end{proof}

\begin{lemma}
	\label{lem:oplimit-area}
	Let $m \in \Lambda_L$. Set $z_q := (\mS_{q, m} + 1)h_N$ for $0 \le q \le 2j$, so that $z_0 = x_{N, m}$. Let $X_N \colon [0, 1] \to \ndR$ be the function with $X_N(q/(2j)) = z_q$ for integers $0 \le q \le 2j$ and linear interpolation between these values. For each fixed $R > 0$, uniformly on $\{\tau > 2j,\, \max_{0 \le q \le 2j} z_q \le R\}$,
	\begin{align}
		\label{eq:pathprod}
		\omega_{N, j} = \exp\left(-a t_N - \frac{2t_N}{3} \int_0^1 X_N(u) \,\dd{u} + O_R(h_N)\right).
	\end{align}
\end{lemma}
\begin{proof}
	On $\{\tau > 2j, \, \max_{0 \le q \le 2j} z_q \le R\}$, substituting $r = z_q/h_N - 1$ and using $s/N = 1 + O(h_N)$ gives
	\begin{align*}
		\frac{2r + 4}{3(s + r)} &= \frac{2z_q h_N^2 + 2h_N^3}{3(s/N + z_q h_N^2 - h_N^3)} = \frac{2}{3} z_q h_N^2 + O_R(h_N^3), \\
		\frac{2}{3s + r - 6} &= \frac{2h_N^3}{3s/N + z_q h_N^2 - 7h_N^3} = \frac{2}{3} h_N^3 + O_R(h_N^4).
	\end{align*}
	Hence 
	\begin{align}
		\label{eq:pathstep}
		\log w_q &= -\frac{2}{3} h_N^2 z_q \mathbf{1}_{\{\Delta_q = 1\}} + O_R(h_N^3).
	\end{align}
	Note that
	\begin{align*}
		z_q^2 - z_{q - 1}^2 = z_q^2 - (z_q - h_N \Delta_q)^2 = 2h_N \Delta_q z_q - h_N^2,
	\end{align*}
	and hence
	\begin{align}
		\label{eq:combinea1}
		h_N^2 \sum_{q = 1}^{2j} \Delta_q z_q = \frac{h_N}{2} \sum_{q = 1}^{2j} (z_q^2 - z_{q - 1}^2 + h_N^2) = \frac{h_N}{2} (z_{2j}^2 - z_0^2) + j h_N^3 = O_R(h_N),
	\end{align}
	since $z_0, z_{2j} \in [0, R]$, and $j h_N^3 = t_N h_N \le t_1 h_N$. Thus
	\begin{align}
		\label{eq:combinea2}
		h_N^2 \sum_{q = 1}^{2j} z_q = 2t_N \int_0^1 X_N(u) \,\dd{u} + \frac{h_N^2}{2} (z_{2j} - z_0).
	\end{align}
	Combining~\eqref{eq:combinea1} and~\eqref{eq:combinea2}, we obtain
	\begin{align*}
		h_N^2 \sum_{q = 1}^{2j} z_q \mathbf{1}_{\{\Delta_q = 1\}} = \frac{h_N^2}{2} \sum_{q = 1}^{2j} z_q + \frac{h_N^2}{2} \sum_{q = 1}^{2j} \Delta_q z_q = t_N \int_0^1 X_N(u) \,\dd{u} + O_R(h_N).
	\end{align*}
	Since $\log \omega_{N, j} = g_L - g_N + \sum_{q = 1}^{2j} \log w_q$, we may sum~\eqref{eq:pathstep} and use again $j h_N^3 = O(h_N)$ to obtain
	\begin{align*}
		\omega_{N, j} = \exp\left(-a t_N - \frac{2t_N}{3} \int_0^1 X_N(u) \,\dd{u} + O_R(h_N)\right).
	\end{align*}
\end{proof}

For $t>0$ the integral kernel of $\mP_t$ defined in~\eqref{eq:ktkernel} satisfies
\[
	K_t(x, y) = e^{-a t} p_{2t}(y, x) \Exb{\exp\left(-\frac{2t}{3} \int_0^1 B_{y, x}^{2t}(2t u) \,\dd{u}\right) \mathbf{1}_{\{\min B_{y, x}^{2t} > 0\}}}, \qquad x,y>0
\]
by an elementary substitution and symmetry $K_t(x,y) = K_t(y,x)$. We extend it in a continuous manner by $K_t(x,0)=0$.

\begin{lemma}
	\label{lem:oplimit-entry}
	Let $j = j_N$ satisfy~\eqref{eq:jrestr}, $m = m(N) \in \Lambda_L$, and $\ell = \ell(N) \in \Lambda_N$. Suppose that
	\[
		t_N \to t \in [t_0, t_1], \qquad x_{N, m} \to y \ge 0, \qquad x_{N, \ell} \to x > 0.
	\]
	Then
	\begin{align}
		\label{eq:locallim}
		\frac{\mC_{N : j}(\ell, m)}{2h_N} \to K_t(x, y).
	\end{align}
\end{lemma}
\begin{proof}
	We have
	\[
		h_N \sqrt{2j} = \sqrt{2t_N} \to \sqrt{2t}, \qquad \frac{\ell - m}{\sqrt{2j}} = \frac{x_{N, \ell} - x_{N, m}}{\sqrt{2t_N}} \to \frac{x - y}{\sqrt{2t}}.
	\]
	Since $\ell - m$ is even and $\ell - m = O(\sqrt{j})$, Stirling's formula applied to~\eqref{eq:bqformula} gives
	\[
		\frac{b_{2j}(\ell - m)}{2h_N} = \frac{1 + o(1)}{\sqrt{4\pi t_N}} \exp\left(-\frac{(x_{N, \ell} - x_{N, m})^2}{4t_N}\right) \to p_{2t}(y, x) > 0,
	\]
	where $p_{2t}(\cdot, \cdot)$ is the Brownian transition density from~\eqref{eq:bmdensity}. Hence
	\begin{align}
		\label{eq:almooost}
		\frac{\mC_{N : j}(\ell, m)}{2h_N} \sim p_{2t}(y, x) \Exb{\omega_{N, j} \mid \mS_{2j, m} = \ell}.
	\end{align}
	We may apply Liggett's invariance principle for random walk bridges~\cite[Thm.~4]{zbMATH03288283} to the translated walk $(\mS_{q, m} - m)_{0 \le q \le 2j}$ conditioned to end at $\ell - m$. Since $X_N(0) = x_{N, m} \to y$, it follows that conditionally on $\mS_{2j, m} = \ell$ we have
	\begin{align}
		\label{eq:claim}
		X_N &\convdis (B_{y, x}^{2t}(2t u))_{0 \le u \le 1} \quad \text{in } C([0, 1]).
	\end{align}
	Since $X_N$ is the linear interpolation of the values $z_q$, we have $\tau > 2j$ if and only if $\min_{0 \le u \le 1} X_N(u) > 0$. Recall that  $\omega_{N, j} = 0$ on $\{\tau \le 2j\}$. By~\eqref{eq:pathprod} it follows that on the event $\{\max X_N \le R\}$, we have 
	\[
		\omega_{N, j} = \exp\left(-a t_N - \frac{2t_N}{3} \int_0^1 X_N(u) \,\dd{u}\right) \mathbf{1}_{\{\min X_N > 0\}} + O_R(h_N).
	\]
	By~\eqref{eq:womnjbound} we have $0 \le \omega_{N,j} \le C$, and the first term on the right hand side of the equation  is bounded by $\exp(|a|t_1)$. Hence the conditional expectation given $\mS_{2j, m} = \ell$ of the absolute difference between $\omega_{N, j}$ and this term is bounded by
	\[
		O_R(h_N) + (C + \exp(|a|t_1)) \Prb{\max X_N > R \mid \mS_{2j, m} = \ell}.
	\]
	By~\eqref{eq:claim} we know that $\sup_N \Prb{\max X_N > R \mid \mS_{2j, m} = \ell}$ tends to zero as $R$ tends to infinity. Using~\eqref{eq:almooost} and $\Prb{\min B_{y, x}^{2t} = 0} = 0$ and $t_N \to t$ it follows that 
	\begin{align*}
		\frac{\mC_{N : j}(\ell, m)}{2h_N} \to e^{-a t} p_{2t}(y, x) \Exb{\exp\left(-\frac{2t}{3} \int_0^1  B_{y, x}^{2t}(2tu) \,\dd{u}\right) \mathbf{1}_{\{\min  B_{y, x}^{2t} > 0\}}} = K_t(x, y).
	\end{align*}
\end{proof}

For each $\ell \in \Lambda_N$ and $m \in \Lambda_L$, set
\[
	\cK_{N, j}(x, y) := \frac{\mC_{N : j}(\ell, m)}{2h_N}, \qquad (x, y) \in C_{N, \ell} \times C_{L, m}.
\]
These rectangles partition $]0, N h_N] \times ]0, L h_L]$. Outside this domain, set $\cK_{N, j}(x, y) := 0$. The map $\cK_{N, j}$ is the integral kernel of $\cE_N \mC_{N : j} \cI_L$, that is, for all $f \in L^1(]0, \infty[)$ and $x \in C_{N, \ell}$,
\begin{align*}
	(\cE_N \mC_{N : j} \cI_L f)(x) = \sum_{m \in \Lambda_L} \frac{\mC_{N : j}(\ell, m)}{2h_N} \int_{C_{L, m}} f(y) \,\dd{y} = \int_0^{\infty} \cK_{N, j}(x, y) f(y) \,\dd{y}.
\end{align*}
This also holds for $x > N h_N$, as both sides of the equation vanish in this case. By Proposition~\ref{prop:kernel} and Tonelli's theorem it follows that
\begin{align}
	\label{eq:fstep}
	\| \cE_N \mC_{N : j} \cI_L - \mP_{t_N} \|_{L^1(]0, \infty[) \to L^1(]0, \infty[)} \le \sup_{y > 0} \int_0^{\infty} \lvert \cK_{N, j}(x, y) - K_{t_N}(x, y) \rvert \,\dd{x}.
\end{align}

\begin{lemma}
	\label{lem:oplimit-bounded-columns}
	For each $A > 0$, we have uniformly for all $j$ satisfying~\eqref{eq:jrestr}
	\[
		\sup_{0 < y \le A} \int_0^{\infty} \lvert \cK_{N, j}(x, y) - K_{t_N}(x, y) \rvert \,\dd{x} \to 0.
	\]
\end{lemma}
\begin{proof}
	Suppose that the asserted convergence fails. Then there exists $\epsilon>0$, a sequence $j=j_N$ satisfying~\eqref{eq:jrestr}, and a sequence $0 < y_N \le A$ with
	\[
		\int_0^{\infty} \lvert \cK_{N, j}(x, y_N) - K_{t_N}(x, y_N) \rvert \,\dd{x} \ge \epsilon.
	\]
	By passing to a subsequence we may without loss of generality assume that  $t_N \to t \in [t_0, t_1]$ and $y_N \to y \in [0, A]$. If $y_N > L h_L$, then $\cK_{N, j}(\cdot, y_N) = 0$ by definition, so~\eqref{eq:bridgeunif} gives
	\[
		\int_0^{\infty} \lvert \cK_{N, j}(x, y_N) - K_{t_N}(x, y_N) \rvert \,\dd{x} = \int_0^{\infty} K_{t_N}(x, y_N) \,\dd{x} \le C e^{-c y_N} \le C e^{-c L h_L}.
	\]
	Since $L h_L = L^{2/3} \to \infty$, it follows that $y_N \le L h_L$ for all sufficiently large $N$. Thus there is a unique $m = m_N \in \Lambda_L$ with $y_N \in C_{L, m}$. Note that
	\[
		x_{L, m} = (N/L)^{1/3} x_{N, m}, \qquad \lvert y_N - x_{L, m} \rvert \le h_L.
	\]
	Hence $x_{N, m} \to y$.  Let $x>0$. It follows from~\eqref{eq:locallim} and continuity of the limiting kernel that both $\cK_{N, j}(x, y_N)$ and $K_{t_N}(x, y_N)$ tend to $K_t(x, y)$. 
	
	We have  $x \in C_{N, \ell}$ for some~$\ell=\ell(N)$. By~\eqref{eq:cdom} and~\eqref{eq:hgauss} we have $\cK_{N, j}(x, y_N) \le C_A e^{-c x^2}$ for some constant $C_A>0$ that only depends on $A$. Indeed, $h_N \sqrt{j} = \sqrt{t_N} \in [\sqrt{t_0}, \sqrt{t_1}]$, $x_{N, m}$ is bounded, and $| x - x_{N, \ell} | \le h_N$. The same bound for $K_{t_N}(x, y_N)$ follows from~\eqref{eq:bridgeunif}. By dominated convergence it follows that
	\[
		\int_0^{\infty} \lvert \cK_{N, j}(x, y_N) - K_{t_N}(x, y_N) \rvert \,\dd{x} \to 0.
	\]
\end{proof}

\begin{lemma}
	\label{lem:oplimit-column-tail}
	There are $C,c>0$ such that for all $m \in \Lambda_L$, $y \in C_{L, m}$ and integers $j$ satisfying~\eqref{eq:jrestr}
	\begin{align}
		\label{eq:intail}
		\int_0^{\infty} \cK_{N, j}(x, y) \,\dd{x} = \sum_{\ell \in \Lambda_N} \mC_{N : j}(\ell, m) \le C \left(e^{-c t_0 x_{N, m}} + e^{-c x_{N, m}^2/t_1}\right).
	\end{align}
\end{lemma}
\begin{proof}
	Let $y \in C_{L, m}$. The equality in~\eqref{eq:intail} follows immediately from the definition of $\cK_{N,j}$. Summing~\eqref{eq:dbridge} over all $\ell \in \Lambda_N$ yields
	\begin{align}
		\label{eq:duh}
		\sum_{\ell \in \Lambda_N} \mC_{N : j}(\ell, m) = \Exb{\omega_{N, j}}.
	\end{align}
	Recall the notation $z_q = (\mS_{q, m} + 1)h_N$ from Lemma~\ref{lem:oplimit-area}. We first consider the contribution to $\Exb{\omega_{N, j}}$ from paths with $z_{2k} \ge x_{N, m}/2$ at every even time $0 \le 2k \le 2j$. Define the event $\cA := \{\min_{0 \le k \le j} z_{2k} \ge x_{N, m}/2\}$. Similar as in the justification of~\eqref{eq:dbridge}, each path of the walk started at $m$ and run for $2j$ steps has probability $2^{-2j}$. Thus $\Exb{\omega_{N, j} \mathbf{1}_{\cA}}$ is the sum of $2^{-2j}\omega_{N, j}$ over all paths in $\cA$. Paths that visit $-1$ have weight zero.
	
	Let $1 \le k \le j$ and set $i := L + 2k$. Suppose that the walk is at $u \in \Lambda_{i - 2}$ at time $2k - 2$ and at $v \in \Lambda_i$ at time $2k$. Summing over the possible locations $w \in \Lambda_{i-1}$ at the intermediate time $2k - 1$ gives the two-step matrix entry
	\[
	\mC_i(v, u) = \bigl(\widehat{\mT}_i \widehat{\mT}_{i - 1}\bigr)(v, u) = \sum_{w \in \Lambda_{i - 1}} \widehat{\mT}_i(v, w) \widehat{\mT}_{i - 1}(w, u).
	\]
	On the event $\cA$, the starting location $u$ of this pair satisfies
	\[
		x_{i - 2, u} = (u + 1) h_{i - 2} \ge (u + 1) h_N = z_{2k - 2} \ge \frac{x_{N, m}}{2}.
	\]
	Using~\eqref{eq:qloss} and~\eqref{eq:oplimit-mesh} it follows that
	\begin{align}
		\label{eq:bbbound}
		\sum_{v \in \Lambda_i} \mC_i(v, u) \le 1 + C_0 h_i^2 - c_0 h_i^2 x_{i - 2, u}
		\le \exp\left((C_1 - c_1 x_{N, m}) h_N^2\right)
	\end{align}
	for some constants $C_0, C_1, c_0, c_1>0$. Put $u_0 := m$ and let $u_k$ denote the location of the random walk at time $2k$. As in the derivation of~\eqref{eq:dbridge}, we have
	\[
		\Exb{\omega_{N, j} \mathbf{1}_{\cA}} = \sum_{\substack{u_1 \in \Lambda_{L + 2},\, \ldots,\, u_j \in \Lambda_N \\ (u_k + 1) h_N \ge x_{N, m}/2 \text{ for } 1 \le k \le j}} \prod_{k = 1}^{j} \mC_{L + 2k}(u_k, u_{k - 1}).
	\]
	Applying~\eqref{eq:bbbound} $j$ times we obtain
	\begin{align}
		\label{eq:duh2}
		\Exb{\omega_{N, j} \mathbf{1}_{\cA}} \le \exp\left((C_1 - c_1 x_{N, m}) j h_N^2\right) \le \exp\left(C_1 t_1 - c_1 t_0 x_{N, m}\right)
	\end{align}

	On the complementary event $\cA^c$, some even time $2k$ satisfies $(\mS_{2k, m} + 1) h_N < (m + 1) h_N/2$, so $m - \mS_{2k, m} > (m + 1)/2$. Since $\omega_{N, j} \le C$ by~\eqref{eq:womnjbound} and the shifted walk $(\mS_{q, m} - m)_{q \ge 0}$ has the same law as $(\mS_{q, 0})_{q \ge 0}$, it follows by the reflection principle and~\eqref{eq:bgauss} that for some constants $C_2,c_2>0$
	\begin{align*}
		\Exb{\omega_{N, j} \mathbf{1}_{\cA^c}}
		&\le C \Prb{\cA^c}
		\le C \Prb{\max_{0 \le q \le 2j} \lvert \mS_{q, 0} \rvert \ge \frac{m + 1}{2}} \le 4C \sum_{v \ge (m + 1)/2} b_{2j}(v) \\
		&\le C_2 \exp(-c_2 (m + 1)^2/j) \le C_2 \exp\left(-c_2 x_{N, m}^2/t_1\right).
	\end{align*}
	Together with~\eqref{eq:duh} and~\eqref{eq:duh2} it follows that
	\begin{align*}
		\sum_{\ell \in \Lambda_N} \mC_{N : j}(\ell, m) \le \exp\left(C_1 t_1 - c_1 t_0 x_{N, m}\right) + C_2 \exp(-c_2 x_{N, m}^2/t_1).
	\end{align*}
	This implies a bound as in~\eqref{eq:intail}.
\end{proof}

\begin{lemma}
	\label{lem:oplimit}
	Let $0 < t_0 < t_1 < \infty$. For even $N$ and integers $j \ge 1$ with $L = N - 2j \ge 2$, put $t_N = j h_N^2$. Then uniformly for all $j$ satisfying $t_0 \le t_N \le t_1$ we have
	\begin{align}
		\label{eq:oplimit}
		\|\cE_N \mC_{N : j} \cI_L - \mP_{t_N}\|_{L^1(]0, \infty[) \to L^1(]0, \infty[)} \longrightarrow 0
	\end{align}
	as $N$ tends to infinity through the even integers.
\end{lemma}
\begin{proof}
	Let $\epsilon > 0$. By~\eqref{eq:oplimit-mesh}, we have $h_L \le 2 h_N$  for all sufficiently large $N$ and all $j$ satisfying~\eqref{eq:jrestr}. For $0 < y \le L h_L$, let $m \in \Lambda_L$ be the unique index with $y \in C_{L, m}$. Since the right endpoint of this cell is $(m + 2) h_L$ and $m \ge 0$, we have
	\[
		y \le (m + 2) h_L \le 2(m + 1) h_L \le 4(m + 1) h_N = 4 x_{N, m}.
	\]
	By~\eqref{eq:intail} it follows that
	\[
		\int_0^{\infty} \cK_{N, j}(x, y) \,\dd{x} \le C \left(\exp\left(-\frac{c t_0 y}{4}\right) + \exp\left(-\frac{c y^2}{16 t_1}\right)\right).
	\]
	For $y > L h_L$ the left-hand side equals zero, so this bound holds for every $y > 0$. By~\eqref{eq:bridgeunif}, we also have $\int_0^{\infty} K_{t_N}(x, y) \,\dd{x} \le C e^{-c y}$ uniformly for $t_N \in [t_0, t_1]$ (with possibly different $C,c>0$). Both upper bounds tend to zero as $y \to \infty$. Thus, we may choose $A>0$ sufficiently large so that
	\[
		\sup_{y > A} \int_0^{\infty} \lvert \cK_{N, j}(x, y) - K_{t_N}(x, y) \rvert \,\dd{x} \le \epsilon.
	\]
	By Lemma~\ref{lem:oplimit-bounded-columns} it follows that for $N$ large enough we have for all $j$ satisfying~\eqref{eq:jrestr}
	\[
		\sup_{y > 0} \int_0^{\infty} \lvert \cK_{N, j}(x, y) - K_{t_N}(x, y) \rvert \,\dd{x} \le 2\epsilon.
	\]
	Since $\epsilon>0$ was arbitrary,~\eqref{eq:oplimit} now follows from~\eqref{eq:fstep}.
\end{proof}

\begin{corollary}
	\label{lem:contract}
	There are $T > 3$ and $C > 0$ such that, for all sufficiently large even integers $N$ and all integers $j$ with $L = N - 2j \ge 2$ and $|jh_N^2 - T| \le 1$,
	\begin{align}
		\label{eq:contract}
		\|\mC_{N : j}v\|_1 \le \frac{1}{2}\|v\|_1 + C|\ell_L(v)|, \qquad v \in \ndR^{\Lambda_L}.
	\end{align}
\end{corollary}
\begin{proof}
	By~\eqref{eq:lonegap} there exists $T>3$ such that for all $t \ge T-1$
	\[
		\|\mP_t - \Pi\|_{L^1(]0, \infty[) \to L^1(]0, \infty[)} \le Ce^{-\lambda_2(t - 2)} \le 1/4.
	\]
	Set $f = \cE_L v$. By~\eqref{eq:emb}, $\cI_L f = v$ and $\|f\|_1 = \|v\|_1$. By~\eqref{eq:oplimit} it follows that
	\[
	\|\mC_{N : j}v\|_1 \le \|\mP_{t_N} f\|_1 + o(1)\|v\|_1 \le \|\Pi f\|_1 + (1/4 + o(1))\|v\|_1
	\]
	uniformly for $|t_N - T| \le 1$. On each cell $C_{L, m}$, the values of $\phi$ differ from $\phi(x_{L, m})$ by at most $h_L\|\phi'\|_\infty$. Hence
	\[
	\left|\int_0^\infty \phi(x)f(x)\,\dd x - \ell_L(v)\right| \le h_L\|\phi'\|_\infty\|v\|_1.
	\]
	Since $\|\Pi f\|_1 = I_\phi|\int_0^\infty \phi(x)f(x)\,\dd x|/\|\phi\|_2^2$ and $h_L \to 0$ Inequality~\eqref{eq:contract} follows.
\end{proof}

\section{Profile approximation and the leading constant}
\label{sec:tracking}

Recall from~\eqref{eq:vwdef} that 
\[
	W_N(m) = \frac{d_N(m)}{2^N e^{g_N}}, \qquad V_N^{[M]}(m) = h_N\sum_{i = 0}^M h_N^i f_i(x_{N, m}), \qquad m \in \Lambda_N
\]
with $h_N = N^{-1/3}$ and $x_{N, m} = (m + 1)h_N$. As noted in~\eqref{eq:wtw},
\begin{align*}
	W_N = \widehat{\mT}_N W_{N - 1}.
\end{align*}
For $v,v' \in \ndR^{\Lambda_N}$ we set
\begin{align*}
	\langle v, v' \rangle = \sum_{m \in \Lambda_N} v(m) v'(m).
\end{align*}

\subsection{The value of the leading constant}

We are going to construct weight vectors $\psi_N \in \ndR^{\Lambda_N}$ satisfying~\eqref{eq:pair} below, so that $\langle\psi_N,W_N\rangle=\langle\psi_2,W_2\rangle$ for every $N \ge 2$. This will ensure that $\|W_N - A V_N^{[M]}\|_1 \to 0$ can only hold for $A = \sigma^{-2}$.

Let $u(x) := \Ai(\alpha_1+x)$, so that $\phi(x)=u(\sigma x)$. For $x\ge\alpha_1$ and each integer $j\ge0$, define the Airy moments
\[
    M_j(x):=\frac{1}{j!}\int_0^\infty t^j\Ai(x+t)\,\dd t.
\]
Set $M_{-1}(x)=\Ai(x)$ so that $M_j'=-M_{j-1}$ also holds for $j=0$.  For all integers $m, p \ge 0$ set
\[
	J_{m, p} := \int_0^\infty \frac{x^m}{m!}u(x)M_{p - 1}(\alpha_1 + x)\,\dd x.
\]
Since $M_{-1}(\alpha_1 + x) = u(x)$, we have 
\[
	J_{0,0}=\int_0^\infty u(x)^2\,\dd x = \sigma\|\phi\|_2^2.
\]
For each $m \in \Lambda_N$, set $r = (N + m - 2)/2$ and $p = 3r - m$. Define $\psi_N \in \ndR^{\Lambda_N}$ by
\[
	\psi_N(m) := \frac{3^{r + 2}(r + 1)!}{p + 1}e^{g_N}J_{m, p}, \qquad m \in \Lambda_N.
\]

\begin{lemma}
	\label{lem:pair}
	For all $N \ge 2$ and $v \in \ndR^{\Lambda_N}$ we have
	\begin{align}
		\label{eq:pair}
		\langle\psi_{N + 1}, \widehat{\mT}_{N + 1}v\rangle = \langle\psi_N, v\rangle.
	\end{align}
\end{lemma}
\begin{proof}
	By linearity, it suffices to verify~\eqref{eq:pair} for each standard basis vector $e_m$, $m \in \Lambda_N$. Since $\mT_{N+1}e_m$ is supported on $\{m-1,m+1\}$, we are first going to derive a recurrence for $J_{m,p}$ that relates the corresponding weights to $\psi_N(m)$.

	By the bounds~\eqref{eq:Airy_derivatives_estimates} we have that for each $j \ge 0$ there exist constants $C_j,c_j>0$ with
	\begin{align}
		\label{eq:workingbounds}
		t^j|\Ai^{(k)}(x+t)| \le  C_j e^{-c_j t^{3/2}}, \qquad t \ge 0, \quad x \ge \alpha_1, \quad k=0,1,2.
	\end{align}
	By dominated convergence we may hence differentiate $M_j$ under the integral. Integrating by parts in $t$ yields for $j \ge 1$,
	\begin{align*}
		M_j'(x) = \frac{1}{j!}\int_0^\infty t^j\Ai'(x+t)\,\dd t = - \frac{1}{(j-1)!}\int_0^\infty t^{j-1}\Ai(x+t)\,\dd t = -M_{j-1}(x).
	\end{align*}
	For $j=0$, 
	\[
		M_0'(x) = \int_0^\infty \Ai'(x+t)\,\dd t =  -\Ai(x) = -M_{-1}(x).
	\]
	Using the Airy equation $\Ai''(x+t)=(x+t)\Ai(x+t)$ we obtain for each $j \ge 0$
	\begin{align*}
		M_j''(x) &= \frac{1}{j!}\int_0^\infty t^j\Ai''(x+t)\,\dd t \\
		&= \frac{x}{j!}\int_0^\infty t^j\Ai(x+t)\,\dd t + \frac{1}{j!}\int_0^\infty t^{j+1}\Ai(x+t)\,\dd t \\
		&= xM_j(x) + \frac{(j+1)!}{j!}M_{j+1}(x).
	\end{align*}
	Hence
	\begin{align}
		\label{eq:mdiff}
		M_j'(x) = -M_{j-1}(x), \qquad M_j''(x) = xM_j(x) + (j+1)M_{j+1}(x).
	\end{align}
	Let $F(x) = \frac{x^{m + 1}}{(m + 1)!}M_p(\alpha_1 + x)$. We have $F(0)=u(0)=0$. By~\eqref{eq:workingbounds} it follows that $M_p$ and $u,u',F,F'$ tend to zero at infinity. Integrating twice by parts and applying the Airy equation yield
	\[
		\int_0^\infty uF''\,\dd x = \int_0^\infty u''F\,\dd x = \int_0^\infty (\alpha_1 + x)uF\,\dd x.
	\]
	By~\eqref{eq:mdiff} we have for $m \ge 1$
	\[
		F'' - (\alpha_1 + x)F = \frac{x^{m - 1}}{(m - 1)!}M_p - 2\frac{x^m}{m!}M_{p - 1} + (p + 1)\frac{x^{m + 1}}{(m + 1)!}M_{p + 1},
	\]
	and the same expression for $m=0$ except for the first term which gets omitted. Multiplying by $u$ and integrating yields
	\begin{align}
		\label{eq:jrec}
		2J_{m, p} = J_{m - 1, p + 1} + (p + 1)J_{m + 1, p + 2},
	\end{align}
	with $J_{-1,p+1} := 0$. 
	
	Let $m\in\Lambda_N$ and recall that $r=(N+m-2)/2$ and $p=3r-m$. By~\eqref{eq:d-recurrence-main},
	\[
		\mT_{N+1}e_m = \frac{p+2}{p+1}e_{m-1} + \frac{p+3}{3(r+2)}e_{m+1},
	\]
	where the first term is omitted when $m=0$. Recall that we defined $\widehat{\mT}_{N+1}=\mT_{N+1}/(2e^{g_{N+1}-g_N})$ in \eqref{eq:normalized_operator}. Using $\langle\psi_{N+1},e_k\rangle=\psi_{N+1}(k)$ and the recurrence~\eqref{eq:jrec}, we obtain 
	\begin{align*}
		\langle\psi_{N+1},\widehat{\mT}_{N+1}e_m\rangle &= \frac{e^{g_N-g_{N+1}}}{2} 	  \left(\frac{p+2}{p+1}\psi_{N+1}(m-1)+\frac{p+3}{3(r+2)}\psi_{N+1}(m+1)\right) \\
				&= \frac{3^{r+2}(r+1)!\,e^{g_N}}{2(p+1)} \bigl(J_{m-1,p+1}+(p+1)J_{m+1,p+2}\bigr) \\
				&= \frac{3^{r+2}(r+1)!\,e^{g_N}}{p+1} J_{m,p} = \psi_N(m) =  \langle\psi_{N},e_m\rangle.
	\end{align*}
	This completes the proof.
\end{proof}

\begin{lemma}
	We have as $r \to \infty$
	\begin{align}
		\label{eq:shift}
		3^{r + 1}r! M_{3r}(\alpha_1) = e^{-\alpha_1 (3r)^{1/3}}\bigl(1 + O(r^{-1/3})\bigr).
	\end{align}
\end{lemma}
\begin{proof}
		By~\eqref{eq:mdiff}, we have
	\begin{align}
		\label{eq:mom}
		M_{j - 2}(x) = M''_j(x) = (j + 1)M_{j + 1}(x) + xM_j(x), \qquad j \ge 2.
	\end{align}
	Setting $x = 0$ and $j = 3r-1$ we obtain $M_{3r}(0) = M_{3r-3}(0)/(3r)$ for $r\ge1$. It is known that $M_0(0) = 1/3$, see~\cite[Eq.~(9.10.11)]{zbMATH05765058}. Hence we arrive at 
	\begin{align}
		\label{eq:m3r}
		M_{3r}(0)=1/(3^{r+1}r!).
	\end{align}
	Since the Airy function is positive on $]\alpha_1,\infty[$ we have that $M_{3r}(x)>0$ for all $x \ge \alpha_1$. To estimate $M_{3r}(\alpha_1)$ for $r \ge 1$, note that by~\eqref{eq:mdiff}
	\begin{align}
		\label{eq:logder}
		\log\frac{M_{3r}(\alpha_1)}{M_{3r}(0)} = -\int_{\alpha_1}^0 \frac{M_{3r}'(x)}{M_{3r}(x)}\,\dd x = \int_{\alpha_1}^0 \frac{M_{3r-1}(x)}{M_{3r}(x)}\,\dd x.
	\end{align}
	Let $\alpha_1 \le x \le 0$. In order to estimate the ratio $M_{3r-1}(x)/M_{3r}(x)$ set
	\[
		q_j(x):=(j+1)\frac{M_{j+1}(x)}{M_j(x)} = \frac{\int_0^\infty t^{j+1}\Ai(x+t)\,\dd t}{\int_0^\infty t^j\Ai(x+t)\,\dd t}.
	\]
	This way, for $j=3r-1$ we have $M_{3r-1}(x) / M_{3r}(x) = 3r / q_{3r-1}(x)$. For $j \ge 1$,  applying the Cauchy--Schwarz inequality to the functions $t^{(j-1)/2}$ and $t^{(j+1)/2}$ with respect to the measure $\Ai(x+t)\,\dd t$ yields
	\begin{align*}
		\bigl(j!M_j(x)\bigr)^2 &= \left(\int_0^\infty t^j\Ai(x+t)\,\dd t\right)^2 \\
		&\le \left(\int_0^\infty t^{j-1}\Ai(x+t)\,\dd t\right)\left(\int_0^\infty t^{j+1}\Ai(x+t)\,\dd t\right) \\
		&= (j-1)!\,M_{j-1}(x)\,(j+1)!\,M_{j+1}(x).
	\end{align*}
	We divide by $(j-1)!\,M_{j-1}(x)\,j!\,M_j(x)$ and obtain
	\begin{align}
		\label{eq:mono}
		q_{j-1}(x) = j\frac{M_j(x)}{M_{j-1}(x)} \le (j+1)\frac{M_{j+1}(x)}{M_j(x)} = q_j(x).
	\end{align}
	For $j \ge 2$, dividing~\eqref{eq:mom} by $M_j(x) > 0$ yields $q_j(x) + x = M_{j - 2}(x) / M_j(x)$. Moreover,		$q_{j - 1}(x) q_{j - 2}(x) = j(j - 1) M_j(x) / M_{j - 2}(x)$. Hence
	\begin{align}
		\label{eq:jme}
		(q_j(x) + x) q_{j - 1}(x) q_{j - 2}(x) = j(j - 1).
	\end{align}
	By~\eqref{eq:mono} and~\eqref{eq:jme} for $j$ and $j+2$ we obtain
	\[
		j(j - 1) \le q_j(x)^2(q_j(x) + x) \le (j + 1)(j + 2).
	\]
	By $0 < q_j(x) + x \le q_j(x)$ we have $(q_j(x)+x)^3 \le q_j^2(x)(q_j(x)+x) \le q_j(x)^3$. It follows that
	\[
		(j(j-1))^{1/3} \le q_j(x) \le ((j+1)(j+2))^{1/3} - x.
	\]
	Hence
	\begin{align}
		\label{eq:qjunif}
		q_j(x) = j^{2/3} + O(1), \qquad j \to \infty
	\end{align}
	uniformly for $x \in [\alpha_1,0]$.
	In order to evaluate the last integral in~\eqref{eq:logder}, take $j = 3r - 1$ in~\eqref{eq:qjunif}. Since $(3r - 1)^{2/3} = (3r)^{2/3} + O(r^{-1/3})$ it follows that we have $q_{3r - 1}(x) = (3r)^{2/3} + O(1)$ uniformly for $x \in [\alpha_1, 0]$ as $r \to \infty$. Hence the quotient $M_{3r - 1}(x)/M_{3r}(x)$ in~\eqref{eq:logder} also satisfies  uniformly for $x \in [\alpha_1, 0]$
	\begin{align*}
		\frac{M_{3r - 1}(x)}{M_{3r}(x)} = \frac{3r}{q_{3r - 1}(x)} = \frac{(3r)^{1/3}}{1 + O(r^{-2/3})} = (3r)^{1/3} + O(r^{-1/3}), \qquad r \to \infty.
	\end{align*}
	By~\eqref{eq:logder} it follows that
	\[
		\log\frac{M_{3r}(\alpha_1)}{M_{3r}(0)} = -\alpha_1(3r)^{1/3} + O(r^{-1/3})
	\]
	and hence
	\[
		\frac{M_{3r}(\alpha_1)}{M_{3r}(0)} = e^{-\alpha_1(3r)^{1/3}}\bigl(1 + O(r^{-1/3})\bigr).
	\]
	Using $M_{3r}(0) = 1/(3^{r + 1}r!)$ from~\eqref{eq:m3r} finalises the proof of~\eqref{eq:shift}.
\end{proof}

\begin{lemma}
	\label{le:pair3}
	As $N \to \infty$,
	\begin{align}
		\label{eq:weights}
		\max_{m \in \Lambda_N} |\psi_N(m) - \phi(x_{N, m})| \longrightarrow 0.
	\end{align}
\end{lemma}
\begin{proof}
	Let $N > 2$ and $m \in \Lambda_N$. Set $r = (N + m - 2)/2 \ge 1$ and $p = 3r - m \ge 1$. We express $J_{m,p}/M_{3r}(\alpha_1)$ as an expectation. Using the beta integral we obtain for each integer $k \ge 0$
	\begin{align}
		\label{eq:integral_sec6}
		\int_0^\infty \frac{x^k}{k!}M_{p-1}(\alpha_1+x)\,\dd x &= \int_0^\infty \Ai(\alpha_1+y) \left(\int_0^y \frac{x^k}{k!}\frac{(y-x)^{p-1}}{(p-1)!}\,\dd x\right)\dd y \\
		&= \int_0^\infty \Ai(\alpha_1+y) \frac{y^{k+p}}{(k+p)!}\dd y \nonumber \\
		&= M_{k+p}(\alpha_1). \nonumber
	\end{align}
	Taking $k=m$ in~\eqref{eq:integral_sec6} and using $m+p=3r$ it follows that the function $\frac{x^m M_{p-1}(\alpha_1+x)}{m!\,M_{3r}(\alpha_1)}$, $x>0$ is a probability density. Let $X$ denote a random non-negative real number with this density. This way, $\Ex{u(X)} = J_{m,p} / M_{3r}(\alpha_1)$. Taking $k=m+i$ in~\eqref{eq:integral_sec6} yields
	\begin{align}
		\label{eq:xmom}
		\Ex{X^i} = \frac{(m + i)!}{m!}\frac{M_{3r + i}(\alpha_1)}{M_{3r}(\alpha_1)}, \qquad i \in \ndZ, \quad i \ge -m.
	\end{align}
	Moreover,
	\begin{equation}
		\label{eq:weight-expectation}
		\psi_N(m) = \frac{3(r+1)}{p+1}\,e^{g_N}\,3^{r+1}r!M_{3r}(\alpha_1)\,\Ex{u(X)}.
	\end{equation}
	
	Suppose that $x_{N,m} = (m+1) / N^{1/3} \to x < \infty$ as $N \to \infty$. Then $m = O(N^{1/3})$ and $r/N = (N+m-2)/(2N) \to 1/2$. By~\eqref{eq:qjunif} and~\eqref{eq:xmom} it follows that
	\begin{align*}
		\Ex{X} \sim \frac{m+1}{3r+1} (3r)^{2/3} \to (2/3)^{1/3} x = \sigma x, 
	\end{align*}
	and likewise $\Ex{X^2} \to (\sigma x)^2$. By~\eqref{eq:airybound}, $u'$ is bounded on $[0, \infty[$. Using the mean value theorem and the Cauchy--Schwarz inequality we obtain
	\begin{align}
		\label{eq:exuxbound}
		\bigl|\Ex{u(X)}-\phi(x)\bigr| \le \|u'\|_\infty \Ex{|X - \sigma x|} \le \|u'\|_\infty\bigl(\Ex{(X-\sigma x)^2}\bigr)^{1/2} \to 0.
	\end{align}
	Using $g_N = \alpha_1(3N/2)^{1/3}$ and $2r = N + m - 2$, we obtain
	\[
		g_N - \alpha_1(3r)^{1/3} = \alpha_1(3/2)^{1/3}\bigl(N^{1/3} - (N + m - 2)^{1/3}\bigr).
	\]
	The derivative of $t^{1/3}$ is uniformly bounded by $O(N^{-2/3})$ between $N$ and $N+m-2$. It follows by the mean value theorem that 
	\begin{align}
		\label{eq:gshift}
		|g_N - \alpha_1(3r)^{1/3}| \le (m + 1)O(N^{-2/3}) = x_{N, m}O(N^{-1/3}).
	\end{align}
	Plugging~\eqref{eq:shift} into~\eqref{eq:weight-expectation} gives
	\[
		\psi_N(m) = \frac{3(r + 1)}{p + 1}e^{g_N - \alpha_1(3r)^{1/3}}\bigl(1 + O(r^{-1/3})\bigr)\Ex{u(X)}.
	\]
	Since $m = O(N^{1/3})$ we have $3(r + 1)/(p + 1) \to 1$. By~\eqref{eq:exuxbound} and~\eqref{eq:gshift} it follows that
	\[
		|\psi_N(m) - \phi(x_{N, m})| \to 0
	\]
	as $N \to \infty$. As this holds for any sequence of $m$ for which $x_{N,m}$ converges to a finite limit, it follows that for any fixed $R>0$
	\begin{align}
		\label{eq:sofarsogood}
		\sup_{m \in \Lambda_N, x_{N,m} \le R} |\psi_N(m) - \phi(x_{N, m})| \to 0.
	\end{align}
	
	Suppose now that $x_{N,m} \to \infty$. Take $j = k - 1$ and $x = \alpha_1$ in~\eqref{eq:mom}. Since $\alpha_1 < 0$ and $M_{k - 1}(\alpha_1) > 0$, we obtain
	\[
		M_{k - 3}(\alpha_1) = kM_k(\alpha_1) + \alpha_1 M_{k - 1}(\alpha_1) \le kM_k(\alpha_1), \qquad k \ge 3.
	\]
	Let $i$ be a positive multiple of three with $i \le m$. Repeatedly applying this inequality yields
	\[
		\frac{M_{3r - i}(\alpha_1)}{M_{3r}(\alpha_1)} \le \prod_{j = 0}^{i/3 - 1}(3r - 3j) \le (3r)^{i/3}.
	\]
	By~\eqref{eq:airybound}, there is a constant $C>0$ such that $0 \le u(y) \le Ce^{-y}$ for all $y \ge 0$. Since we have $e^y \ge y^i/i!$ and $i \le m$, we may apply~\eqref{eq:xmom} to $\Ex{X^{-i}}$, yielding
	\begin{align*}
		\Ex{u(X)} \le C\,i!\Ex{X^{-i}} = \frac{C}{\binom{m}{i}}\frac{M_{3r - i}(\alpha_1)}{M_{3r}(\alpha_1)} \le \frac{C(3r)^{i/3}}{\binom{m}{i}} \le C\left(\frac{i(3r)^{1/3}}{m}\right)^i.
	\end{align*}
	The last inequality uses $\binom{m}{i} \ge (m/i)^i$, which follows by multiplying $(m - j)/(i - j) \ge m/i$ for $0 \le j < i$. Now, choose $i$ to be the largest multiple of three satisfying $i \le m/(4N^{1/3})$. Note that $m/N^{1/3} \to \infty$ since $x_{N, m}\to \infty$. Hence $i \to \infty$ as $N \to \infty$. We have $i = x_{N, m}/4 + O(1) \to \infty$. Thus $1 \le i \le m$ for all sufficiently large $N$. Since $m \le N - 2$, we have $m \le r \le N$, and hence $i(3r)^{1/3} \le 2iN^{1/3} \le m/2$. Hence
	\[
		\Ex{u(X)} \le C\left(\frac{i(3r)^{1/3}}{m}\right)^i \le C2^{-i}.
	\]
	The estimate~\eqref{eq:gshift} likewise holds in this case, yielding
	\[
		|g_N - \alpha_1(3r)^{1/3}| = O(x_{N, m}N^{-1/3}) = o(i).
	\]
	Since $m \le r$, we have $p = 3r - m \ge 2r$. Hence
	\[
		\frac{3(r + 1)}{p + 1} \le \frac{3(r + 1)}{2r + 1} \le 2.
	\]
	Since $r \to \infty$, it follows by~\eqref{eq:weight-expectation} and~\eqref{eq:shift} that
	\[
		0 \le \psi_N(m) \le  e^{g_N - \alpha_1(3r)^{1/3}}O(2^{-i}) \to 0.
	\]
	By~\eqref{eq:airybound}, $\phi(x_{N, m}) \to 0$ as well. Together with~\eqref{eq:sofarsogood} this proves~\eqref{eq:weights}.
\end{proof}

\begin{corollary}
	For all $M \ge 2$
	\begin{align}
		\label{eq:profsum}
		\langle\psi_N, V_N^{[M]}\rangle = \frac{\|\phi\|_2^2}{2} + O_M(h_N^M).
	\end{align}
\end{corollary}
\begin{proof}
Note that $W_2(0) = e^{-g_2}/12$ and $\psi_2(0) = 9e^{g_2}J_{0, 0}$. Since $J_{0, 0} = \sigma\|\phi\|_2^2$ and $\sigma^3 = 2/3$, it follows by~\eqref{eq:pair} 
\begin{align}
	\label{eq:exactsum}
	\langle\psi_N, W_N\rangle = \langle\psi_2, W_2\rangle = \frac{3}{4}J_{0, 0} = \frac{\|\phi\|_2^2}{2\sigma^2}, \qquad N \ge 2.
\end{align}
Let $M \ge 2$. By~\eqref{eq:weights},~\eqref{eq:lbound} and~\eqref{eq:lproj} we have
\begin{align}
	\label{eq:lconv}
	\langle\psi_N,V_N^{[M]}\rangle = \langle h_N^{-1} G_N, V_N^{[M]} \rangle + o(1)  =  \ell_N(V_N^{[M]}) +o(1) = \|\phi\|_2^2/2 + o(1).
\end{align}
By~\eqref{eq:pair},~\eqref{eq:resid} and the fact that $\psi_N$ is uniformly bounded by~\eqref{eq:weights} we have
\begin{align}\label{eq:differences_sec6_constant}
	\langle\psi_N,V_N^{[M]}\rangle-\langle\psi_{N-1},V_{N-1}^{[M]}\rangle
	= \langle\psi_N,V_N^{[M]}-\widehat{\mT}_N V_{N-1}^{[M]}\rangle = O_M(h_N^{M+3}).
\end{align}
It follows that there exists a constant $C_M>0$ that only depends on $M$ such that for all $L > N+1$
\begin{align*}
	\left|\langle\psi_L,V_L^{[M]}\rangle-\langle\psi_N,V_N^{[M]}\rangle\right| \le C_M\sum_{n=N+1}^\infty n^{-1-M/3} \le C_M\int_N^\infty t^{-1-M/3}\,\dd t = O_M(h_N^M).
\end{align*}
The bound on the right hand side does not depend on $L$. Letting $L \to \infty$ it follows by~\eqref{eq:lconv} that
\begin{align*}
	\left| \frac{\|\phi\|_2^2}{2} - \langle\psi_N, V_N^{[M]}\rangle\right| =  O_M(h_N^M).
\end{align*}
This concludes the proof.
\end{proof}

Since $\psi_N$ is uniformly bounded (by~\eqref{eq:weights}), it follows by~\eqref{eq:profsum} and~\eqref{eq:exactsum} that any constant $A$ with $\|W_N-AV_N^{[M]}\|_1\to0$ must  satisfy
\[
	A= \lim_{N\to\infty}\frac{\langle\psi_N,W_N\rangle}{\langle\psi_N,V_N^{[M]}\rangle} = \frac{\|\phi\|_2^2/(2\sigma^2)}{\|\phi\|_2^2/2} = \frac{1}{\sigma^2}.
\]
Thus $\sigma^{-2}$ is the only possible leading coefficient.

\subsection{Approximation at arbitrary order}

For each fixed $M\ge2$, equations~\eqref{eq:exactsum} and~\eqref{eq:profsum} show that the weighted sum of the error $W_N-\sigma^{-2}V_N^{[M]}$ is $O_M(h_N^M)$. We use the contraction in Corollary~\ref{lem:contract} to bound its $\ell^1$ norm. Applying this bound at order $M+3$ then gives the pointwise estimate~\eqref{eq:point}.

\begin{proposition}
	\label{prop:track}
	For every fixed $M \ge 2$, as $N \to \infty$ through all integers,
	\begin{align}
		\label{eq:track}
		\|W_N - \sigma^{-2}V_N^{[M]}\|_1 = O_M(h_N^M).
	\end{align}
	There exists $C_M>0$ such that for all sufficiently large $N$,
	\begin{align}
		\label{eq:point}
		|W_N(m) - \sigma^{-2}V_N^{[M]}(m)| \le C_M(m + 1)h_N^{M + 3}, \qquad m \in \Lambda_N.
	\end{align}
\end{proposition}
\begin{proof}
	Let $M \ge 2$ and set $E_N := W_N - \sigma^{-2}V_N^{[M]}$. By~\eqref{eq:exactsum} and~\eqref{eq:profsum} we have
	\begin{align}
		\label{eq:byme}
		|\langle\psi_N, E_N\rangle| = O_M(h_N^M).
	\end{align}
	Note that
	\begin{align*}
		\left|\ell_N(E_N)-\langle\psi_N,E_N\rangle\right| &= |\sum_{m\in\Lambda_N}\bigl(\phi(x_{N,m})-\psi_N(m)\bigr)E_N(m)| \\ 
		& \le \max_{m\in\Lambda_N}\left|\phi(x_{N,m})-\psi_N(m)\right|\,\|E_N\|_1.
	\end{align*}
	The maximum tends to zero by~\eqref{eq:weights}. By~\eqref{eq:byme} it follows that
	\begin{align}
		\label{eq:lnenbound}
		|\ell_N(E_N)| \le o(1)\|E_N\|_1 +  O_M(h_N^M).
	\end{align}
	Suppose that $N$ is even. Let $T$ be as in Corollary~\ref{lem:contract} and set $j=\lfloor T h_N^{-2}\rfloor$ and $L=N-2j$. Recall from~\eqref{eq:normalized_operator} that $\mC_k=\widehat{\mT}_k\widehat{\mT}_{k-1}$ advances the normalised recurrence from row $k-2$ to row $k$. With $\mC_{N:j}=\mC_N\mC_{N-2}\cdots\mC_{L+2}$ as in~\eqref{eq:two-step-product}, we write
	\[
		E_N=\mC_{N:j}E_L+\bigl(E_N-\mC_{N:j}E_L\bigr)
	\]
	and bound the two terms separately.	By definition of $j$ we have $0\le T-jh_N^2<h_N^2$. Since $j=O(N^{2/3})$ and $L+2j = N$, we have $L\to\infty$ and $h_L/h_N=1+O(h_N)$. By~\eqref{eq:contract} and~\eqref{eq:lnenbound} it follows that for some constant $C>0$
	\begin{align}
		\label{eq:estep1}
		\|\mC_{N:j}E_L\|_1\le \tfrac12\|E_L\|_1+C|\ell_L(E_L)|\le \bigl(\tfrac12+o(1)\bigr)\|E_L\|_1 + O_M(h_L^M).
	\end{align}
	For each even $k$ with $L<k\le N$, using $W_k=\mC_k W_{k-2}$ it follows that
	\[
		E_k-\mC_k E_{k-2}=\sigma^{-2}\bigl(\mC_k V_{k-2}^{[M]}-V_k^{[M]}\bigr).
	\]
	By~\eqref{eq:resid} and $L \sim N$ we have
	\[
		\| \mC_k V_{k-2}^{[M]}-V_k^{[M]} \|_1 \le O_M(h_k^{M+3}) = O_M(h_N^{M+3}).
	\]
	Using Lemma~\ref{lem:cstable} it follows that
	\begin{align*}
		\|E_N - \mC_{N : j}E_L\|_1 &\le \sum_{r=1}^j \|\mC_{N:j-r}(E_{L+2r} - \mC_{L+2r}E_{L+2r-2})\|_1 \\
		&= O_M(j h_N^{M + 3}) = O_M(h_N^{M + 1}).
	\end{align*}
	Using~\eqref{eq:estep1} and $L\sim N$ it follows that
	\begin{align*}
		\|E_N\|_1 \le \bigl(\tfrac12+o(1)\bigr)\|E_L\|_1 + O_M(h_N^{M}).
	\end{align*}
	In particular, for some constants $C_M>0$ and $N_0>0$ we have for all even $N \ge N_0$
	\[
		\|E_N\|_1 h_N^{-M} \le (2/3) \|E_L\|_1 h_L^{-M} + C_M.
	\]
	Take $K \ge 3C_M$ large enough so that $\|E_N\|_1 h_N^{-M} \le K$ for all $N \le N_0$. By induction it follows that $\|E_N\|_1 h_N^{-M} \le K$ also holds for all even integers $N \ge N_0$.

	For odd $N$, it follows by~\eqref{eq:onebd} and~\eqref{eq:resid} that for some constant $C>0$
	\begin{align*}
		\|E_N\|_1 &= \left\|\widehat{\mT}_N E_{N-1} + \sigma^{-2}\bigl(\widehat{\mT}_N V_{N-1}^{[M]} - V_N^{[M]}\bigr)\right\|_1 \\
		&\le \|\widehat{\mT}_N E_{N-1}\|_1 + \sigma^{-2}\left\|\widehat{\mT}_N V_{N-1}^{[M]} - V_N^{[M]}\right\|_1 \\
		&\le C\|E_{N-1}\|_1 + O_M(h_N^{M+3}) \le O_M(h_N^M).
	\end{align*}
	This completes the proof of~\eqref{eq:track}.
	
	Using~\eqref{eq:track} at order $M+3$ we obtain for every $m\in\Lambda_N$,
	\[
		|W_N(m)-\sigma^{-2}V_N^{[M+3]}(m)| \le \|W_N-\sigma^{-2}V_N^{[M+3]}\|_1 = O_M(h_N^{M+3}).
	\]
	Since $f_i(0)=0$, we have $|f_i(x_{N,m})|\le\|f_i'\|_\infty x_{N,m}=\|f_i'\|_\infty(m+1)h_N$. Hence the three omitted terms satisfy 
	\[
		|V_N^{[M+3]}(m)-V_N^{[M]}(m)| \le O_M((m+1)h_N)\sum_{i=M+1}^{M+3}h_N^{i+1} = O_M\bigl((m+1)h_N^{M+3}\bigr).
	\]
	Combining the two preceding bounds proves~\eqref{eq:point}.
\end{proof}

\subsection{Expansion near the left endpoint}
	To estimate $d_{N-j}(j)/d_N(0)$ in Section~\ref{sec:enumeration}, we need a uniform expansion of $d_N(m)$ for $m\le C\log N$. In this range the lattice points approach the left endpoint $x=0$ uniformly, since $0<x_{N,m}\le(C\log N+1)h_N\to0$. 

	Recall that $V_N^{[M]}(m) = h_N\sum_{j=0}^M h_N^j f_j(x_{N,m})$. Writing $\ell=m+1$, we define coefficient polynomials $B_k$ for $k\ge0$ and their generating series by
	\begin{align}
		\label{eq:boundary-polynomials}
		B_k(\ell) := \frac{1}{\phi'(0)} \sum_{j = 0}^k \frac{f_j^{(k + 1 - j)}(0)}{(k + 1 - j)!} \ell^{k - j}, \quad \text{ and } \quad \cB(h, \ell) := \sum_{k \ge 0} B_k(\ell)h^k.
	\end{align}
	After formal Taylor expansion in the second variable, this is equivalent to
	\[
		\cB(h, \ell) = \frac{\cF(h, \ell h)}{\phi'(0)\ell h}.
	\]
	Every $f_j$ vanishes at zero, so the numerator is divisible by $\ell h$. In particular, $B_0 = 1$ and $\deg B_k \le k$.

	\begin{corollary}
		\label{cor:boundary}
		Let $C>0$ and let $K \ge 2$ be an integer. Set $\ell = m + 1$. Then, uniformly for all $m \in \Lambda_N$ satisfying $m \le C\log N$,
		\begin{align}
			\label{eq:boundary}
			d_N(m) = \frac{\phi'(0)}{\sigma^2}\,2^N e^{g_N} \ell h_N^2  \left(\sum_{k = 0}^K B_k(\ell)h_N^k + O_{K, C} \bigl(\ell^{K + 1} h_N^{K + 1}\bigr)\right).
		\end{align}
	\end{corollary}
	\begin{proof}
		Set $h = h_N$. By~\eqref{eq:point} for $M = K$  we have uniformly for $m \in \Lambda_N$
		\[
			W_N(m) = \frac{h}{\sigma^2}\sum_{j = 0}^K h^j f_j(\ell h) + O_K(\ell h^{K + 3}).
		\]
		Since $\phi'(0)>0$ by Lemma~\ref{lem:airy-profile-derivatives}, multiplying by $\sigma^2/(\phi'(0)\ell h^2)$ yields
		\begin{align}
			\label{eq:boundary-normalised}
			\frac{\sigma^2 W_N(m)}{\phi'(0)\ell h^2} = \frac{1}{\phi'(0)\ell h} \sum_{j = 0}^K h^j f_j(\ell h) + O_K(h^{K + 1}).
		\end{align}
		Recall that by Proposition~\ref{prop:formal-profile-main} we have $f_0=\phi$ and $f_j(0)=0$ for all $j$. By~\eqref{eq:devfibound} we have for some constant $C_K>0$
		\[
			|f_j^{(K+2-j)}(y)|\le C_K, \qquad  0 \le j \le K, \qquad  0 \le y \le 1.
		\]
		Note that $0 < \ell h \le (C\log N+1) h \le 1$ for all sufficiently large $N$ and every $m\in\Lambda_N$ with $m\le C\log N$. It follows by Taylor's theorem that uniformly for $m$ and $j$ in these ranges,
		\begin{equation}\label{eq:boundary-taylor}
			f_j(\ell h) = \sum_{r = 1}^{K + 1 - j} \frac{f_j^{(r)}(0)}{r!}(\ell h)^r + O_K \bigl((\ell h)^{K + 2 - j}\bigr), \qquad 0 \le j \le K.
		\end{equation}
		After substituting~\eqref{eq:boundary-taylor} into~\eqref{eq:boundary-normalised}, the term involving $f_j^{(r)}(0)$ contributes a multiple of $\ell^{r-1}h^{j+r-1}$. Collecting the terms with $j+r-1=k$ yields $B_k(\ell)$ as the coefficient of $h^k$.
		The Taylor remainder for $f_j$ in~\eqref{eq:boundary-normalised} is bounded by a constant depending only on $K$ times
		\[
			\frac{h^j(\ell h)^{K + 2 - j}}{\ell h} = \ell^{K + 1 - j} h^{K + 1} \le \ell^{K + 1} h^{K + 1}.
		\]
		Summing over $j$ yields a total Taylor remainder of order $O_K(\ell^{K+1}h^{K+1})$. Since $\ell\ge1$, this also bounds the $O_K(h^{K+1})$ error in~\eqref{eq:boundary-normalised}. Since $d_N(m)=2^N e^{g_N}W_N(m)$ we obtain~\eqref{eq:boundary} uniformly for $m\in\Lambda_N$ with $m\le C\log N$.
	\end{proof}

	We compute the derivatives at zero needed for $B_1$, $B_2$ and $B_3$. Evaluating~\eqref{eq:airy-ode-main} and its first two derivatives at zero gives
	\[
		\phi''(0) = 0, \qquad \phi'''(0) = a\phi'(0), \qquad \phi^{(4)}(0) = \frac{4}{3} \phi'(0).
	\]
	Corollary~\ref{cor:profiles} determines $f_1$, $f_2$ and $f_3$. We have
	\begin{align*}
		&f_1'(0) = \frac{a^2}{4}\,\phi'(0), \qquad f_1''(0) = 0, \qquad f_1'''(0) = \left(\frac{a^3}{4} - 2\right)\phi'(0), \\
		&f_2'(0) = \left(\frac{a^4}{32} - \frac{7a}{6}\right)\phi'(0), \qquad f_2''(0) = -\frac{13}{9}\,\phi'(0), \\
		&f_3'(0) = \left(\frac{a^6}{384} - \frac{7a^3}{24} + \frac{7}{9}\right)\phi'(0).
	\end{align*}
	Substitution into the definition of $B_k$ yields
	\begin{align}
		\label{eq:bfirst}
		B_1(\ell) &= \frac{a^2}{4} = \frac{\sigma^4\alpha_1^2}{4}, \qquad B_2(\ell) = \frac{a^4}{32} + \frac{a}{6}(\ell^2 - 7), \\
		B_3(\ell) &= \frac{a^6}{384} + \frac{a^3}{24}(\ell^2 - 7) + \frac{\ell^3}{18} - \frac{\ell^2}{3} - \frac{13\ell}{18} + \frac{7}{9}. \notag
	\end{align}
	We use these three polynomials in Section~\ref{sec:enumeration} to compute the first three correction terms for $TC_n$.

\section{Asymptotic enumeration of tree-child networks}
\label{sec:enumeration}

We finalise the proof of our main theorem. Recall from Proposition~\ref{prop:reticulation-sum} that $TC_n=\sum_{k=0}^{n-1}TC_{n,k}$. Write $k=n-1-j$, so that $j=0$ corresponds to the maximally reticulated class. By~\eqref{eq:all-reticulation-classes-main}, the count $TC_{n,n-1-j}$ is given in terms of $d_{2n-j}(j)$. For $0\le j\le\log n$, formula~\eqref{eq:boundary} gives an expansion of $d_{2n-j}(j)$ with an error bound uniform in $j$. We will use the bound~\eqref{eq:reticulation-factorial-bound-main} to justify that this range suffices to obtain an asymptotic expansion.

\subsection{Summation over reticulation classes}

Fuchs, Yu and Zhang~\cite[Prop.1]{zbMATH07307289} showed that $25/16 \le TC_n/TC_{n,n-1} \le \sqrt{e}$ for all $n \ge 3$, and Chang, Fuchs, Liu, Wallner and Yu~\cite[Cor.~1.11(i)]{zbMATH07844845} proved that this ratio tends to $\sqrt{e}$ as $n \to \infty$. In parallel to this work, Pons Viver~\cite[Thm.~4.1, Eq.~(4.2)]{viver2026countingtreechildreticulationvisible} independently obtained the expansion of this ratio through order $n^{-1}$. We determine the expansion to arbitrary order.

Let us generalise the expressions in~\eqref{eq:rho_eta}. For $j \ge 0$ set
\[
	\rho_j(h):=(1-jh^3)^{-1/3}, \qquad \eta_j(h):=\frac{3a}{2h}\bigl((1-jh^3)^{1/3}-1\bigr).
\]
Define the formal power series
\begin{align}
	\label{eq:rseries}
	\cR(h,j) := \frac{3-4h^3}{3-(2j+4)h^3}\,
	\rho_j(h)^2 e^{\eta_j(h)}
	\frac{\cB(h\rho_j(h),j+1)}{\cB(h,1)}
\end{align}
and set
\begin{align}
	\label{eq:pseries}
	\cP(h) := \frac{1}{\sqrt{e}}\sum_{j\ge0}\frac{\cR(h,j)}{2^j j!}.
\end{align}

\begin{proposition}
	\label{prop:poisson}
	For each integer $K \ge 0$,
	\begin{align}
		\label{eq:poisson}
		\frac{TC_n}{TC_{n,n-1}}
		 = \sqrt{e}\sum_{k = 0}^K \bigl([h^k]\cP(h)\bigr)(2n)^{-k/3} + O_K(n^{-(K + 1)/3}). 
	\end{align}
\end{proposition}
\begin{proof}
	It suffices to verify this for $K \ge 2$.  Let $0 \le j \le \log n$ and set $N=2n$. Note that
	\begin{align}
		\label{eq:hcode}
		h_{N-j}/h_N=(1-jh_N^3)^{-1/3}=\rho_j(h_N).
	\end{align}
	By~\eqref{eq:gneqdef},
	\begin{align}
		\label{eq:gcode}
		g_{N-j}-g_N =\frac{3a}{2h_N}\left(\frac{h_N}{h_{N-j}}-1\right) =\frac{3a}{2h_N}\bigl((1-jh_N^3)^{1/3}-1\bigr) =\eta_j(h_N).
	\end{align}
	Note that $p=(1-jh^3)^{1/3}$ satisfies
	\[
		(p-1)(1+p+p^2)=p^3-1=-jh^3, \qquad p-1=-\frac{jh^3}{1+p+p^2}.
	\]
	Plugging this into $\eta_j(h)=3a(p-1)/(2h)$ gives
	\begin{align}\label{eq:eta-factorised}
		\eta_j(h) =-\frac{3ajh^2}{2\bigl(1+(1-jh^3)^{1/3}+(1-jh^3)^{2/3}\bigr)}.
	\end{align}
	The denominator is analytic in a neighbourhood of $h=0$ and tends to $6$ at that point. Hence $\eta_j$ extends analytically to $h=0$ with $\eta_j(0)=0$.

	Let $\cB^{[K]}(h,\ell) = \sum_{k=0}^K B_k(\ell)h^k$. For $0 \le j \le \log n$ we apply~\eqref{eq:boundary} at $(N-j,j)$ and $(N,0)$, yielding
	\begin{align}
		\label{eq:destimate}
		\frac{d_{N-j}(j)}{d_N(0)} = 2^{-j}(j+1)\rho_j(h_N)^2 e^{\eta_j(h_N)} \frac{\cB^{[K]}(h_{N-j},j+1)+O_K((j+1)^{K+1}h_N^{K+1})}
		{\cB^{[K]}(h_N,1)+O_K(h_N^{K+1})}
	\end{align}
	because the ratio of the factors preceding the two sums in~\eqref{eq:boundary} simplifies by~\eqref{eq:hcode} and~\eqref{eq:gcode} to
	\[
		\frac{2^{N-j}e^{g_{N-j}}(j+1)h_{N-j}^2}{2^Ne^{g_N}h_N^2} = \frac{j+1}{2^j}\,\rho_j(h_N)^2 e^{\eta_j(h_N)}.
	\]
	It remains to simplify the quotient in~\eqref{eq:destimate}. Note that $\cB^{[K]}(h_N,1) \to 1$ and, since $B_k$ has degree at most $k$, $\cB^{[K]}(h_{N-j},j+1) \to 1$ uniformly for $j \le \log n$. Hence the quotient simplifies to
	\[
		\frac{\cB^{[K]}(h_{N-j},j+1)}
		{\cB^{[K]}(h_N,1)}(1 + O_K((j+1)^{K+1}h_N^{K+1})).
	\]
	Note that $h_{N-j}=h_N\rho_j(h_N)$. By~\eqref{eq:all-reticulation-classes-main}
	\begin{align*}
		\frac{TC_{n,n-1-j}}{TC_{n,n-1}} = \frac{3n-2}{(j+1)!(3n-j-2)}\,\frac{d_{N-j}(j)}{d_N(0)}.
	\end{align*}
	We may write
	\[
		(3n-2)/(3n-j-2) = (3-4h_N^3)/(3-(2j+4)h_N^3).
	\]
	Let $\cR_K$ be given by~\eqref{eq:rseries} with $\cB^{[K]}$ in place of $\cB$. Hence
	\begin{align}
		\label{eq:rbound}
		2^j j!\,\frac{TC_{n, n - 1 - j}}{TC_{n, n - 1}} = \cR_K(h_N, j) + O_K\bigl((j + 1)^{K + 1}h_N^{K + 1}\bigr).
	\end{align}
	For any fixed $j$, the term of index $k$ in $\cB(h\rho_j(h), j + 1)$ is given by
	\[
		B_k(j + 1)\bigl(h\rho_j(h)\bigr)^k = h^k B_k(j + 1)\rho_j(h)^k.
	\]
	Since $\rho_j$ is analytic at zero, every term with $k > K$ is divisible by $h^{K + 1}$. Moreover, $\cB(0, 1) = 1$. Hence 
	\begin{align}
		\label{eq:rkhaji}
		[h^k]\cR_K(h, j) = [h^k]\cR(h, j), \qquad 0 \le k \le K.
	\end{align}
	
	We next bound the remainder $ \cR_K(h_N, j) - \sum_{k=0}^{K} h_N^k [h^k] \cR_K(h,j)$ uniformly for all $j \le \log n$. Set $x = jh$. Since $B_k(j + 1)$ is a polynomial in $j$ of degree at most $k$, each term of $h^k B_k(j + 1)$ is a constant multiple of
	\[
		j^r h^k = x^r h^{k - r}, \qquad 0 \le r \le k.
	\]
	Hence $h^k B_k(j + 1)$ is a polynomial in $h$ and $x$. The term of index $k$ in $\cB^{[K]}(h\rho_j(h), j + 1)$ is given by this polynomial multiplied by $(1 - xh^2)^{-k/3}$. Using similar substitutions in the remaining factors in~\eqref{eq:rseries} and~\eqref{eq:eta-factorised}, it follows that there is a function $F_K(h,x)$ that is analytic at $(0,0)$ such that $\cR_K(h, j) = F_K(h,hj)$.

	The Taylor expansion of $F_K(h,x)$ up to terms with total degree at most $K$ has a remainder $O_K\bigl((|h| + |x|)^{K + 1}\bigr)$. On setting $x = jh$, each monomial $h^{k - r}x^r$ of total degree $k\le K$ becomes $j^r h^k$. Thus the terms of total degree $k$ give exactly the coefficient of $h^k$ in $\cR_K(h, j)$. Hence $[h^k]\cR_K(h, j)$ is a polynomial in $j$ of degree at most $k$ for $0 \le k \le K$, and
	\[
		\left|\cR_K(h_N, j) - \sum_{k = 0}^K \bigl([h^k]\cR_K(h, j)\bigr)h_N^k\right| \le O_K\Bigl((j + 1)^{K + 1}h_N^{K + 1}\Bigr).
	\]
	Substituting in~\eqref{eq:rbound} and using~\eqref{eq:rkhaji} we obtain uniformly for $j \le \log n$
	\begin{align*}
		2^j j!\,\frac{TC_{n, n - 1 - j}}{TC_{n, n - 1}} = \sum_{k = 0}^K \bigl([h^k]\cR(h, j)\bigr)h_N^k + O_K\bigl((j + 1)^{K + 1}h_N^{K + 1}\bigr).
	\end{align*}
	We have $\sum_{j \ge 0} (j+1)^{K+1} / (2^j j!) < \infty$, hence
	\begin{align}
		\label{eq:retratio}
		\sum_{0 \le j \le \log n} \frac{TC_{n, n - 1 - j}}{TC_{n, n - 1}} = \sum_{k = 0}^K h_N^k \sum_{0 \le j \le \log n} \frac{1}{2^j j!}\bigl([h^k]\cR(h, j)\bigr) + O_K\bigl(h_N^{K + 1}\bigr).
	\end{align}
	Moreover, 
	\[
		\sum_{j > \log n} \frac{(j + 1)^K}{2^j j!} \le n^{-(K + 1)/3} \sum_{j \ge 0} \frac{(j + 1)^K e^{(K + 1)j/3}}{2^j j!} = O_K(h_N^{K + 1}),
	\]
	since $n<e^j$ in that range. Since $[h^k]\cR(h,j)$ is a polynomial in $j$ of degree at most $k$ we have $[h^k]\cR(h,j) = O_K( (1+j)^K )$ uniformly for $k \le K$. By Proposition~\ref{lem:reticulation-factorial-bound-main} we additionally have $	{TC_{n, n - 1 - j}}/{TC_{n, n - 1}} \le {1}/{2^j j!}$. Extending the sums in~\eqref{eq:retratio} and using Proposition~\ref{prop:reticulation-sum}, we obtain
	\begin{align*}
		\frac{TC_{n}}{TC_{n, n - 1}} &= \sum_{k = 0}^K h_N^k \sum_{j \ge 0} \frac{1}{2^j j!}\bigl([h^k]\cR(h, j)\bigr) + O_K\bigl(h_N^{K + 1}\bigr).
	\end{align*}
	This completes the proof.
\end{proof}

To compute the first corrections in~\eqref{eq:poisson}, we expand the factors in~\eqref{eq:rseries} until degree $3$ in $h$. For fixed $j$,
\begin{align*}
	\frac{3 - 4h^3}{3 - (2j + 4)h^3} &= 1 + \frac{2j}{3} h^3 + O(h^6), \\
	\rho_j(h)^2 &= 1 + \frac{2j}{3} h^3 + O(h^6), \qquad e^{\eta_j(h)} = 1 - \frac{aj}{2} h^2 + O(h^4).
\end{align*}
Since $h\rho_j(h)=h+O(h^4)$, we may replace $h\rho_j(h)$ by $h$ through degree three. The coefficient of $h$ in the quotient of boundary series is $B_1(j+1)-B_1(1)=0$ because $B_1$ is constant. Equation~\eqref{eq:bfirst} gives
\[
[h^2]\frac{\cB(h\rho_j(h), j + 1)}{\cB(h, 1)} = B_2(j + 1) - B_2(1) = \frac{a}{6} j(j + 2).
\]
To find the third coefficient of this same formal power series, multiply the quotient by $\cB(h,1)$ and compare terms of degree three. The quadratic coefficient just computed is then multiplied by $B_1(1)=a^2/4$, giving
\begin{align*}
	[h^3]\frac{\cB(h\rho_j(h), j + 1)}{\cB(h, 1)} &= B_3(j + 1) - B_3(1) - \frac{a^2}{4} \bigl(B_2(j + 1) - B_2(1)\bigr) \\
	&= \frac{j^3 - 3j^2 - 22j}{18}.
\end{align*}
Multiplying by the first three factors of~\eqref{eq:rseries} yields
\begin{align*}
	\cR(h, j) &= 1 + \left(\frac{a}{6} j(j + 2) - \frac{aj}{2}\right)h^2 + \left(\frac{j^3 - 3j^2 - 22j}{18} + \frac{4j}{3}\right)h^3 + O(h^4) \\
	&= 1 + \frac{a}{6} j(j - 1)h^2 + \frac{1}{18} j(j - 1)(j - 2)h^3 + O(h^4).
\end{align*}
To sum these coefficients in~\eqref{eq:pseries}, write the falling factorial $(j)_r=j(j-1)\cdots(j-r+1)$, with $(j)_0=1$. For every integer $r\ge0$,
\begin{equation}\label{eq:factorial-moments}
	e^{-1/2}\sum_{j\ge0}\frac{(j)_r}{2^j j!}
	=2^{-r}e^{-1/2}\sum_{j\ge r}\frac{1}{2^{j-r}(j-r)!}=2^{-r}.
\end{equation}
Using this identity with $r=2$ and $r=3$ in~\eqref{eq:pseries} gives
\begin{equation}
	\label{eq:poisson-first}
	\cP(h)=1+\frac{a}{24}h^2+\frac{1}{144}h^3+O(h^4).
\end{equation}

In particular, the first correction to $\sqrt e$ in the expansion of $TC_n/TC_{n,n-1}$ is of order $n^{-2/3}$.

\subsection{Enumerative expansion}

To recover $TC_n$ from~\eqref{eq:poisson}, we first determine an asymptotic expansion of the factor $3^n(n!)^2/(3n-2)$ in~\eqref{eq:TC-d-exact-main}. Let $\mathfrak{B}_{2r}$ denote the Bernoulli numbers, with $\mathfrak{B}_2=1/6$. For each fixed integer $J \ge1$ we have by Stirling's asymptotic expansion~\cite[Eq.~(5.11.1) and Sec.~5.11(ii)]{zbMATH05765058}
\begin{align*}
	(n!)^2 = 2\pi n\left(\frac{n}{e}\right)^{2n}  \exp\left(\sum_{r = 1}^J \frac{2\mathfrak{B}_{2r}}{2r(2r - 1)} n^{-(2r - 1)} + O_J(n^{-(2J + 1)})\right).
\end{align*}
Setting $h=(2n)^{-1/3}$ gives $n^{-1}=2h^3$ and $(3n-2)/(3n)=1-4h^3/3$. Substituting in Stirling's formula leads to the formal series
\begin{equation}\label{eq:stirling-series}
\cS(h) := \left(1 - \frac{4}{3} h^3\right)^{-1} \exp\left(\sum_{r \ge 1} \frac{2^{2r} \mathfrak{B}_{2r}}{2r(2r - 1)} h^{6r - 3}\right).
\end{equation}
For each fixed integer $K\ge0$, choose $J\ge1$ with $6J+3\ge K+1$. Since $n^{-(2J+1)}=(2h^3)^{2J+1}$, the remainder in the exponent contributes a factor $1+O_K(h^{K+1})$. The first omitted term in the exponent has degree $6J+3$, so truncation preserves the coefficients of the asymptotic expansion $\cS$ through degree $K$. Hence
\begin{equation}
	\label{eq:stirling-prefactor}
	\frac{3^n(n!)^2}{3n - 2} = \frac{2\pi}{3} \left(\frac{3}{e^2}\right)^n n^{2n} \left(\sum_{k = 0}^K \bigl([z^k]\cS(z)\bigr)h^k + O_K(h^{K + 1})\right).
\end{equation}
The terms of degree three in the two factors yield
\begin{align}
	\label{eq:stirling-first}
	\cS(h) &= \left(1 + \frac{4}{3} h^3 + O(h^6)\right)\left(1 + \frac{1}{3} h^3 + O(h^6)\right) = 1 + \frac{5}{3} h^3 + O(h^6).
\end{align}

\begin{proof}[Proof of Theorem~\ref{thm:main}]
	Let $K \ge 3$. Equation \eqref{eq:TC-d-exact-main} gives that
	\[
		TC_{n, n - 1} = \frac{3^n(n!)^2}{3n - 2}\,d_{2n}(0).
	\]
	By~\eqref{eq:stirling-prefactor} and~\eqref{eq:boundary} at $(N, m) = (2n, 0)$ we obtain that $TC_{n, n - 1}$ is given by
	\begin{align*}
		 \frac{2\pi\phi'(0)}{3\sigma^2}\,e^{g_{2n}}h_{2n}^2 \Bigl(\frac{12}{e^2}\Bigr)^n n^{2n}  \left(\sum_{k = 0}^K h_{2n}^k [h^k]\bigl(\cB(h, 1)\cS(h)\bigr) + O_K(h_{2n}^{K + 1})\right).
	\end{align*}
	Using $\phi'(0) = \sigma\Ai'(\alpha_1)$ from~\eqref{eq:phi-main} we have
	\begin{align*}
		\kappa := \frac{2\pi\sqrt{e}\,\phi'(0)}{3 \cdot 2^{2/3}\sigma^2} = \frac{\sqrt{e}\,\pi\Ai'(\alpha_1)}{3^{2/3}}.
	\end{align*}
	It follows by~\eqref{eq:poisson} that
	\[
			TC_n = \kappa n^{-2/3} e^{\alpha_1(3n)^{1/3}} \left(\frac{12}{e^2}\right)^n n^{2n} \Bigl(1 + \sum_{k = 1}^K e_k n^{-k/3} + O_K(n^{-(K + 1)/3})\Bigr)
	\]
	with 
	\begin{align}
		\label{eq:coeffs}
		e_k := 2^{-k/3}[h^k]\bigl(\cB(h, 1)\cP(h)\cS(h)\bigr), \qquad k \ge 1.
	\end{align}
	
	To compute $e_1,e_2,e_3$, we set $\ell=1$ in~\eqref{eq:bfirst}, which gives
	\begin{align*}
		\cB(h, 1) = 1 + \frac{a^2}{4} h + \left(\frac{a^4}{32} - a\right)h^2 + \left(\frac{a^6}{384} - \frac{a^3}{4} - \frac{2}{9}\right)h^3 + O(h^4).
	\end{align*}
	Equations~\eqref{eq:poisson-first} and~\eqref{eq:stirling-first} give
	\begin{align*}
		\cP(h)\cS(h) &= \left(1 + \frac{a}{24} h^2 + \frac{1}{144} h^3 + O(h^4)\right)\left(1 + \frac{5}{3} h^3 + O(h^6)\right) \\
		&= 1 + \frac{a}{24} h^2 + \frac{241}{144} h^3 + O(h^4).
	\end{align*}
	In the product $\cB(h,1)\cP(h)\cS(h)$, the coefficient of $h^2$ is
	\[
	\left(\frac{a^4}{32} - a\right) + \frac{a}{24} = \frac{a^4}{32} - \frac{23a}{24}.
	\]
	At degree three, it is
	\[
	\left(\frac{a^6}{384} - \frac{a^3}{4} - \frac{2}{9}\right) + \frac{a^2}{4} \frac{a}{24} + \frac{241}{144} = \frac{a^6}{384} - \frac{23a^3}{96} + \frac{209}{144}.
	\]
	Substituting $a=\sigma^2\alpha_1=(2/3)^{2/3}\alpha_1$ from~\eqref{eq:airy-ode-main} into~\eqref{eq:coeffs} gives
	\begin{align*}
		e_1 &= 2^{-1/3} \frac{a^2}{4} = \frac{\alpha_1^2}{2\,3^{4/3}}, \\
		e_2 &= 2^{-2/3} \left(\frac{a^4}{32} - \frac{23a}{24}\right) = \frac{\alpha_1^4}{8\,3^{8/3}} - \frac{23\alpha_1}{24\,3^{2/3}}, \\
		e_3 &= \frac{1}{2} \left(\frac{a^6}{384} - \frac{23a^3}{96} + \frac{209}{144}\right) = \frac{\alpha_1^6}{3888} - \frac{23\alpha_1^3}{432} + \frac{209}{288}.
	\end{align*}
	Truncating at degree one or two gives the corresponding formulas for $K=1,2$.
\end{proof}
\begin{remark}
	\label{rem:higher-coefficients}
	To compute the coefficient $e_k$ in Theorem~\ref{thm:main} for a fixed $k\ge4$, keep $a$ as an indeterminate and proceed as follows.
	\begin{enumerate}
		\item Starting with $f_0=\phi$ and $f_1,f_2,f_3$ from Corollary~\ref{cor:profiles}, use~\eqref{eq:solm}, \eqref{eq:profpq} and~\eqref{eq:profpq2} to compute $f_4,\ldots,f_k$. Each $P_i(0)$ is fixed by $Q_{i+1}(0)=0$, so one last step at $i=k+1$ fixes $P_k(0)$. Substituting the derivatives at zero into~\eqref{eq:boundary-polynomials} gives $B_0,\ldots,B_k$.
		
		\item To compute the series $\cP(h)$ in Proposition~\ref{prop:poisson}, substitute $B_0,\ldots,B_k$	into~\eqref{eq:rseries} and expand through degree $k$ in $h$. For $0\le m\le k$, write
		\[
			r_m(j)=[h^m]\cR(h,j)=\sum_d u_{m,d}(a)j^d.
		\]
		The Stirling numbers of the second kind $S(d,s)$ express each power $j^d$ in terms of falling factorials by
		\[
			j^d=\sum_{s=0}^d S(d,s)(j)_s.
		\]
		By~\eqref{eq:factorial-moments}, the weighted sum of $(j)_s$ in~\eqref{eq:pseries} equals $2^{-s}$. Hence
		\[
			[h^m]\cP(h) =e^{-1/2}\sum_{j\ge0}\frac{r_m(j)}{2^j j!} =\sum_d u_{m,d}(a)\sum_{s=0}^d S(d,s)\,2^{-s}.
		\]
		
		\item Expand $\cS(h)$ through degree $k$ using~\eqref{eq:stirling-series} and compute the polynomial
		\[
			A_k(a)=[h^k]\bigl(\cB(h,1)\cP(h)\cS(h)\bigr).
		\]
		Set $b=\alpha_1/3^{2/3}$, so that $a=2^{2/3}b$. By~\eqref{eq:coeffs},
		\[
			e_k=2^{-k/3}A_k(2^{2/3}b).
		\]
		In particular, if $q_{k,s}$ denotes the coefficient of $b^{2k-3s}$ in this polynomial in $b$, then
		\[
			q_{k,s}=2^{k-2s}[a^{2k-3s}]A_k(a), \qquad 0\le s\le\lfloor 2k/3\rfloor.
		\]
	\end{enumerate}
	
	For $k=4,5,6$, this yields the next three coefficients in the
	asymptotic expansion of $TC_n$. Writing $u=b^3$, we obtain
	\begin{align*}
		e_4 &= \frac{b^2}{5760} \bigl(15u^2-690u+5213\bigr),\\
		e_5 &= \frac{b}{34560} \bigl(9u^3-690u^2+12184u-32957\bigr),\\
		e_6 &= \frac{1}{2903040} \bigl(63u^4-7245u^3+227199u^2-1927553u+1408410\bigr).
	\end{align*}
	Substituting these coefficients into Theorem~\ref{thm:main} with $K=6$ gives an explicit approximation to $TC_n$ with relative error $O(n^{-7/3})$.
\end{remark}
\section{Acknowledgements}

This research was funded in part by the Austrian Science Fund (FWF) 10.55776/PAT6732623 and 10.55776/PAT1382025. For open access purposes, the authors have applied a CC BY public copyright license to any author-accepted manuscript version arising from this submission. V.~J.\ Maci\'{a} was partially supported by the Spanish Government through grants PID2023-148028NB-I00, PID2024-160326NA-I00 and PID2025-167726NB-I00.

\bibliographystyle{abbrv}
\bibliography{tcn}

@misc{zbMATH03249395,
	author = {Feller, W.},
	title = {An introduction to probability theory and its applications. {I}},
	year = {1968},
	language = {English},
	howpublished = {New {York}-{London}-{Sydney}: {John} {Wiley} and {Sons}, {Inc}. {XVIII}, 509 p. (1968).},
	zbMATH = {3249395},
	Zbl = {0155.23101}
}

@article{viver2026countingtreechildreticulationvisible,
	title={Counting tree-child and reticulation visible networks}, 
	author={Miquel Pons Viver},
	year={2026},
	journal={arXiv:2611.32460},
	archivePrefix={arXiv},
	primaryClass={math.PR},
	url={https://arxiv.org/abs/2611.32460}, 
}

@article{zbMATH03288283,
	author = {Liggett, T. M.},
	title = {An invariance principle for conditioned sums of independent random variables},
	fjournal = {Journal of Mathematics and Mechanics},
	journal = {J. Math. Mech.},
	issn = {0095-9057},
	volume = {18},
	pages = {559--570},
	year = {1968},
	language = {English},
	zbMATH = {3288283},
	Zbl = {0181.20502}
}

@article{zbMATH00428653,
	author = {Hebisch, W. and Saloff-Coste, L.},
	title = {Gaussian estimates for {Markov} chains and random walks on groups},
	fjournal = {The Annals of Probability},
	journal = {Ann. Probab.},
	issn = {0091-1798},
	volume = {21},
	number = {2},
	pages = {673--709},
	year = {1993},
	language = {English},
	doi = {10.1214/aop/1176989263},
	zbMATH = {428653},
	Zbl = {0776.60086}
}

@article{arXiv260510926,
	author        = {Pau Vives and Anna de Mier and Gabriel Cardona and Joan Carles Pons},
	title         = {{Counting Spinal Tree-Child Networks via Word Encodings and Generating Functions}},
	year          = {2026},
	journal       = {arXiv:2605.10926},
	archivePrefix = {arXiv},
	primaryClass  = {math.CO},
	doi           = {10.48550/arXiv.2605.10926},
	url           = {https://arxiv.org/abs/2605.10926}
}

@article{yu2026asymptoticcountingbinaryphylogenetic,
	author        = {Hao Yu and Louxin Zhang},
	title         = {{Asymptotic Counting of Binary Phylogenetic Networks}},
	year          = {2026},
	journal       = {arXiv:2605.23126},
	archivePrefix = {arXiv},
	primaryClass  = {q-bio.PE},
	doi           = {10.48550/arXiv.2605.23126},
	url           = {https://arxiv.org/abs/2605.23126}
}

@article{arXiv260928892,
	author        = {Hexuan Liu},
	title         = {{Trident Tableaux for Tree-Child Networks with One Reticulation Node: A Bijection with Two-Wall Tableaux}},
	year          = {2026},
	journal       = {arXiv:2609.28892},
	archivePrefix = {arXiv},
	primaryClass  = {math.CO},
	doi           = {10.48550/arXiv.2609.28892},
	url           = {https://arxiv.org/abs/2609.28892}
}

@article{arXiv260715370,
	author        = {V{\'i}ctor J. Maci{\'a} and Benedikt Stufler},
	title         = {{Limit laws of random simplex tree-child networks}},
	year          = {2026},
	journal       = {arXiv:2607.15370},
	archivePrefix = {arXiv},
	primaryClass  = {math.CO},
	doi           = {10.48550/arXiv.2607.15370},
	url           = {https://arxiv.org/abs/2607.15370}
}

@article{arXiv260820860,
	author        = {Michael Fuchs and Hao Yu},
	title         = {{A cube-root phase transition in tree-child networks and the enumeration threshold for galled networks}},
	year          = {2026},
	journal       = {arXiv:2608.20860},
	archivePrefix = {arXiv},
	primaryClass  = {math.CO},
	doi           = {10.48550/arXiv.2608.20860},
	url           = {https://arxiv.org/abs/2608.20860}
}

@article{arXiv260614464,
	author        = {Yukihiro Murakami and Charles Semple},
	title         = {{Note on the Maximum Number of Trees Displayed by a Tree-Child Network}},
	year          = {2026},
	journal       = {arXiv:2606.14464},
	archivePrefix = {arXiv},
	primaryClass  = {math.CO},
	doi           = {10.48550/arXiv.2606.14464},
	url           = {https://arxiv.org/abs/2606.14464}
}

@article{arXiv260913336,
	author        = {Anna Lindeberg and Marc Hellmuth},
	title         = {{NOC NOC, who's there? Clustering systems of tree-child and normal networks}},
	year          = {2026},
	journal       = {arXiv:2609.13336},
	archivePrefix = {arXiv},
	primaryClass  = {cs.DS},
	doi           = {10.48550/arXiv.2609.13336},
	url           = {https://arxiv.org/abs/2609.13336}
}

@article{arXiv260925177,
	author        = {Toni Fuentes and Vincent Moulton and Katharina T. Huber and Joan Carles Pons},
	title         = {{Characterization of tree-child networks in terms of mu vectors}},
	year          = {2026},
	journal       = {arXiv:2609.25177},
	archivePrefix = {arXiv},
	primaryClass  = {math.CO},
	doi           = {10.48550/arXiv.2609.25177},
	url           = {https://arxiv.org/abs/2609.25177}
}

@article{arXiv260708259,
	author        = {Marc Hellmuth and Manuel Lafond and Guillaume E. Scholz},
	title         = {{The $\ominus$-metric to compare phylogenetic networks}},
	year          = {2026},
	journal       = {arXiv:2607.08259},
	archivePrefix = {arXiv},
	primaryClass  = {cs.DM},
	doi           = {10.48550/arXiv.2607.08259},
	url           = {https://arxiv.org/abs/2607.08259}
}

@article{arXiv260631597,
	author        = {Jannik Schestag and Norbert Zeh},
	title         = {{Orienting Unrooted Binary Networks Faster: Focus on the Generator}},
	year          = {2026},
	journal       = {arXiv:2606.31597},
	archivePrefix = {arXiv},
	primaryClass  = {cs.DS},
	doi           = {10.48550/arXiv.2606.31597},
	url           = {https://arxiv.org/abs/2606.31597}
}

@article{arXiv260626919,
	author        = {Martin Frohn},
	title         = {{The parental parsimony problem on binary, tree-child phylogenetic networks}},
	year          = {2026},
	journal       = {arXiv:2606.26919},
	archivePrefix = {arXiv},
	primaryClass  = {math.OC},
	doi           = {10.48550/arXiv.2606.26919},
	url           = {https://arxiv.org/abs/2606.26919}
}

@article{arXiv260109551,
	author        = {Zhicong Lin and Feihu Liu and Jiahang Liu and Jing Liu and Guoce Xin},
	title         = {{Proof of a Conjecture on Young Tableaux with Walls}},
	year          = {2026},
	journal       = {arXiv:2601.09551},
	archivePrefix = {arXiv},
	primaryClass  = {math.CO},
	doi           = {10.48550/arXiv.2601.09551},
	url           = {https://arxiv.org/abs/2601.09551}
}

@article{arXiv260904979,
	author        = {Hao Yu and Louxin Zhang},
	title         = {{A Short Combinatorial Proof of the Pons-Batle Identity for Counting Tree-Child Networks}},
	year          = {2026},
	journal       = {arXiv:2609.04979},
	archivePrefix = {arXiv},
	primaryClass  = {math.CO},
	doi           = {10.48550/arXiv.2609.04979},
	url           = {https://arxiv.org/abs/2609.04979}
}

@book{FukushimaOshimaTakeda2011,
	author    = {Fukushima, Masatoshi and Oshima, Yoichi
	and Takeda, Masayoshi},
	title     = {Dirichlet Forms and Symmetric Markov Processes},
	edition   = {2},
	series    = {De Gruyter Studies in Mathematics},
	volume    = {19},
	publisher = {De Gruyter},
	year      = {2011},
	doi       = {10.1515/9783110218091}
}

@book{Kato,
	author    = {Kato, Tosio},
	title     = {Perturbation Theory for Linear Operators},
	edition   = {2},
	series    = {Grundlehren der Mathematischen Wissenschaften},
	volume    = {132},
	publisher = {Springer-Verlag},
	address   = {Berlin},
	year      = {1976},
}

@article{zbMATH03129763,
	author = {Birkhoff, Garrett},
	title = {Extensions of {Jentzsch}'s theorem},
	fjournal = {Transactions of the American Mathematical Society},
	journal = {Trans. Am. Math. Soc.},
	issn = {0002-9947},
	volume = {85},
	pages = {219--227},
	year = {1957},
	language = {English},
	doi = {10.2307/1992971},
	zbMATH = {3129763},
	Zbl = {0079.13502}
}

@article{zbMATH03520564,
	author = {Hajnal, J.},
	title = {On products of non-negative matrices},
	fjournal = {Mathematical Proceedings of the Cambridge Philosophical Society},
	journal = {Math. Proc. Camb. Philos. Soc.},
	issn = {0305-0041},
	volume = {79},
	pages = {521--530},
	year = {1976},
	language = {English},
	doi = {10.1017/S030500410005252X},
	zbMATH = {3520564},
	Zbl = {0333.15013}
}

@article{zbMATH03646036,
	author = {Cohen, Joel E.},
	title = {Contractive inhomogeneous products of non-negative matrices},
	fjournal = {Mathematical Proceedings of the Cambridge Philosophical Society},
	journal = {Math. Proc. Camb. Philos. Soc.},
	issn = {0305-0041},
	volume = {86},
	pages = {351--364},
	year = {1979},
	language = {English},
	doi = {10.1017/S0305004100056176},
	zbMATH = {3646036},
	Zbl = {0415.60013}
}

@article{zbMATH04189931,
	author = {Artzrouni, Marc},
	title = {On the growth of infinite products of slowly varying primitive matrices},
	fjournal = {Linear Algebra and its Applications},
	journal = {Linear Algebra Appl.},
	issn = {0024-3795},
	volume = {145},
	pages = {33--57},
	year = {1991},
	language = {English},
	doi = {10.1016/0024-3795(91)90286-6},
	zbMATH = {4189931},
	Zbl = {0722.15022}
}

@article{zbMATH06066633,
	author = {Avron, J. E. and Fraas, M. and Graf, G. M. and Grech, P.},
	title = {Adiabatic theorems for generators of contracting evolutions},
	fjournal = {Communications in Mathematical Physics},
	journal = {Commun. Math. Phys.},
	issn = {0010-3616},
	volume = {314},
	number = {1},
	pages = {163--191},
	year = {2012},
	language = {English},
	doi = {10.1007/s00220-012-1504-1},
	zbMATH = {6066633},
	Zbl = {1256.47062}
}

@article{zbMATH06424622,
	author = {Ioffe, Dmitry and Shlosman, Senya and Velenik, Yvan},
	title = {An invariance principle to {Ferrari}-{Spohn} diffusions},
	fjournal = {Communications in Mathematical Physics},
	journal = {Commun. Math. Phys.},
	issn = {0010-3616},
	volume = {336},
	number = {2},
	pages = {905--932},
	year = {2015},
	language = {English},
	doi = {10.1007/s00220-014-2277-5},
	zbMATH = {6424622},
	Zbl = {1323.60055}
}

@book{zbMATH03161336,
	author = {Titchmarsh, E. C.},
	title = {Eigenfunction Expansions Associated with Second-Order Differential Equations},
	publisher = {Clarendon Press},
	address = {Oxford},
	year = {1946}
}

@article{zbMATH08104582,
	author = {Fuchs, Michael and Steel, Mike},
	title = {A dichotomy law for certain classes of phylogenetic networks},
	fjournal = {Bulletin of Mathematical Biology},
	journal = {Bull. Math. Biol.},
	issn = {0092-8240},
	volume = {87},
	number = {11},
	pages = {17},
	note = {Id/No 153},
	year = {2025},
	language = {English},
	doi = {10.1007/s11538-025-01536-9},
	zbMATH = {8104582},
	Zbl = {1581.92054}
}

@InProceedings{fuchs_et_al:LIPIcs.AofA.2026.5,
	author =	{Fuchs, Michael and Yu, Tsan-Cheng},
	title =	{{Semi-Simplex Phylogenetic Networks: Tree-Child Networks and Galled Trees}},
	booktitle =	{37th International Conference on Probabilistic, Combinatorial and Asymptotic Methods for the Analysis of Algorithms (AofA 2026)},
	pages =	{5:1--5:17},
	series =	{Leibniz International Proceedings in Informatics (LIPIcs)},
	ISBN =	{978-3-95977-435-2},
	ISSN =	{1868-8969},
	year =	{2026},
	volume =	{381},
	editor =	{Panagiotou, Konstantinos},
	publisher =	{Schloss Dagstuhl -- Leibniz-Zentrum f{\"u}r Informatik},
	address =	{Dagstuhl, Germany},
	URL =		{https://drops.dagstuhl.de/entities/document/10.4230/LIPIcs.AofA.2026.5},
	URN =		{urn:nbn:de:0030-drops-262768},
	doi =		{10.4230/LIPIcs.AofA.2026.5}
}

@article{zbMATH07574710,
	author = {Fuchs, Michael and Huang, En-Yu and Yu, Guan-Ru},
	title = {Counting phylogenetic networks with few reticulation vertices: a second approach},
	fjournal = {Discrete Applied Mathematics},
	journal = {Discrete Appl. Math.},
	issn = {0166-218X},
	volume = {320},
	pages = {140--149},
	year = {2022},
	language = {English},
	doi = {10.1016/j.dam.2022.03.026},
	zbMATH = {7574710},
	Zbl = {1498.92131}
}

@article{zbMATH07471104,
	author = {Fuchs, Michael and Gittenberger, Bernhard and Mansouri, Marefatollah},
	title = {Counting phylogenetic networks with few reticulation vertices: exact enumeration and corrections},
	fjournal = {The Australasian Journal of Combinatorics},
	journal = {Australas. J. Comb.},
	issn = {1034-4942},
	volume = {81},
	pages = {257--282},
	year = {2021},
	language = {English},
	url = {ajc.maths.uq.edu.au/pdf/81/ajc_v81_p257.pdf},
	zbMATH = {7471104},
	Zbl = {1483.92104}
}

@article{zbMATH07057497,
	author = {Fuchs, Michael and Gittenberger, Bernhard and Mansouri, Marefatollah},
	title = {Counting phylogenetic networks with few reticulation vertices: tree-child and normal networks},
	fjournal = {The Australasian Journal of Combinatorics},
	journal = {Australas. J. Comb.},
	issn = {1034-4942},
	volume = {73},
	pages = {385--423},
	year = {2019},
	language = {English},
	url = {ajc.maths.uq.edu.au/pdf/73/ajc_v73_p385.pdf},
	zbMATH = {7057497},
	Zbl = {1411.05240}
}

@article{PonsBatle2021,
	author  = {Pons, Miquel and Batle, Josep},
	title   = {Combinatorial characterization of a certain class of words and a conjectured connection with general subclasses of phylogenetic tree-child networks},
	journal = {Scientific Reports},
	year    = {2021},
	volume  = {11},
	number  = {1},
	pages   = {21875},
	month   = nov,
	doi     = {10.1038/s41598-021-01166-w},
	url     = {https://www.nature.com/articles/s41598-021-01166-w}
}

@incollection{zbMATH07849077,
	author = {Chang, Yu-Sheng and Fuchs, Michael and Liu, Hexuan and Wallner, Michael and Yu, Guan-Ru},
	title = {Enumeration of d-combining tree-child networks},
	booktitle = {33rd international conference on probabilistic, combinatorial and asymptotic methods for the analysis of algorithms, AofA 2022, Philadelphia, PA, USA, June 20--24, 2022},
	isbn = {978-3-95977-230-3},
	pages = {13},
	note = {Id/No 5},
	year = {2022},
	publisher = {Wadern: Schloss Dagstuhl -- Leibniz-Zentrum f{\"u}r Informatik},
	language = {English},
	doi = {10.4230/LIPIcs.AofA.2022.5},
	zbMATH = {7849077}
}

@book{zbMATH06377290,
	author = {Teschl, Gerald},
	title = {Mathematical methods in quantum mechanics. {With} applications to {Schr{\"o}dinger} operators.},
	edition = {2nd ed.},
	fseries = {Graduate Studies in Mathematics},
	series = {Grad. Stud. Math.},
	issn = {1065-7339},
	volume = {157},
	isbn = {978-1-4704-1704-8},
	year = {2014},
	publisher = {Providence, RI: American Mathematical Society (AMS)},
	language = {English},
	zbMATH = {6377290},
	Zbl = {1342.81003}
}

@article{CardonaRosselloValiente2009,
	author  = {Cardona, Gabriel and Rossell{\'o}, Francesc
	and Valiente, Gabriel},
	title   = {Comparison of Tree-Child Phylogenetic Networks},
	journal = {IEEE/ACM Transactions on Computational Biology
	and Bioinformatics},
	volume  = {6},
	number  = {4},
	pages   = {552--569},
	year    = {2009},
	doi     = {10.1109/TCBB.2007.70270}
}

@article{zbMATH07257424,
	author = {Elvey Price, Andrew and Fang, Wenjie and Wallner, Michael},
	title = {Compacted binary trees admit a stretched exponential},
	fjournal = {Journal of Combinatorial Theory. Series A},
	journal = {J. Comb. Theory, Ser. A},
	issn = {0097-3165},
	volume = {177},
	pages = {40},
	note = {Id/No 105306},
	year = {2021},
	language = {English},
	doi = {10.1016/j.jcta.2020.105306},
	zbMATH = {7257424},
	Zbl = {1448.05034}
}

@book{zbMATH05051510,
	author = {Engel, Klaus-Jochen and Nagel, Rainer},
	title = {A short course on operator semigroups},
	fseries = {Universitext},
	series = {Universitext},
	issn = {0172-5939},
	isbn = {0-387-31341-9},
	year = {2006},
	publisher = {New York, NY: Springer},
	language = {English},
	zbMATH = {5051510},
	Zbl = {1106.47001}
}

@book{zbMATH01220665,
	author = {Sznitman, Alain-Sol},
	title = {Brownian motion, obstacles and random media},
	fseries = {Springer Monographs in Mathematics},
	series = {Springer Monogr. Math.},
	issn = {1439-7382},
	isbn = {3-540-64554-3; 978-3-642-08420-1},
	year = {1998},
	publisher = {Berlin: Springer},
	language = {English},
	zbMATH = {1220665},
	Zbl = {0973.60003}
}

@book{zbMATH05765058,
	editor = {Olver, Frank W. J. and Lozier, Daniel W. and Boisvert, Ronald F. and Clark, Charles W.},
	title = {{NIST} handbook of mathematical functions},
	isbn = {978-0-521-19225-5; 978-0-521-14063-8},
	year = {2010},
	publisher = {Cambridge: Cambridge University Press},
	language = {English},
	zbMATH = {5765058},
	Zbl = {1198.00002}
}

@article{zbMATH07307289,
	author = {Fuchs, Michael and Yu, Guan-Ru and Zhang, Louxin},
	title = {On the asymptotic growth of the number of tree-child networks},
	fjournal = {European Journal of Combinatorics},
	journal = {Eur. J. Comb.},
	issn = {0195-6698},
	volume = {93},
	pages = {21},
	note = {Id/No 103278},
	year = {2021},
	language = {English},
	doi = {10.1016/j.ejc.2020.103278},
	zbMATH = {7307289},
	Zbl = {1457.92126}
}

@article{zbMATH07844845,
	author = {Chang, Yu-Sheng and Fuchs, Michael and Liu, Hexuan and Wallner, Michael and Yu, Guan-Ru},
	title = {Enumerative and distributional results for {{\(d\)}}-combining tree-child networks},
	fjournal = {Advances in Applied Mathematics},
	journal = {Adv. Appl. Math.},
	issn = {0196-8858},
	volume = {157},
	pages = {58},
	note = {Id/No 102704},
	year = {2024},
	language = {English},
	doi = {10.1016/j.aam.2024.102704},
	zbMATH = {7844845},
	Zbl = {1539.92076}
}

@incollection{zbMATH07570970,
	author = {Zhang, Louxin},
	title = {The {Sackin} index of simplex networks},
	booktitle = {Comparative genomics. 19th international conference, RECOMB-CG 2022, La Jolla, CA, USA, May 20--21, 2022. Proceedings},
	isbn = {978-3-031-06219-3; 978-3-031-06220-9},
	pages = {52--67},
	year = {2022},
	publisher = {Cham: Springer},
	language = {English},
	doi = {10.1007/978-3-031-06220-9_4},
	zbMATH = {7570970},
	Zbl = {1496.92063}
}

@article{zbMATH06433196,
	author = {McDiarmid, Colin and Semple, Charles and Welsh, Dominic},
	title = {Counting phylogenetic networks},
	fjournal = {Annals of Combinatorics},
	journal = {Ann. Comb.},
	issn = {0218-0006},
	volume = {19},
	number = {1},
	pages = {205--224},
	year = {2015},
	language = {English},
	doi = {10.1007/s00026-015-0260-2},
	url = {ora.ox.ac.uk/objects/uuid:d8ca5b2a-bbf9-4720-a7dd-1844fc2c776d},
	zbMATH = {6433196},
	Zbl = {1310.05120}
}

@article{zbMATH07244280,
	author = {Cardona, Gabriel and Zhang, Louxin},
	title = {Counting and enumerating tree-child networks and their subclasses},
	fjournal = {Journal of Computer and System Sciences},
	journal = {J. Comput. Syst. Sci.},
	issn = {0022-0000},
	volume = {114},
	pages = {84--104},
	year = {2020},
	language = {English},
	doi = {10.1016/j.jcss.2020.06.001},
	zbMATH = {7244280},
	Zbl = {1448.92147}
}

\end{document}